\pdfoutput=1
\documentclass{article}
\usepackage{iclr2027_conference,times}
\iclrfinalcopy   %

\usepackage{amsmath,amsfonts,bm}

\def\eqref#1{equation~\ref{#1}}

\def\1{\bm{1}}

\DeclareMathAlphabet{\mathsfit}{\encodingdefault}{\sfdefault}{m}{sl}
\SetMathAlphabet{\mathsfit}{bold}{\encodingdefault}{\sfdefault}{bx}{n}

\usepackage{amsmath,amssymb,amsthm}
\usepackage{thmtools}
\usepackage{thm-restate}
\usepackage{bm}
\usepackage{booktabs}
\usepackage{multirow}
\usepackage{graphicx}
\usepackage{xcolor}
\usepackage{etoolbox}
\usepackage{float}
\usepackage{longtable}
\usepackage{algorithm}
\usepackage[noend]{algpseudocode}
\usepackage{tikz}
\usetikzlibrary{arrows.meta,positioning,calc,shapes.geometric,fit,backgrounds,decorations.pathreplacing}
\usepackage{pgfplots}
\pgfplotsset{compat=1.18}
\usepackage{caption}
\usepackage{subcaption}
\usepackage{enumitem}
\usepackage{hyperref}
\usepackage{url}
\makeatletter
\IfFileExists{ulem.sty}{\usepackage[normalem]{ulem}}{%
  \def\ul@end{\ul@end@}%
  \def\uline##1{\ul@word##1 \ul@end\@nil}%
  \def\ul@word##1 ##2\@nil{\underline{##1}\ifx\ul@end##2\else\ \ul@word##2\@nil\fi}}
\makeatother
\usepackage[capitalise,noabbrev,nameinlink]{cleveref}
\renewcommand{\eqref}[1]{(\ref{#1})}   %

\usepackage{soul}
\usepackage{tcolorbox}
\usepackage{colortbl}
\tcbuselibrary{breakable,skins}
\definecolor{delbg}{RGB}{255,208,208}
\definecolor{addbg}{RGB}{204,240,204}
\definecolor{ohtagc}{RGB}{0,60,170}
\setulcolor{black}
\soulregister\cite7\soulregister\citep7\soulregister\citet7\soulregister\ref7
\soulregister\eqref7\soulregister\cref7\soulregister\Cref7\soulregister\emph7\soulregister\textbf7
\DeclareRobustCommand{\ohtag}[1]{\mbox{\textsuperscript{\tiny\sffamily\bfseries\color{ohtagc}[\ifnum#1>99 S\ifnum#1<110 0\fi\the\numexpr#1-100\relax\else\ifnum#1>59 C\else OH\fi#1\fi]}}}

\newtcolorbox{ohdelpart}[1]{breakable,enhanced,colback=delbg,colframe=delbg,boxrule=0pt,sharp corners,
  left=0pt,right=0pt,top=1pt,bottom=1pt,boxsep=0pt,before skip=4pt,after skip=4pt,
  before upper={\ohtag{#1}\renewcommand{\label}[1]{}}}%
\newtcolorbox{ohaddpart}[1]{breakable,enhanced,colback=addbg,colframe=addbg,boxrule=0pt,sharp corners,
  left=0pt,right=0pt,top=1pt,bottom=1pt,boxsep=0pt,before skip=4pt,after skip=4pt,
  before upper={\ohtag{#1}}}

\definecolor{vtwenty}{RGB}{190,90,0}
\newcommand{\vtz}[1]{{\color{vtwenty}#1}}
\newenvironment{vtzpart}{\color{vtwenty}}{\ignorespacesafterend}
\newcommand{\zetahat}{\widehat\zeta}
\newcommand{\codeurl}{\url{https://github.com/SHalilovic/sa-cpitr}}
\hypersetup{pdftitle={Certifying Physics-Informed Surrogates for PDE-Constrained Optimization},
  pdfauthor={Smajil Halilovic, Oliver Heinzel}}

\title{Certifying Physics-Informed Surrogates\\ for PDE-Constrained Optimization}

\author{Smajil Halilovic \& Oliver Heinzel\\
Technical University of Munich, Germany\\
\texttt{smajil.halilovic@tum.de}}

\theoremstyle{plain}
\newtheorem{theorem}{Theorem}
\newtheorem{lemma}{Lemma}
\newtheorem{proposition}{Proposition}
\newtheorem{corollary}{Corollary}
\theoremstyle{definition}
\newtheorem{definition}{Definition}
\newtheorem{assumption}{Assumption}
\theoremstyle{remark}
\newtheorem{remark}{Remark}
\crefname{assumption}{Assumption}{Assumptions}
\Crefname{assumption}{Assumption}{Assumptions}
\crefname{algorithm}{Algorithm}{Algorithms}

\newcommand{\nw}[1]{#1}
\newenvironment{newpart}{}{\ignorespacesafterend}
\newcommand{\oh}[1]{{\color{blue}#1}}
\newenvironment{ohpart}{\color{blue}}{\ignorespacesafterend}
\definecolor{vgreen}{RGB}{27,110,44}
\newcommand{\gr}[1]{{\color{vgreen}#1}}
\newenvironment{grpart}{\color{vgreen}}{\ignorespacesafterend}
\newcommand{\pu}[1]{{\color{vgreen}#1}}
\newenvironment{pupart}{\color{vgreen}}{\ignorespacesafterend}
\newcommand{\og}[1]{{\color{vgreen}#1}}
\newenvironment{ogpart}{\color{vgreen}}{\ignorespacesafterend}
\newcommand{\vred}[1]{{\color{vgreen}#1}}
\newenvironment{vredpart}{\color{vgreen}}{\ignorespacesafterend}
\newcommand{\vtw}[1]{{\color{vgreen}#1}}
\newenvironment{vtwpart}{\color{vgreen}}{\ignorespacesafterend}
\newcommand{\vth}[1]{{\color{vgreen}#1}}
\newenvironment{vthpart}{\color{vgreen}}{\ignorespacesafterend}
\newcommand{\vfo}[1]{{\color{vgreen}#1}}
\newenvironment{vfopart}{\color{vgreen}}{\ignorespacesafterend}
\newcommand{\vfi}[1]{{\color{vgreen}#1}}
\newenvironment{vfipart}{\color{vgreen}}{\ignorespacesafterend}
\definecolor{vsixteen}{RGB}{210,0,0}   %
\newcommand{\vsx}[1]{{\color{vgreen}#1}}
\newenvironment{vsxpart}{\color{vgreen}}{\ignorespacesafterend}
\definecolor{vseventeen}{RGB}{128,0,160}   %
\newcommand{\vsv}[1]{{\color{vgreen}#1}}
\newenvironment{vsvpart}{\color{vgreen}}{\ignorespacesafterend}
\makeatletter
\newcommand{\figblack}{\color{black}%
  \let\gr\@firstofone\let\pu\@firstofone\let\og\@firstofone
  \let\vred\@firstofone\let\vtw\@firstofone\let\vth\@firstofone
  \let\vfo\@firstofone\let\vfi\@firstofone\let\vsx\@firstofone
  \let\vsv\@firstofone\let\oh\@firstofone}
\makeatother
\AtBeginEnvironment{figure}{\figblack}

\newcommand{\Om}{\Omega}
\newcommand{\Cad}{\mathcal C}
\newcommand{\Jh}{\widehat J}
\newcommand{\Jth}{J_\theta}
\newcommand{\gth}{g_\theta}
\newcommand{\uth}{u_\theta}
\newcommand{\wth}[1]{w_{\theta,#1}}
\newcommand{\uh}{u_h}
\newcommand{\wh}[1]{w_{h,#1}}
\newcommand{\norm}[1]{\left\lVert #1\right\rVert}

\newcommand{\ip}[2]{\langle #1,#2\rangle}
\newcommand{\CF}{C_{\mathrm F}}
\newcommand{\Pc}{P_{\Cad}}
\newcommand{\pred}{\mathrm{pred}}
\newcommand{\ared}{\mathrm{ared}}
\newcommand{\Mst}{\mathcal M}
\newcommand{\Mtan}[1]{\mathcal M_{#1}}
\newcommand{\muS}{\mu}
\newcommand{\muV}[1]{\mu_{#1}}
\newcommand{\muhS}{\widehat\mu}
\newcommand{\muhV}[1]{\widehat\mu_{#1}}
\newcommand{\etaJ}{\eta_J}
\newcommand{\etag}{\eta_g}
\newcommand{\etahJ}{\widehat\eta_J}
\newcommand{\etahg}{\widehat\eta_g}
\newcommand{\etaga}{\eta_g^{a}}
\newcommand{\etaJa}{\eta_J^{a}}
\newcommand{\ga}{g_{a}}
\newcommand{\chia}{\chi_{a}}
\newcommand{\chit}{\chi_\theta}
\newcommand{\val}{\mathrm{val}}
\newcommand{\tol}{\mathrm{tol}}
\newcommand{\kH}{\kappa_H}
\newcommand{\khat}{\widehat\kappa}
\newcommand{\Osc}{\Omega_{\mathrm{sc}}}
\newcommand{\Lhat}{\widehat L}

\renewcommand{\vtz}[1]{#1}
\renewcommand{\oh}[1]{#1}
\renewcommand{\gr}[1]{#1}
\renewcommand{\pu}[1]{#1}
\renewcommand{\og}[1]{#1}
\renewcommand{\vred}[1]{#1}
\renewcommand{\vtw}[1]{#1}
\renewcommand{\vth}[1]{#1}
\renewcommand{\vfo}[1]{#1}
\renewcommand{\vfi}[1]{#1}
\renewcommand{\vsx}[1]{#1}
\renewcommand{\vsv}[1]{#1}
\renewcommand{\nw}[1]{#1}
\renewenvironment{vtzpart}{}{\ignorespacesafterend}
\renewenvironment{ohpart}{}{\ignorespacesafterend}

\renewenvironment{vthpart}{}{\ignorespacesafterend}

\renewenvironment{vfipart}{}{\ignorespacesafterend}
\renewenvironment{vsxpart}{}{\ignorespacesafterend}
\renewenvironment{vsvpart}{}{\ignorespacesafterend}
\renewenvironment{newpart}{}{\ignorespacesafterend}
\begin{document}
\maketitle
\fancyhead{}\renewcommand{\headrulewidth}{0pt}   %

\begin{abstract}
\begin{vtzpart}Physics-informed neural surrogates can reduce the cost of PDE-constrained
optimization, but an optimizer itself can drive iterates into regions where
the surrogate is least reliable.  We introduce SA-CPITR, a solver-assisted
certified trust-region method that treats a learned PDE surrogate as an
inexact optimization oracle whose errors are bounded online.  A posteriori
majorants convert PDE residual information into computable error bounds for
the state and sensitivities, which we assemble into certificates for the
reduced objective and its gradient.  Since the majorants hold for any
conforming candidate, the same formulas certify both the neural surrogate and
the high-fidelity solver outputs.  These certificates control trust-region
acceptance and termination, guaranteeing objective descent for every accepted
step without evaluating the true objective.  When a certificate becomes
insufficient, the method spends state or gradient high-fidelity solves to
generate a reusable anchor that tightens subsequent certificates.  If the
target tolerance cannot be certified within the anchor event budget, the
algorithm returns its best certified bound rather than an uncertified
solution.  We prove certificate validity, guaranteed descent, and convergence
to first-order criticality under explicit assumptions.  On five PDE control
problems, from linear elliptic to nonlinear and hyperbolic classes, SA-CPITR
certifies terminal criticality on all five with a total of only three anchor
events, while the corresponding solver-free variant certifies two.  A sixth
problem extends the method to state constraints, with certified feasibility
and descent.  The experiments use a fixed quadrature grid
to evaluate integrals inside the optimization loop, and then independently
re-verify certificates at every returned point by exact integration or
continuum-valid enclosures.\end{vtzpart}%

\end{abstract}
\section{Introduction}\label{sec:intro}

\begin{vtzpart}PDE-constrained optimization is computationally expensive due to repeated
PDE evaluations \citep{Troeltzsch,HPUU}.  Neural surrogates, such as
physics-informed neural networks (PINNs) \citep{Raissi19} and neural
operators \citep{Lu21DeepONet,Kovachki23}, can reduce this cost
significantly.  They can solve optimality systems directly, with the control
as a trainable input \citep{MowlaviNabi23,LuHardConstraints21}, or
approximate the control-to-state map, i.e.\ train a surrogate offline and
optimize over its inputs \citep{Hwang22}.  However, none of these methods
provides a guarantee at the returned optimal control/design, i.e.\ a
certified solution, which reliable use of scientific machine learning in
high-regret applications requires \citep{BakerSciML19}.  The difficulty is structural: an optimizer can exploit
regions where the surrogate is most inaccurate, returning a spurious
solution, and PINN failure modes are already well documented
\citep{Krishnapriyan21,WangYuPerdikaris}.\end{vtzpart}%

\begin{vtzpart}The two systematic approaches to solving this trust issue cost
high-fidelity solves: trust-region model management restores first-order
consistency using high-fidelity solves \citep{Alexandrov98,ConnGouldToint},
and certified reduced-basis trust-region methods enrich a projection-based
model with full-order solves when its online error bound degrades
\citep{Qian17,Keil21,Kartmann24}.  Inexact-gradient trust-region theory
instead assumes sufficiently accurate gradients
\citep{Carter,HeinkenschlossVicente,Kouri13,Kouri14,ZiemsUlbrich}.
However, for learned surrogates, such as PINNs, this accuracy must be checked
online during optimization.  Even though PINNs reach beyond the setting in
which reduced-basis certification is most mature (meshfree, differentiable
in the control, applicable to nonlinear state equations), they lack exactly
what made the reduced-basis approach rigorous: an online, computable,
guaranteed error bound.  Existing generalization bounds
\citep{MishraMolinaro23} involve unknown constants and are not computable
certificates, and a~posteriori bounds for trained networks
\citep{Muzalevskiy,Berrone22,HillebrechtUnger,Fanaskov24}, including
continuum-valid residual bounds obtained by bound propagation through the
network \citep{Eiras24}, have not been connected to an optimization loop
with convergence guarantees.  We connect computable state and sensitivity
error bounds to trust-region acceptance and termination, and establish
certified neural surrogates for PDE-constrained optimization.  To our
knowledge, this is the first framework that certifies a neural surrogate
through its own PDE residuals inside an optimization method with convergence
guarantees.  Methods that use trust regions to train PINNs
\citep{ChengNa24} address a different optimization problem.
\Cref{app:related} discusses related work in full.\end{vtzpart}%

\paragraph{Parametrized controls.}
We work in the setting where the control function is an affine
combination of $p$ fixed basis functions, \oh{$z(x)=z_0(x)+\sum_{j=1}^pc_j\varphi_j(x)$,}
and the optimization variable is the coefficient vector
$c\in\mathbb R^p$.  This is how \vsx{engineering control and design
problems usually arrive} (actuator amplitudes, heater powers,
spline-parametrized time profiles of a flux, shape
parameters \oh{\citep{Troeltzsch,HPUU}}), and it is exactly the finite-element, spline or modal
ansatz for the control, which approximates any smooth control to high
order with moderate $p$.  \vtz{This also makes} a single parametric surrogate possible: one
network takes $(x,c)$ as input, represents the whole control-to-state
map, and delivers sensitivities $\partial_{c_j}\uth$
by automatic differentiation.%

\begin{figure}[t]
\centering
\includegraphics[width=\textwidth]{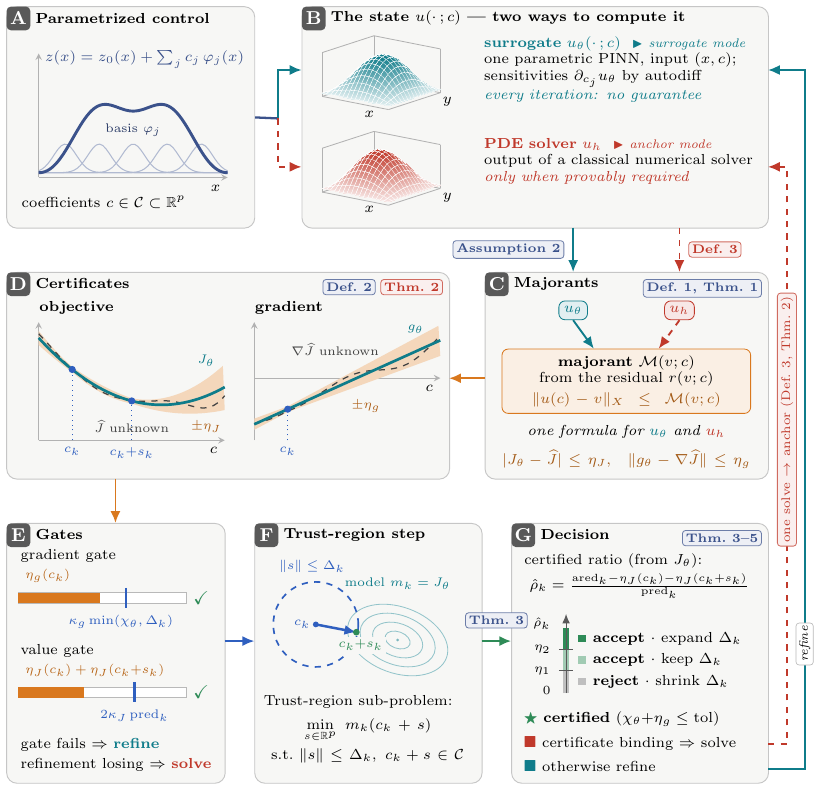}
\caption{\vth{\textbf{Overview of the SA-CPITR method.}}  Small boxed labels
show which part of the theory (\cref{sec:method,sec:theory}) is used at which
stage.}
\label{fig:overview}
\vspace{-6pt}
\end{figure}

\begin{vtzpart}In this paper, we introduce the SA-CPITR (solver-assisted certified
physics-informed trust region) method, which closes the certification gap
with a strong design goal: the solver is called only when a computable
certificate proves the surrogate's information content is insufficient, and
each call comes with a theorem stating what is achieved by it
(\cref{fig:overview}).  Throughout, the surrogate is an inexact optimization
oracle whose errors are bounded online.  The framework is based on a family
of functional majorants \citep{Repin00,Repin08}: computable functionals
$\Mst(v;c)$ that bound $\norm{u(c)-v}$ for any conforming input $v$.  When
evaluated at the surrogate, they provide certified error bounds on the
surrogate objective and the reduced gradient, which gate every trust-region
step so that accepted steps reduce the true objective $\Jh$, even though
$\Jh$ is never evaluated.  When evaluated at a solver output, the same
functional certifies the solver: the output becomes an anchor, a reusable
certified reference point that sharpens the surrogate's certificates nearby
and supplies a certified gradient when the surrogate's own gradient
certificate stalls.  The proposed SA-CPITR reproduces its zero-solve variant,
CPITR, exactly on problems the surrogate can certify alone.  As the surrogate
degrades, SA-CPITR spends its given budget of at most $N_{\max}$ anchor events
and returns its best certified bound if the target tolerance cannot be
reached.\end{vtzpart}%

\paragraph{Contributions.}
\begin{vtzpart}The contributions are: (i) a model-agnostic certificate framework
(\cref{sec:certificates}): objective and gradient certificates assembled from PDE
state and sensitivity majorants, including reusable anchored (solver) bounds, which
certify a trained surrogate at any control and therefore also outside the
optimization loop; (ii) the SA-CPITR algorithm (\cref{sec:algorithm}): a trust-region method with
separate solve events for the objective value and the gradient; (iii) convergence
theory (\cref{sec:theory}): guaranteed descent and conditional convergence to a
certified $\tol$-critical point; (iv) five PDE instantiations with full proofs
(\cref{app:cases}): linear elliptic (C1), parabolic (C2), semilinear (C3), wave
(C4) and steady Burgers (C5, with a verified fixed-point closure), and a
state-constrained extension with a certified feasibility margin (C6); and (v) a
controlled study (\cref{sec:experiments}) that benchmarks the method against frozen
surrogates, terminal-only verification and a classical optimizer stopped by the
same certified test.  Full proofs are in the
appendix.\end{vtzpart}%

\section{Preliminaries}\label{sec:setting}

\subsection{Problem setup}\label{sec:setup}
Let $\Om\subset\mathbb R^d$ ($d\le2$) be a bounded Lipschitz domain and
let $\Cad\subseteq\mathbb R^p$ be a nonempty, closed and convex
set of admissible coefficient vectors; $\Pc$ denotes the Euclidean
projection onto $\Cad$.  A coefficient vector $c\in\Cad$ defines the
control function $z(c)=z_0+\sum_{j=1}^pc_j\varphi_j$ in a fixed basis
(\cref{fig:overview}A),
and $u(c)$ denotes the exact state of the governing PDE under the
control $z(c)$; $w_j(c):=\partial_{c_j}u(c)$ are its sensitivities.  We
minimize the reduced objective
\begin{equation}\label{eq:reduced}
\min_{c\in\Cad}\ \Jh(c):=J\bigl(u(c),c\bigr),
\end{equation}
with $J$ of tracking type: \og{\oh{$\tfrac12\norm{u(c)-u_d}_H^2+\tfrac\alpha2|c|^2$}}
\vth{}
on a separable Hilbert space $H$ (stationary tracking, $H=L^2(\Om)$;
space--time tracking, $H=L^2(0,T;L^2(\Om))$), or the terminal
``steer-and-stop'' form $\tfrac12\norm{u(T)-u_d}^2+\tfrac12\norm{u_t(T)}^2
+\tfrac\alpha2|c|^2$ for second-order-in-time problems.  The surrogate
(\cref{fig:overview}B)
is a hard-constraint parametric PINN $\uth(\cdot;c)$ (boundary and
initial conditions are enforced exactly by a smooth mask, so only the
strong residual is nonzero), with sensitivities
$\wth j:=\partial_{c_j}\uth$ by automatic differentiation, and
\[
\Jth(c):=J\bigl(\uth(c),c\bigr),\qquad \gth:=\nabla\Jth .
\]
\begin{vtzpart}Criticality is measured by the projected-gradient residuals
$\chi(c):=\norm{\Pc(c-\nabla\Jh(c))-c}$ (truth) and
$\chit(c):=\norm{\Pc(c-\gth(c))-c}$ (surrogate), and, on convex $\Cad$,
$\chi(c)=0$ characterizes first-order criticality.  Thus, a certificate
$\chi\le\tol$ bounds the distance to the global optimum for convex reduced
objectives (C1, C2, C4; \cref{thm:gap}) and establishes stationarity on the
nonlinear C3 and C5.  On C6 the run projects onto a certified inner feasible
set $\Cad_\theta$ that need not be convex, so no criticality claim is made
there, and the only claims are certified feasibility and descent.  The
optimality gap of the returned point on the true feasible set $\Cad$ is
verified offline with the exact solution map and is not certified by the
method (\cref{app:C6}).  The norm $\norm\cdot$ is the $L^2$ norm on the
relevant domain for functions and the Euclidean norm on $\mathbb R^p$,
written $|c|$ in the Tikhonov term.\end{vtzpart}%

\subsection{Standing assumptions}\label{sec:standing}
\begin{vtzpart}The convergence theory rests on four standing hypotheses, collected as
\cref{as:standing} in \cref{app:standing}: (A1) a training oracle
(finitely many surrogate refinement rounds drive the majorants of
\cref{def:surrcerts} below any tolerance); (A2) bounded curvature of the
trust-region models; (A3) smoothness and lower boundedness of the true
reduced objective $\Jh$; and (A4) solver consistency.  We prove (A3) for
C1--C6 in \cref{app:cases}, for C5 under the explicit bound
$\norm{z(c)}<2\nu^2/\CF^2$ on the feasible set, which is satisfied by the
experimental data.  Assumption (A4) ensures that triggered solves can
succeed, and the curvature condition (A2), the one hypothesis about the
trained network, cannot be verified in advance: \cref{prop:observable}
restates it as a bound on quantities every run computes.\end{vtzpart}%

\section{Method}\label{sec:method}
\subsection{Certificates: one functional for the network and the solver}
\label{sec:certificates}

\begin{vtzpart}The basis of the certificate framework is a bound-producing functional
(majorant) that certifies, i.e.\ bounds errors for, any conforming candidate
of the certifiable PDE class, network or solver output (\cref{fig:overview}C).\end{vtzpart}%

\setcounter{assumption}{1}%
\begin{ohpart}
\begin{assumption}[Certifiable problem class]\label{as:cert}
For the problem class there are an \emph{observation}
$\Lambda=(\Lambda_1,\dots,\Lambda_\ell)$ with values in Hilbert spaces
$H_1,\dots,H_\ell$ (Template A: $\ell=1$, $\Lambda_1v=v\in H$; Template B:
$\ell=2$, $\Lambda_1v=v(T)$, $\Lambda_2v=\partial_tv(T)$,
$H_1=H_2=L^2(\Om)$), an admissible class $\mathcal V$ of conforming
functions (satisfying the essential boundary/initial conditions exactly and
regular enough to evaluate the strong residual; $\Lambda$ is defined on
$\mathcal V$, on $u(c)$ and on every $w_j(c)$), and computable functionals
such that, with $\norm v_X:=(\norm{\Lambda_iv}_{H_i})_{i\le\ell}\in\mathbb R^\ell_{\ge0}$
and all inequalities, sums, minima and monotonicity statements between such
vectors read componentwise, for every $v,\omega\in\mathcal V$ and every
$c\in\Cad$:
\begin{enumerate}[label=(\roman*),leftmargin=2em,itemsep=0pt,topsep=1pt]
\item (\emph{majorants}) $\norm{u(c)-v}_X\le\Mst(v;c)\in[0,\infty]^\ell$, and
$\norm{w_j(c)-\omega}_X\le\Mtan j(\omega;c,v,\mu)\in[0,\infty]^\ell$ whenever
$\norm{u(c)-v}_X\le\mu$, with $\Mtan j$ nondecreasing in $\mu$.  The state
majorant $\Mst$ takes no $\mu$ argument; the tangent majorant may depend on
a bound $\mu$ for the state error (it does not in the linear classes).
\item (\emph{validity flag}) a computable predicate $\val(v;c)\in\{0,1\}$
is evaluated with every majorant and $\val=0$ sets every component to
$+\infty$ (so (i) holds for all $c$): an invalid certificate is an
automatic gate failure, never a silent guarantee.
\item (\emph{control shift}) there is a computable nondecreasing
$\varsigma:[0,\infty)\to[0,\infty)^\ell$ with $\varsigma(0)=0$ such that
$\Mst(v;c')\le\Mst(v;c)+\varsigma(\norm{c'-c})$ for every fixed $v$ and
all $c,c'$ with $\val(v;c')=1$.
\end{enumerate}
The norms in (i) are exactly the $H_i$-norms consumed by
\cref{thm:assembly}; for $\ell=1$ everything is scalar.
\end{assumption}
\end{ohpart}

\cref{as:cert} is a theorem for each of C1--C6 \oh{(Template A: C1--C3, C5, C6;
Template B: C4)}, proved
with all constants in \cref{app:cases}.

\begin{definition}[Surrogate certificates]\label{def:surrcerts}
\vsx{We define the surrogate certificates as}
\[
\muS(c):=\Mst(\uth(c);c),\qquad
\muV j(c):=\Mtan j\bigl(\wth j(c);c,\uth(c),\muS(c)\bigr),\quad j=1,\dots,p.
\]
\end{definition}

\begin{restatable}[Assembly]{theorem}{thmassembly}\label{thm:assembly}
Let $H$ be a separable Hilbert space with norm $\norm\cdot$ and let
$c\in\Cad$.

\emph{(A: tracking.)}  Let $\Jh(c)=\tfrac12\norm{u(c)-u_d}^2
+\tfrac\alpha2|c|^2$ with $u(c),u_d\in H$, and for a candidate pair
$(v,\{\omega_j\})\subset H$ set $J^v(c):=\tfrac12\norm{v-u_d}^2
+\tfrac\alpha2|c|^2$ and $g^v_j:=\ip{v-u_d}{\omega_j}+\alpha c_j$.  If
$\norm{u(c)-v}\le\mu$ and $\norm{w_j(c)-\omega_j}\le\mu_j$, then
\begin{align}
|J^v(c)-\Jh(c)|&\le\tfrac12\bigl(2\norm{v-u_d}+\mu\bigr)\mu
=:\mathcal E_J(v;\mu),\label{eq:etaJ}\\
\bigl|g^v_j-\partial_{c_j}\Jh(c)\bigr|&\le\mu\norm{\omega_j}
+\bigl(\norm{v-u_d}+\mu\bigr)\mu_j=:\mathcal E_{g,j}(v,\omega_j;\mu,\mu_j),
\label{eq:etag}
\end{align}
and $(\sum_j\mathcal E_{g,j}^2)^{1/2}\ge\norm{g^v-\nabla\Jh(c)}_2$.  All
right-hand sides are computable and nondecreasing in $\mu,\mu_j$.  The
statement covers stationary tracking ($H=L^2(\Om)$) and space--time
tracking ($H=L^2(0,T;L^2(\Om))$, the Bochner space of square-integrable
$L^2(\Om)$-valued functions).

\emph{(B: terminal tracking with velocity.)}  \vth{Let \oh{$V\subset L^2(\Om)\subset V^*$} be the energy space of a second-order-in-time
problem, let \oh{\oh{the state and the sensitivities lie in
$C([0,T];V)\cap C^1([0,T];L^2(\Om))$, with
$\partial_{c_j}(u(T),u_t(T))=(w_j(T),\partial_tw_j(T))$}}, let
$\Jh(c)=\tfrac12\norm{u(T)-u_d}^2+\tfrac12\norm{u_t(T)}^2
+\tfrac\alpha2|c|^2$, and let the candidate $v$ (a network or a
conforming reconstruction) define $J^v$ in the same way.  If
$\mu^{(0)}\ge\norm{u(T)-v(T)}$ and $\mu^{(1)}\ge\norm{u_t(T)-v_t(T)}$,
then
\[
|J^v(c)-\Jh(c)|\le\mathcal E_J\bigl(v(T);\mu^{(0)}\bigr)
+\mathcal E_J^{0}\bigl(v_t(T);\mu^{(1)}\bigr),
\]
where $\mathcal E_J^0$ is \eqref{eq:etaJ} with $u_d=0$, and the gradient
error is bounded by the sum of the two corresponding terms
\eqref{eq:etag}, formed with majorants for $w_j(T)$ and
$\partial_tw_j(T)$.}
\end{restatable}

\begin{definition}[Assembled surrogate certificates]\label{def:assembled}
\vsx{We define the assembled surrogate certificates as}
\[
\etaJ(c):=\mathcal E_J\bigl(\uth(c);\muS(c)\bigr),\qquad
\etag(c):=\Bigl\|\bigl(\mathcal E_{g,j}(\uth(c),\wth j(c);\muS(c),
\muV j(c))\bigr)_{j=1}^p\Bigr\|_2
\]
\vth{(Template B analogously); by \cref{thm:assembly},
$|\Jth-\Jh|\le\etaJ$ and $\norm{\gth-\nabla\Jh}_2\le\etag$ at every
$c$ (the tubes of \cref{fig:overview}D).}
\end{definition}
\begin{vtzpart}In \eqref{eq:etag} the sensitivity majorant $\mu_j$ is multiplied by the
tracking residual $\norm{u-u_d}$, which is $O(1)$ at a typical iterate,
meaning that state accuracy alone is insufficient.  We therefore train the
surrogate on both state and tangent residuals (\cref{app:pinn}).

The theory uses exact integrals or validated enclosures, such as a quadrature
with certified remainder bounds, interval enclosures of the network's
derivatives on each cell (\cref{app:exactsolver}) or network bound
propagation \citep{Eiras24}.  The experiments evaluate every integral on a
fixed-grid quadrature without such a bound (the midpoint rule for the
network, Gauss rules aligned with the solver's breakpoints for anchors),
which leads to two tiers.  Returned points: the terminal certificate of
\cref{thm:T5} does not depend on the history of the run, and it is
re-verified at every returned point of C1--C5 by exact integration or by
continuum-valid enclosures (\cref{sec:expvalidity}).  Inside the loop: the
gates, the acceptance ratio and hence the per-step descent guarantee of the
network branch are grid-evaluated; as in PINN generalization bounds
\citep{MishraMolinaro23}, quadrature error is a separate term that is not
controlled here, so they hold up to quadrature and are audited against ground
truth (\cref{sec:expvalidity}).  Every numerical PDE optimizer carries such
discretization and quadrature errors in its objective and gradient, whereas
here the majorants bound the distance to the exact PDE solution and the
quadrature of their integrals is the only approximation in a certificate.\end{vtzpart}%

\begin{definition}[Anchor]\label{def:anchor}
An \emph{anchor} at $c_a\in\Cad$ is a tuple
$a=(c_a,\uh,\{\wh j\},\delta_a,\{\delta_{a,j}\})$ where
$(\uh,\wh j)\in\mathcal V$ is a solver output ((A4)),
$\delta_a:=\Mst(\uh;c_a)$ and $\delta_{a,j}:=\Mtan j(\wh j;c_a,\uh,
\delta_a)$; a \emph{state-only} anchor omits the $\wh j$.  With
$\mathcal A_k$ the anchors collected up to iteration $k$, the
\emph{anchored} majorants at any $c\in\Cad$ are
\begin{equation}\label{eq:muhS}
\muhS(c):=\min\Bigl\{\Mst(\uth(c);c),\
\min_{a\in\mathcal A_k}\bigl[\Mst(\uh;c)+\norm{\uh-\uth(c)}_X\bigr]\Bigr\},
\end{equation}
and analogously $\muhV j(c)$ with $\Mtan j(\wh j;c,\uh,\Mst(\uh;c))
+\norm{\wh j-\wth j(c)}_X$ in the anchor branch \eqref{eq:muhV};
$\etahJ(c),\etahg(c)$ are the assemblies of \cref{thm:assembly} with the
surrogate pair and $(\muhS,\muhV j)$.  The \emph{anchored gradient}
at the anchor point and its certificate are
\begin{equation}\label{eq:ga}
(\ga)_j:=\ip{\uh-u_d}{\wh j}+\alpha(c_a)_j,\qquad
\etaga(c_a):=\Bigl(\textstyle\sum_j\mathcal E_{g,j}
(\uh,\wh j;\delta_a,\delta_{a,j})^2\Bigr)^{1/2},
\end{equation}
and $\etaJa(c_a):=\mathcal E_J(\uh;\delta_a)$.
\end{definition}

$\Mst(\uh;c)$ in \eqref{eq:muhS} is evaluated at the query
control $c$: the anchor function is fixed and its residual at control
$c$ is computable, so an anchor remains usable at every $c$, with
degradation quantified by \cref{as:cert}(iii); with
$\mathcal A_k=\emptyset$ all hatted quantities reduce to
\cref{def:assembled}.  \oh{For $\ell=2$ \vtz{(see \cref{as:cert})} the anchored majorants
\eqref{eq:muhS}\vtz{, \eqref{eq:muhV}} are formed componentwise,
$\norm{\uh-\uth(c)}_X$ being the vector of component norms.}%

\begin{restatable}[Anchored certificates]{theorem}{thmanchored}\label{thm:T1}
Let \cref{as:cert} hold and let $\mathcal A_k$ be any set of anchors.
At every $c\in\Cad$ with $\val=1$: (i) (\emph{validity})
$|\Jth(c)-\Jh(c)|\le\etahJ(c)$ and $\norm{\gth(c)-\nabla\Jh(c)}_2\le\etahg(c)$;
(ii) (\emph{dominance}) $\etahJ\le\etaJ$ and $\etahg\le\etag$: anchoring
never loosens a certificate, and every gate that passes without anchors
passes with them; (iii) (\emph{persistence}) for every anchor
$\Mst(\uh;c)\le\delta_a+\varsigma(\norm{c-c_a})$; (iv) (\emph{anchored
value and gradient}) $|J(\uh,c_a)-\Jh(c_a)|\le\etaJa(c_a)$ and
$\norm{\ga-\nabla\Jh(c_a)}_2\le\etaga(c_a)$.
\end{restatable}

Surrogate and anchor branches may live on different quadrature grids
(\cref{lem:transfer}), and a state-only anchor sharpens $\etahJ$ while
leaving $\etahg$ to the surrogate (\cref{app:transfer}), which is
exactly what a value-limited iteration needs.%

\subsection{The certified trust-region iteration}\label{sec:algorithm}
\label{sec:base}
Given $c_k\in\Cad$ and a radius $\Delta_k>0$, with \vtz{acceptance thresholds}
$0<\eta_1\le\eta_2<1$, \vtz{radius factors} $0<\gamma_s<1<\gamma_e$, Cauchy fraction
$\beta\in(0,1]$\oh{, radius cap $\Delta_{\max}\in[\Delta_0,\infty]$,} and a tolerance $\tol>0$, one iteration in the default
surrogate mode follows the loop D--E--F--G of \cref{fig:overview}
(the complete pseudo-code is \cref{alg:sacpitr} in \cref{app:algorithm}):
it refines the surrogate until the gradient gate at the center
(\cref{fig:overview}E)%
\begin{equation}\label{eq:ggate}
\etahg(c_k)\ \le\ \max\bigl\{\kappa_g\min(\chit(c_k),\Delta_k),\
\kappa_g\tol\bigr\}
\end{equation}
holds; minimizes the model $m_k=\Jth$ over $\{c_k+s\in\Cad:\norm s\le\Delta_k\}$
(\cref{fig:overview}F)
with a general \vtz{non-linear programming (NLP)} solver, keeping the better of its point and the best
point on the projected Cauchy arc $t\mapsto\Pc(c_k-t\gth(c_k))$, so that
$\pred_k:=m_k(c_k)-m_k(c_k+s_k)\ge\beta\,[\text{Cauchy decrease}]$
(\cref{thm:cauchy}) whatever the NLP returned; refines until the
value gate at both endpoints $\etahJ(c_k),\etahJ(c_k+s_k)\le
\kappa_J\pred_k$ holds; and accepts iff the certified ratio (\cref{fig:overview}G)%
\begin{equation}\label{eq:rho}
\hat\rho_k:=\frac{\bigl(\Jth(c_k)-\Jth(c_k+s_k)\bigr)
-\etahJ(c_k)-\etahJ(c_k+s_k)}{\pred_k}\ \ge\ \eta_1,
\end{equation}
with $\Delta_{k+1}=\oh{\min\{\gamma_e\Delta_k,\Delta_{\max}\}}$ if $\hat\rho_k\ge\eta_2$,
$\Delta_{k+1}=\Delta_k$ if $\eta_1\le\hat\rho_k<\eta_2$, and
$\Delta_{k+1}=\gamma_s\Delta_k$ otherwise.  The run terminates with a certificate when the terminal test
$\chit(c_k)+\etahg(c_k)\le\tol$ holds (\cref{thm:T5}); every certified
iterate is stored and the run returns the one with the best certified
terminal bound.  The gate constants \vtz{satisfy (\cref{lem:accept})}%
\begin{equation}\label{eq:smallness}
\kappa_g\le\beta(1-\eta_2)/16,\qquad\kappa_J\le(1-\eta_2)/8\vtz{.}
\end{equation}

\subsection{Anchored mode: a certified first-order correction}
\label{sec:modeA}
When a gradient anchor is created at $c_a=c_k$ (event E$_g$ below) and
the anchored terminal test $\chia+\etaga(c_k)\le\tol$ fails, the algorithm enters mode A at that center: the model
becomes%
\begin{equation}\label{eq:modelA}
m^A_k(c):=\Jth(c)+\ip{\ga-\gth(c_k)}{\,c-c_k},
\end{equation}
\begin{vtzpart}whose gradient at $c_k$ is the anchored gradient $\ga$ and whose Hessian
equals that of $\Jth$.  The model criticality is
$\chia:=\norm{\Pc(c_k-\ga)-c_k}$, the gradient gate tests the computable
$\etaga(c_k)$, and the value gate and \eqref{eq:rho} are unchanged (they
use the surrogate values $\Jth$ with the anchored certificates
$\etahJ$).  The anchor persists through rejections (no re-solve) and mode A
ends with the first accepted step.  Model \eqref{eq:modelA} is the
additive first-order correction of \citet{Alexandrov98}, with consistency
certified against the PDE within $\etaga(c_k)$ rather than enforced
against a high-fidelity model treated as truth.\end{vtzpart}%

\subsection{Certificate-based solve policy}
\label{sec:events}
\begin{vtzpart}A step can be blocked by the objective certificate (the ratio \eqref{eq:rho}
fails although the raw decrease was fine) or by the gradient certificate (the
gate \eqref{eq:ggate} or the terminal test fails although $\chit$ is small), and
each has a matching solve (\cref{fig:overview}G).  The value event E$_J$ creates a
state anchor after $n_{\mathrm{ns}}$ consecutive rejections caused by objective
certificate widths.  The gradient event E$_g$ creates a gradient anchor when
refinement has not reduced the gradient-certificate deficit for $n_g$ iterations,
then tests anchored termination and otherwise starts mode A.  These two
events, within a budget of $N_{\max}$ events, are the full solve policy
(\cref{def:events}, \cref{alg:sacpitr,alg:events}).  Once the budget is spent, the
run continues without solves and returns its best certified bound.\end{vtzpart}%

\section{Theoretical guarantees}\label{sec:theory}

\begin{vtzpart}The theoretical results apply to both surrogate mode and mode A, since both
modes share the convergence requirements: bounded model curvature, attainable
gates, and a fraction of the projected Cauchy decrease (\cref{def:modeuniform}).
\Cref{thm:T1,thm:descent,thm:T5} require only \cref{as:cert} and exactly
evaluated integrals (\cref{thm:T5} also requires a convex feasible set), whereas
\cref{thm:T3} is the only one that also needs the gates, their attainability, and
a bounded observed curvature (\cref{prop:observable}).
The labels of \cref{fig:overview} place these results along the method, where
small PDE and tangent residuals bound the state and sensitivity errors by
majorants (\cref{as:cert}) and the assembly turns the majorants into
certificates of the objective and the gradient (\cref{thm:assembly}).  Solver
anchors sharpen these certificates (\cref{thm:T1}), and valid certificates give
certified descent at every accepted step and certified criticality at the
returned point (\cref{thm:descent,thm:T5}).\end{vtzpart}%

\begin{restatable}[Guaranteed descent]{theorem}{thmdescent}\label{thm:descent}
If step $k$ is accepted by \eqref{eq:rho} (in either mode, with any
valid certificates $\etahJ$, and even if the network used at
$c_k+s_k$ differs from the one used at $c_k$), then
\[
\Jh(c_k)-\Jh(c_k+s_k)\ \ge\ \eta_1\pred_k\ >\ 0 .
\]
\end{restatable}
The true decrease is thus guaranteed but never observed: the
algorithm never evaluates $\Jh$.  Since \cref{thm:descent} uses only valid
value certificates and neither the gates nor the refinement budgets, it also
covers a step that is accepted after a refinement budget has run out with a
failing gate, and such a step loses only the progress guarantee of
\cref{thm:T3}.%

\begin{restatable}[Certified criticality]{theorem}{thmcrit}\label{thm:T5}
Let $c\in\Cad$ and let $g\in\mathbb R^p$ be \emph{any} vector with a
certified bound $\eta\ge\norm{g-\nabla\Jh(c)}_2$.  Then
$\bigl|\norm{\Pc(c-g)-c}-\chi(c)\bigr|\le\eta$; in particular
$\norm{\Pc(c-g)-c}+\eta\le\tol$ implies $\chi(c)\le\tol$.  Instances: $g=\gth(c)$, $\eta=\etahg(c)$ (surrogate mode) and $g=\ga$,
$\eta=\etaga(c)$ (anchored terminal test).
\end{restatable}

\begin{restatable}[Convergence]{theorem}{thmglobal}\label{thm:T3}
Let \cref{as:cert} and (A1)--(A3) of \cref{as:standing} hold, let $\Cad$ be nonempty
closed convex, let the gates be enforced with constants
\eqref{eq:smallness}, and let every step satisfy the projected Cauchy
decrease (\cref{thm:cauchy}) for its mode's model.  Then, whatever
events fire and in whatever order, provided each iteration's gates are
eventually satisfied ((A1) in surrogate mode; (A4) via
\cref{lem:passable} in mode A):
\begin{enumerate}[label=(\roman*),leftmargin=2em,itemsep=0pt,topsep=1pt]
\item with the floored gate \eqref{eq:ggate} the run reaches, or
returns a point with, certified criticality $\chi\le(1+\kappa_g)\tol$;
\item with the unfloored gate ($\kappa_g\tol$ removed) $\liminf_k\chi(c_k)=0$;
\item every accepted step decreases $\Jh$ by at least $\eta_1\pred_k$\vth{;
after the event budget is exhausted, (i)--(ii) apply to the remaining
zero-solve loop}.
\end{enumerate}
\end{restatable}
\begin{vtzpart}The claim actually made by a run is (i): certified $\tol$-criticality at
the returned point, verified a~posteriori by \cref{thm:T5}, and no run of
finite tolerance claims more.  The convergence proof follows classical
inexact-gradient trust-region theory
\citep{ConnGouldToint,HeinkenschlossVicente,Kouri13}, with the accuracy
conditions supplied by certificates instead of being postulated.
Assumption (A1) is exactly the hypothesis that refinement can meet them.
The curvature bound (A2) cannot be verified in advance, and therefore
\cref{prop:observable} restates \cref{thm:T3} conditionally on the
observed curvature $\khat$ staying bounded along the whole run.  A finite
run reports its running $\khat$ maximum, which shows that the hypothesis
has not failed so far but says nothing about later iterations.  Our
experiments are limited to at most $10$ iterations, so they exercise the
certificate layer (\cref{thm:T1,thm:descent,thm:T5}), not the asymptotic
statements of \cref{thm:T3}.  For a convex reduced objective the terminal
certificate also yields a certified distance to the optimizer
(\cref{thm:gap}), the ``certified gap'' of \cref{tab:validation}.\end{vtzpart}%

\section{Experiments}\label{sec:experiments}

\subsection{Setup}\label{sec:expsetup}
\begin{vtzpart}We run SA-CPITR on five cases with explicit constants and reference
solutions (\cref{app:cases}, \cref{tab:casedata}): linear elliptic (C1),
parabolic (C2), semilinear (C3), wave (C4), steady Burgers (C5) and, as an
extension, elliptic with a pointwise state constraint (C6), with $1$--$16$
control coefficients.  A $\tanh$ MLP with four hidden layers of width
$64$--$128$ takes $(x,c)$ as input, is trained offline on the weighted
state and tangent residual loss \eqref{eq:loss} and refined when a gate
fails.  The trust-region subproblem is solved by an interior-point NLP
with the projected Cauchy safeguard, and the parameters used are
$\tol=10^{-4}$, $\eta_1=0.1$, $\eta_2=0.75$, $\beta=1$, $N_{\max}=5$,
$\vartheta=\tfrac12$, $n_{\mathrm{ns}}=2$, $n_g=2$, iteration cap $10$.
Anchors come from classical discretizations (modal, Galerkin or spline
solvers) returning conforming reconstructions, so the same majorant
certifies them.  Solver cost is counted in anchor events and in PDE
solves: one for a state anchor, $1+p$ for a gradient anchor (two with the
unimplemented adjoint variant; \cref{rem:adjoint} and
\cref{app:expsolvers}).  Both budgets run the same code: $N_{\max}=0$ is
CPITR, the certified solver-free variant of the method and itself a
contribution of this paper.  External comparisons use a frozen PINN
surrogate (trained once and minimized as is) and the solver-in-the-loop
optimizer that produced the reference optima.\end{vtzpart}%

\begin{vtzpart}\paragraph{Implementation and verification.}
The implementation follows the theory with three simplifications made for
practicality: (i) every integral (the majorants, the objective and its gradient)
is evaluated on a fixed quadrature grid without a bound on the quadrature error
(\cref{sec:certificates}); (ii) refinement budgets are finite, and a step may be
computed after a budget is exhausted even when a gate fails; and (iii) C5's
mean-zero constraint also uses quadrature-evaluated coefficients
(\cref{app:exactsolver}).  A run is reported as certified when the terminal test
of \cref{thm:T5} holds with the certificates evaluated in this way inside the
loop.  The certificate at every returned point is then re-verified with exact
integration or continuum-valid enclosures (\cref{sec:expvalidity}), whereas the
in-loop layer (gates, acceptance ratio, descent) is grid-evaluated.
\Cref{tab:provenance} in \cref{app:audit} lists, for each theorem of
\cref{sec:certificates,sec:theory}, how the runs evaluate it and how it is
checked against ground truth.\end{vtzpart}%

\begin{table}[t]
{\footnotesize
\setlength{\tabcolsep}{3pt}
\caption{\vtz{\textbf{Summarized results} (seed $0$, $\tol=10^{-4}$, cap $10$).
crit.: terminal criticality (anch.: gradient anchor); feas.: C6 feasibility;
other statuses: stopping rules. bound: $\chit+\etahg$ or
$\chia+\etaga$; C6: optimality gap verified offline, not certified by
the method. diag.: diagnostic at the frozen surrogate's point.
PDE: solves during optimization, excluding later verification anchors;
wall clock: \cref{app:expsolvers}.}}
\label{tab:mainresults}
\begin{center}
\begin{tabular}{lr@{\hskip 5pt}lr@{\hskip 8pt}llrr}
\toprule
& frozen & \multicolumn{2}{c}{CPITR (solver-free, $N_{\max}=0$)} & \multicolumn{4}{c}{SA-CPITR (budget $5$)}\\
\cmidrule(lr){2-2}\cmidrule(lr){3-4}\cmidrule(lr){5-8}
 & \og{diag.} & status & bound & status & bound & event & PDE\\
\midrule
C1 & $2.78\cdot10^{-5}$ & \vred{crit.} & $4.16\cdot10^{-5}$ & \vred{crit.} & $4.16\cdot10^{-5}$ & --- & 0\\
C2 & $2.72\cdot10^{-2}$ & gap target & $1.77\cdot10^{-4}$ & \vred{crit.\ (anch.)} & $1.39\cdot10^{-6}$ & grad. & 3\\
C3 & $9.50\cdot10^{-4}$ & \vred{crit.} & $3.44\cdot10^{-5}$ & \vred{crit.} & $3.44\cdot10^{-5}$ & --- & 0\\
C4 & $8.72\cdot10^{-3}$ & max iters & $1.38\cdot10^{-4}$ & \vred{crit.\ (anch.)} & $3.62\cdot10^{-5}$ & grad. & 13\\
C5 & $1.54\cdot10^{-2}$ & futile & $2.27\cdot10^{-4}$ & \vred{crit.\ (anch.)} & $5.04\cdot10^{-5}$ & grad. & 17\\
C6 \oh{(ext.)} & $3.24\cdot10^{-4}$ & \vred{\oh{feas.}} & \vred{$5.43\cdot10^{-6}$} & \vred{\oh{feas.}} & \vred{$5.73\cdot10^{-6}$} & state & 1\\
\midrule
\multicolumn{2}{l}{\og{diag.\ $\le\tol$ on C1--C5: $1/5$}} & \multicolumn{2}{l}{\vred{crit.\ $2/5$},\ \ $0$ solves} & \multicolumn{4}{l}{\vred{crit.\ $5/5$},\ \ $3$ events ($33$ PDE solves)}\\
\bottomrule
\end{tabular}
\end{center}}
\end{table}

\subsection{Results}\label{sec:mainresults}
\begin{vtzpart}SA-CPITR certifies terminal criticality on all of C1--C5 with three anchor
events and $33$ PDE solves in total (\cref{tab:mainresults}).  CPITR
certifies C1 and C3 at zero solves and coincides with SA-CPITR where the
latter spends nothing.  On each remaining case, C2, C4 and C5, where it
does not certify, a single gradient anchor establishes the SA-CPITR
certificate.  On C6, both methods return certified feasible points
(\cref{thm:C6feas}, sharp margin; \cref{app:C6}), and every accepted step
decreases the true objective, but no criticality claim is made.  The
single state event SA-CPITR spends on C6 ($1$~PDE solve) does not change
this outcome.  Against the exact solution map, the returned objectives are
within $5.7\cdot10^{-6}$ (SA-CPITR) and $5.4\cdot10^{-6}$ (CPITR) of the
optimum, whereas the feasible control of the frozen surrogate is
$3.7\cdot10^{-4}$ above it; this optimality gap is verified offline and is
not a certificate of the method (\cref{app:C6}).\end{vtzpart}%

\begin{figure}[t]
\centering
\includegraphics[width=\textwidth]{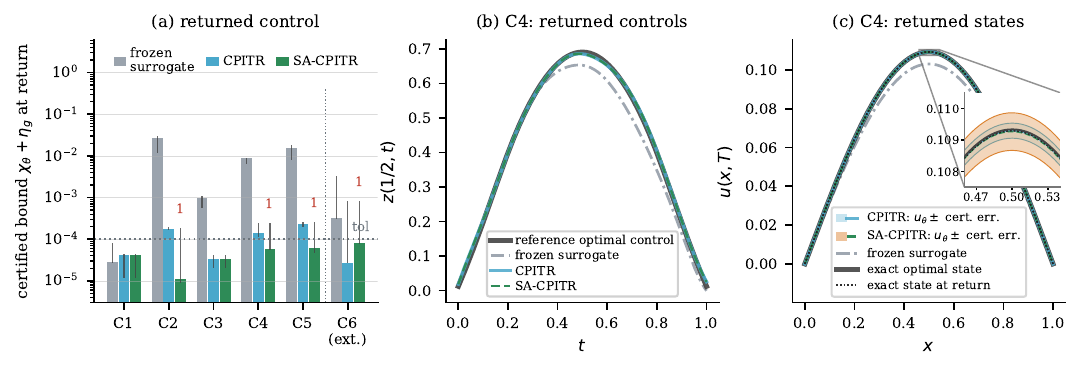}
\caption{\vsv{\textbf{Results comparison.}}  \vth{(a)~Certified
bound at the returned control (bars seed $0$, whiskers five seeds, red
digits anchor events); C6 (ext.): diagnostic on its inner set.}  \vsv{(b),~(c)~C4: returned controls and
states against the exact optimum, with the certified error bands of the
network states (\cref{app:groundtruth}).}}
\label{fig:results}
\end{figure}

\begin{figure}[t]
\centering
\includegraphics[width=\textwidth]{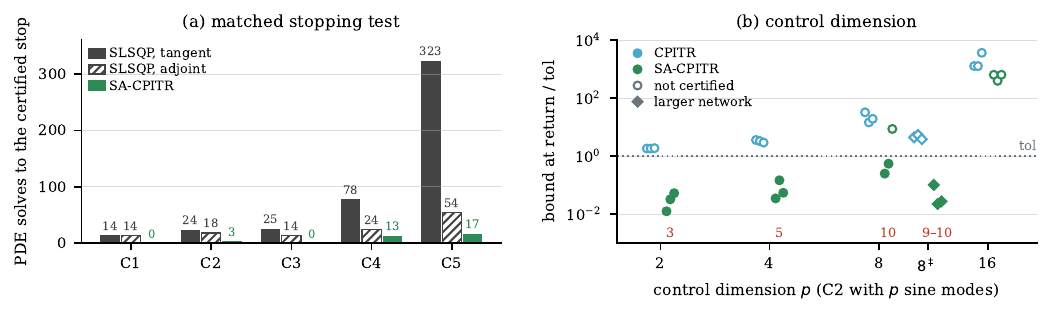}
\caption{\textbf{Cost and control dimension.}  (a)~PDE solves until the
certified stop $\chia+\etaga\le\tol$ on C1--C5 (C6 in \cref{app:matched}).
(b)~C2 with $p$ sine modes, bound at the returned control for three seeds and
PDE solves per certified SA-CPITR run (red digits), with $8^\ddagger$ for $p=8$
and a larger network (\cref{app:psweep}).}
\label{fig:costscaling}
\end{figure}

\begin{figure}[t]
\centering
\includegraphics[width=\textwidth]{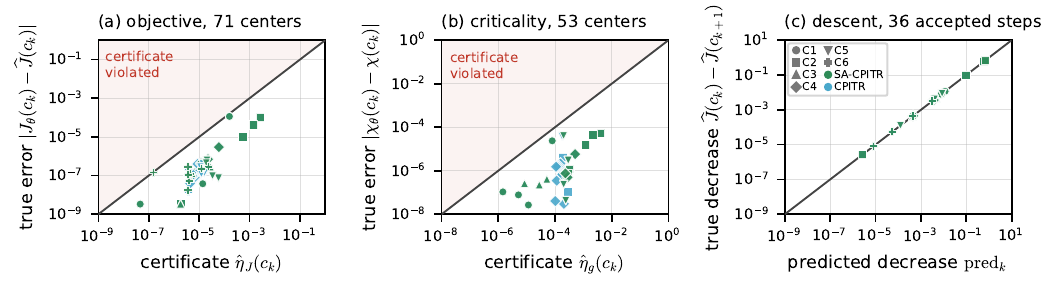}
\caption{\vsx{\textbf{Certificates against the truth} at every logged
iterate.}}
\label{fig:audit}
\end{figure}

\begin{vtzpart}\paragraph{Baselines and ablation.}\label{sec:expcompare}
A surrogate trained once, frozen and minimized by a plain gradient method stops
where its own criticality is between $4\cdot10^{-13}$ and $3\cdot10^{-9}$ on
C1--C5, but its certified criticality bound exceeds $\tol$ by a factor of about
$10$ to $270$ on four of the five cases (\cref{fig:results}a).  On C4, its control lies
$0.11$ from the reference optimum and its maximum state error is $6\cdot10^{-3}$,
compared with $3\cdot10^{-2}$ and $4\cdot10^{-5}$, respectively, for both CPITR
and SA-CPITR (\cref{fig:results}b,c).  A solver check after the run, which
solves for the state and its $p$ sensitivities at the returned control and
applies the terminal test of \cref{thm:T5}, certifies only C1 and C3 for the
frozen surrogate.  After CPITR the same check certifies all of C1--C5 with $40$
PDE solves, against $33$ for SA-CPITR, and CPITR takes $2.3$--$5.2$ times the
wall clock of SA-CPITR on C2, C4 and C5 (\cref{app:terminalonly}).
Stopped by the same certified test, the solver-in-the-loop optimizer that
computed the reference optima (SLSQP) needs $14/24/25/78/323$ PDE solves on
C1--C5 with tangent gradients and $14/18/14/24/54$ with adjoint gradients,
against $0/3/0/13/17$ for SA-CPITR (\cref{fig:costscaling}a).  With our cheap
reference solvers it is faster in wall clock for a single optimization, and
the offline training pays off once one solve costs more than $6$--$62$\,s, or
earlier when one training serves several optimizations (\cref{app:matched}).  In a $240$-run ablation over seeds, widths, training
budgets and surrogate quality (\cref{app:ablation}), adding solves never cost a
certificate: across $74$ paired configurations on C1--C5 ($64$ unique), SA-CPITR
certifies $53$ and CPITR $26$.  Overall, $27$ pairs are decided in favour of
SA-CPITR and none against, at $0.72$ of the solver-free wall clock and with at most
two anchor events per run.  The observed curvature of \cref{prop:observable}
stayed bounded in all runs (\cref{app:curv}).  On C2 with $p$ sine modes,
whose forcing frequency grows with $p$, all certificates stay valid, and
SA-CPITR certifies $3/3$ seeds at $p=2$ and $4$ and $2/3$ at $p=8$, or $3/3$
with a larger network, against none for CPITR.  At $p=16$ no seed certifies, but in two seeds the state
anchors let SA-CPITR return a true objective $229$ and $1266$ times below that
of CPITR, while $\etag$, which grows with $p$ at fixed network capacity and
shrinks with capacity, stays too large for a certificate
(\cref{fig:costscaling}b, \cref{app:psweep}).\end{vtzpart}%

\begin{vtzpart}\paragraph{Certificate validity against ground truth.}\label{sec:expvalidity}
The certificates are evaluated on a quadrature grid inside the loop, so we
separate the returned points, whose certificates are re-verified exactly,
from the in-loop layer, which is audited against ground truth.  Exact
integration reproduces the anchored certificates of C2, C4 and C5 to five
digits, and additional anchors placed after the run at the returned
controls of C1 and C3 give exact certificates of $4.00\cdot10^{-5}$ and
$2.63\cdot10^{-5}$ (\cref{app:exactsolver}); these post-run solves are
excluded from \cref{tab:mainresults}.  On C3 a continuum-valid evaluation
of the network certificate by cellwise interval enclosures gives
$3.46\cdot10^{-5}$ versus the grid value $3.44\cdot10^{-5}$.  A complete
C3 run with such enclosures in every certificate that enters a decision makes
the same decisions and returns the same control as on the grid, at $1.41$
times the wall clock, and grids refined up to $16$ times change no terminal
decision (\cref{app:quadloop}).  These
validation tests support the five SA-CPITR terminal claims independently
of the in-loop quadrature.  The grid-based audit (\cref{fig:audit} and
\cref{app:audit}) found valid objective bounds at all $71$ logged centers,
with at least $7\%$ slack, and valid criticality transfer at all $53$
C1--C5 centers.  Also, every accepted step decreased the true objective by
at least $\eta_1\pred_k$, and the returned points of all ten \mbox{C1--C5} arms
were $\tol$-critical.  Hence the gates, the acceptance ratio and the
per-step descent guarantee of the network branch are grid-evaluated and
audited, but not proved.  In addition, \cref{app:stress} shows
out-of-distribution tests of the method.  Paired runs that split at the
first mode-A entry show that mode A changes the solver cost and the stopping,
and that only the run with mode A certifies in two cases built with the
criticality at the anchor just below $\tol$ (\cref{app:modeAforks}).  Mode A
improves the returned design when the surrogate gradient is too flat or points
away from descent, and it can worsen it when the gradient is too
steep.\end{vtzpart}%

\section{Conclusion}\label{sec:conclusion}

\begin{vtzpart}SA-CPITR uses a posteriori majorants to determine when a learned PDE surrogate
supports an optimization decision and when a solver anchor is needed.  The same
bounds certify network and solver outputs.  The experiments show that a small
number of anchor events can establish terminal certificates that the solver-free
method does not obtain.

\paragraph{Limitations and future work.}
The experiments evaluate integrals by quadrature without bounds on its error and
use finite refinement budgets, so they validate the theory empirically.  Only C3
has a continuum-verified network terminal certificate; the other terminal claims
are verified with solver anchors (\cref{sec:expvalidity}).  A fully verified
implementation requires continuum-valid evaluation of both the network and the
solver branch inside the optimization loop (shown for the network branch on C3,
\cref{app:quadloop}), and a non-resetting allowance for
gate-failing steps, after which refinement continues until the gates hold.
Gradient anchors currently cost $1+p$ PDE solves; an adjoint-based certificate
(\cref{rem:adjoint}) would reduce this to one state and one adjoint solve.
Finally, the test problems are small by design, but the theory never uses the
dimension of $c$, so the next step is infinite-dimensional controls with
neural-operator surrogates.\end{vtzpart}%

\begin{vtzpart}
\section*{Reproducibility statement}
The code is available at \codeurl.  It contains the
implementation of SA-CPITR and of its solver-free variant CPITR, the six test
problems, the scripts that define every run of the paper, the logged records of
all runs, and scripts that regenerate all result figures and tables from these
records on a CPU.  The problem data, constants and reference solutions are given
in \cref{app:cases}, the full algorithm and its implementation in Appendix~E, and
the experimental protocol and hyperparameters in \cref{app:exp}; all proofs are
in Appendices~B and~C.
\end{vtzpart}

\begin{vtzpart}
\section*{AI use statement}
In this work, we used generative AI tools to formulate mathematical claims, to
provide ingredients for their proofs and to assist in writing the proofs, to
implement the method, to provide feedback on the design of the experiments, and
to help interpret the results.  We have not used generative AI tools to develop
the conceptual framework, to propose the research hypotheses or for translation,
and the generation of synthetic data sets, the cleaning and reformatting of data
sets and qualitative or thematic data analysis are not applicable to this work.
Additionally, we used generative AI tools to create and edit software code and
figures, to draft parts of the paper and edit it for readability, to search and
summarize the literature, and to format references.  We have reviewed all
AI-assisted work: the authors checked all theorems and proofs, tested the
implementation against classical reference solvers and exact solutions,
regenerated every reported number from the logged runs, and checked every
reference against its published version.  We take responsibility for the final
content of this work, including text, claims or artifacts produced with the aid
of generative AI.
\end{vtzpart}

\bibliography{refs_v21}

\begin{thebibliography}{117}
\providecommand{\natexlab}[1]{#1}
\providecommand{\url}[1]{\texttt{#1}}
\expandafter\ifx\csname urlstyle\endcsname\relax
  \providecommand{\doi}[1]{doi: #1}\else
  \providecommand{\doi}{doi: \begingroup \urlstyle{rm}\Url}\fi

\bibitem[Ainsworth \& Dong(2021)Ainsworth and Dong]{AinsworthDong21}
Mark Ainsworth and Justin Dong.
\newblock Galerkin neural networks: A framework for approximating variational
  equations with error control.
\newblock \emph{SIAM Journal on Scientific Computing}, 43\penalty0
  (4):\penalty0 A2474--A2501, 2021.
\newblock \doi{10.1137/20M1366587}.

\bibitem[Alexandrov et~al.(1998)Alexandrov, Dennis, Lewis, and
  Torczon]{Alexandrov98}
Natalia~M. Alexandrov, John~E. Dennis, Jr., Robert~Michael Lewis, and Virginia
  Torczon.
\newblock A trust-region framework for managing the use of approximation models
  in optimization.
\newblock \emph{Structural Optimization}, 15\penalty0 (1):\penalty0 16--23,
  1998.
\newblock \doi{10.1007/BF01197433}.

\bibitem[Anderson et~al.(2020)Anderson, Huchette, Ma, Tjandraatmadja, and
  Vielma]{Anderson20}
Ross Anderson, Joey Huchette, Will Ma, Christian Tjandraatmadja, and Juan~Pablo
  Vielma.
\newblock Strong mixed-integer programming formulations for trained neural
  networks.
\newblock \emph{Mathematical Programming}, 183\penalty0 (1--2):\penalty0 3--39,
  2020.
\newblock \doi{10.1007/s10107-020-01474-5}.

\bibitem[Arian et~al.(2000)Arian, Fahl, and Sachs]{ArianFahlSachs00}
Eyal Arian, Marco Fahl, and Ekkehard~W. Sachs.
\newblock Trust-region proper orthogonal decomposition for flow control.
\newblock {ICASE} Report 2000-25, Institute for Computer Applications in
  Science and Engineering ({ICASE}), NASA Langley Research Center, Hampton, VA,
  2000.
\newblock URL \url{https://apps.dtic.mil/sti/pdfs/ADA377382.pdf}.
\newblock NASA/CR-2000-210124.

\bibitem[Bader et~al.(2016)Bader, K{\"a}rcher, Grepl, and Veroy]{Bader16}
Eduard Bader, Mark K{\"a}rcher, Martin~A. Grepl, and Karen Veroy.
\newblock Certified reduced basis methods for parametrized distributed elliptic
  optimal control problems with control constraints.
\newblock \emph{SIAM Journal on Scientific Computing}, 38\penalty0
  (6):\penalty0 A3921--A3946, 2016.
\newblock \doi{10.1137/16M1059898}.

\bibitem[Baker et~al.(2019)Baker, Alexander, Bremer, Hagberg, Kevrekidis, Najm,
  Parashar, Patra, Sethian, Wild, Willcox, and Lee]{BakerSciML19}
Nathan Baker, Frank Alexander, Timo Bremer, Aric Hagberg, Yannis Kevrekidis,
  Habib Najm, Manish Parashar, Abani Patra, James Sethian, Stefan Wild, Karen
  Willcox, and Steven Lee.
\newblock Workshop report on basic research needs for scientific machine
  learning: Core technologies for artificial intelligence.
\newblock Technical report, USDOE Office of Science (SC), Advanced Scientific
  Computing Research (ASCR), Washington, D.C., 2019.

\bibitem[Bandeira et~al.(2014)Bandeira, Scheinberg, and Vicente]{Bandeira14}
Afonso~S. Bandeira, Katya Scheinberg, and Lu\'is~N. Vicente.
\newblock Convergence of trust-region methods based on probabilistic models.
\newblock \emph{SIAM Journal on Optimization}, 24\penalty0 (3):\penalty0
  1238--1264, 2014.
\newblock \doi{10.1137/130915984}.

\bibitem[Banholzer et~al.(2022)Banholzer, Keil, Mechelli, Ohlberger, Schindler,
  and Volkwein]{BanholzerEtAl22}
Stefan Banholzer, Tim Keil, Luca Mechelli, Mario Ohlberger, Felix Schindler,
  and Stefan Volkwein.
\newblock An adaptive projected {Newton} non-conforming dual approach for
  trust-region reduced basis approximation of {PDE}-constrained parameter
  optimization.
\newblock \emph{Pure and Applied Functional Analysis}, 7\penalty0 (5):\penalty0
  1561--1596, 2022.
\newblock URL \url{https://arxiv.org/abs/2012.11653}.

\bibitem[Baraldi \& Kouri(2023)Baraldi and Kouri]{BaraldiKouri23}
Robert~J. Baraldi and Drew~P. Kouri.
\newblock A proximal trust-region method for nonsmooth optimization with
  inexact function and gradient evaluations.
\newblock \emph{Mathematical Programming}, 201\penalty0 (1--2):\penalty0
  559--598, 2023.
\newblock \doi{10.1007/s10107-022-01915-3}.

\bibitem[Barrault et~al.(2004)Barrault, Maday, Nguyen, and Patera]{Barrault04}
Maxime Barrault, Yvon Maday, Ngoc~Cuong Nguyen, and Anthony~T. Patera.
\newblock An ``empirical interpolation'' method: application to efficient
  reduced-basis discretization of partial differential equations.
\newblock \emph{Comptes Rendus Math\'ematique}, 339\penalty0 (9):\penalty0
  667--672, 2004.
\newblock \doi{10.1016/j.crma.2004.08.006}.

\bibitem[Barry-Straume et~al.(2026)Barry-Straume, Sarshar, Popov, and
  Sandu]{BarryStraume26}
Jostein Barry-Straume, Arash Sarshar, Andrey~A. Popov, and Adrian Sandu.
\newblock Physics-informed neural networks for {PDE}-constrained optimization
  and control.
\newblock \emph{Communications on Applied Mathematics and Computation},
  8\penalty0 (4):\penalty0 1283--1306, 2026.
\newblock \doi{10.1007/s42967-025-00499-x}.
\newblock Published online 2025.

\bibitem[Becker et~al.(2000)Becker, Kapp, and Rannacher]{BKR00}
Roland Becker, Hartmut Kapp, and Rolf Rannacher.
\newblock Adaptive finite element methods for optimal control of partial
  differential equations: Basic concept.
\newblock \emph{SIAM Journal on Control and Optimization}, 39\penalty0
  (1):\penalty0 113--132, 2000.
\newblock \doi{10.1137/S0363012999351097}.

\bibitem[Berrone et~al.(2022)Berrone, Canuto, and Pintore]{Berrone22}
Stefano Berrone, Claudio Canuto, and Moreno Pintore.
\newblock Solving {PDEs} by variational physics-informed neural networks: an a
  posteriori error analysis.
\newblock \emph{Annali dell'Universit\`a di Ferrara}, 68\penalty0 (2):\penalty0
  575--595, 2022.
\newblock \doi{10.1007/s11565-022-00441-6}.

\bibitem[Blanchet et~al.(2019)Blanchet, Cartis, Menickelly, and
  Scheinberg]{BlanchetEtAl19}
Jose Blanchet, Coralia Cartis, Matt Menickelly, and Katya Scheinberg.
\newblock Convergence rate analysis of a stochastic trust-region method via
  supermartingales.
\newblock \emph{{INFORMS} Journal on Optimization}, 1\penalty0 (2):\penalty0
  92--119, 2019.
\newblock \doi{10.1287/ijoo.2019.0016}.

\bibitem[Brookes et~al.(2019)Brookes, Park, and Listgarten]{Brookes19}
David Brookes, Hahnbeom Park, and Jennifer Listgarten.
\newblock Conditioning by adaptive sampling for robust design.
\newblock In \emph{Proceedings of the 36th International Conference on Machine
  Learning}, volume~97 of \emph{Proceedings of Machine Learning Research}, pp.\
   773--782. PMLR, 2019.
\newblock URL \url{https://proceedings.mlr.press/v97/brookes19a.html}.

\bibitem[Calamai \& Mor{\'e}(1987)Calamai and Mor{\'e}]{CalamaiMore87}
Paul~H. Calamai and Jorge~J. Mor{\'e}.
\newblock Projected gradient methods for linearly constrained problems.
\newblock \emph{Mathematical Programming}, 39\penalty0 (1):\penalty0 93--116,
  1987.
\newblock \doi{10.1007/BF02592073}.

\bibitem[Canuto et~al.(2009)Canuto, Tonn, and Urban]{CanutoTonnUrban09}
Claudio Canuto, Timo Tonn, and Karsten Urban.
\newblock A posteriori error analysis of the reduced basis method for nonaffine
  parametrized nonlinear {PDEs}.
\newblock \emph{SIAM Journal on Numerical Analysis}, 47\penalty0 (3):\penalty0
  2001--2022, 2009.
\newblock \doi{10.1137/080724812}.

\bibitem[Cao et~al.(2023)Cao, O'Leary-Roseberry, Jha, Oden, and
  Ghattas]{CaoEtAl23}
Lianghao Cao, Thomas O'Leary-Roseberry, Prashant~K. Jha, J.~Tinsley Oden, and
  Omar Ghattas.
\newblock Residual-based error correction for neural operator accelerated
  infinite-dimensional {Bayesian} inverse problems.
\newblock \emph{Journal of Computational Physics}, 486:\penalty0 112104, 2023.
\newblock \doi{10.1016/j.jcp.2023.112104}.

\bibitem[Cao et~al.(2024)Cao, Berahas, and Scheinberg]{CaoBerahasScheinberg24}
Liyuan Cao, Albert~S. Berahas, and Katya Scheinberg.
\newblock First- and second-order high probability complexity bounds for
  trust-region methods with noisy oracles.
\newblock \emph{Mathematical Programming}, 207\penalty0 (1--2):\penalty0
  55--106, 2024.
\newblock \doi{10.1007/s10107-023-01999-5}.

\bibitem[Carter(1991)]{Carter}
Richard~G. Carter.
\newblock On the global convergence of trust region algorithms using inexact
  gradient information.
\newblock \emph{SIAM Journal on Numerical Analysis}, 28\penalty0 (1):\penalty0
  251--265, 1991.
\newblock \doi{10.1137/0728014}.

\bibitem[Casas(1986)]{Casas86}
Eduardo Casas.
\newblock Control of an elliptic problem with pointwise state constraints.
\newblock \emph{SIAM Journal on Control and Optimization}, 24\penalty0
  (6):\penalty0 1309--1318, 1986.
\newblock \doi{10.1137/0324078}.

\bibitem[Casas \& Tr{\"o}ltzsch(2015)Casas and
  Tr{\"o}ltzsch]{CasasTroeltzsch15}
Eduardo Casas and Fredi Tr{\"o}ltzsch.
\newblock Second order optimality conditions and their role in {PDE} control.
\newblock \emph{Jahresbericht der Deutschen Mathematiker-Vereinigung},
  117\penalty0 (1):\penalty0 3--44, 2015.
\newblock \doi{10.1365/s13291-014-0109-3}.

\bibitem[Cazenave \& Haraux(1998)Cazenave and Haraux]{CazenaveHaraux98}
Thierry Cazenave and Alain Haraux.
\newblock \emph{An Introduction to Semilinear Evolution Equations}, volume~13
  of \emph{Oxford Lecture Series in Mathematics and its Applications}.
\newblock Oxford University Press, Oxford, 1998.
\newblock \doi{10.1093/oso/9780198502777.001.0001}.
\newblock Translated by Yvan Martel.

\bibitem[Ceccon et~al.(2022)Ceccon, Jalving, Haddad, Thebelt, Tsay, Laird, and
  Misener]{Ceccon22OMLT}
Francesco Ceccon, Jordan Jalving, Joshua Haddad, Alexander Thebelt, Calvin
  Tsay, Carl~D. Laird, and Ruth Misener.
\newblock {OMLT}: Optimization \& machine learning toolkit.
\newblock \emph{Journal of Machine Learning Research}, 23\penalty0
  (349):\penalty0 1--8, 2022.
\newblock URL \url{https://jmlr.org/papers/v23/22-0277.html}.

\bibitem[Chen et~al.(2018)Chen, Menickelly, and Scheinberg]{ChenMenickelly18}
Ruobing Chen, Matt Menickelly, and Katya Scheinberg.
\newblock Stochastic optimization using a trust-region method and random
  models.
\newblock \emph{Mathematical Programming}, 169\penalty0 (2):\penalty0 447--487,
  2018.
\newblock \doi{10.1007/s10107-017-1141-8}.

\bibitem[Cheng \& Na(2024)Cheng and Na]{ChengNa24}
Xiaoran Cheng and Sen Na.
\newblock Physics-informed neural networks with trust-region sequential
  quadratic programming.
\newblock \emph{arXiv preprint arXiv:2409.10777}, 2024.

\bibitem[Cheng et~al.(2025)Cheng, Li, Wang, Huang, Zhang, Hao, and Su]{Cheng25}
Ze~Cheng, Zhuoyu Li, Xiaoqiang Wang, Jianing Huang, Zhizhou Zhang, Zhongkai
  Hao, and Hang Su.
\newblock Accelerating {PDE}-constrained optimization by the derivative of
  neural operators.
\newblock In \emph{Proceedings of the 42nd International Conference on Machine
  Learning}, volume 267 of \emph{Proceedings of Machine Learning Research},
  pp.\  10090--10105. PMLR, 2025.
\newblock URL \url{https://proceedings.mlr.press/v267/cheng25f.html}.

\bibitem[Conn et~al.(2000)Conn, Gould, and Toint]{ConnGouldToint}
Andrew~R. Conn, Nicholas I.~M. Gould, and Philippe~L. Toint.
\newblock \emph{Trust-Region Methods}, volume~1 of \emph{MPS-SIAM Series on
  Optimization}.
\newblock SIAM, Philadelphia, 2000.
\newblock \doi{10.1137/1.9780898719857}.

\bibitem[Czarnecki et~al.(2017)Czarnecki, Osindero, Jaderberg, Swirszcz, and
  Pascanu]{CzarneckiEtAl17}
Wojciech~M. Czarnecki, Simon Osindero, Max Jaderberg, Grzegorz Swirszcz, and
  Razvan Pascanu.
\newblock Sobolev training for neural networks.
\newblock In \emph{Advances in Neural Information Processing Systems},
  volume~30, 2017.
\newblock URL
  \url{https://proceedings.neurips.cc/paper/2017/hash/758a06618c69880a6cee5314ee42d52f-Abstract.html}.

\bibitem[De~Ryck \& Mishra(2024)De~Ryck and Mishra]{DeRyckMishra24}
Tim De~Ryck and Siddhartha Mishra.
\newblock Numerical analysis of physics-informed neural networks and related
  models in physics-informed machine learning.
\newblock \emph{Acta Numerica}, 33:\penalty0 633--713, 2024.
\newblock \doi{10.1017/S0962492923000089}.

\bibitem[Demo et~al.(2023)Demo, Strazzullo, and Rozza]{Demo23}
Nicola Demo, Maria Strazzullo, and Gianluigi Rozza.
\newblock An extended physics informed neural network for preliminary analysis
  of parametric optimal control problems.
\newblock \emph{Computers \& Mathematics with Applications}, 143:\penalty0
  383--396, 2023.
\newblock \doi{10.1016/j.camwa.2023.05.004}.

\bibitem[Dontchev \& Rockafellar(2014)Dontchev and
  Rockafellar]{DontchevRockafellar}
Asen~L. Dontchev and R.~Tyrrell Rockafellar.
\newblock \emph{Implicit Functions and Solution Mappings: A View from
  Variational Analysis}.
\newblock Springer Series in Operations Research and Financial Engineering.
  Springer, New York, 2nd edition, 2014.
\newblock \doi{10.1007/978-1-4939-1037-3}.

\bibitem[Eiras et~al.(2024)Eiras, Bibi, Bunel, Dvijotham, Torr, and
  Kumar]{Eiras24}
Francisco Eiras, Adel Bibi, Rudy~R. Bunel, Krishnamurthy~Dj Dvijotham, Philip
  Torr, and M.~Pawan Kumar.
\newblock Efficient error certification for physics-informed neural networks.
\newblock In \emph{Proceedings of the 41st International Conference on Machine
  Learning}, volume 235 of \emph{Proceedings of Machine Learning Research},
  pp.\  12318--12347. PMLR, 2024.
\newblock URL \url{https://proceedings.mlr.press/v235/eiras24a.html}.

\bibitem[Ernst et~al.(2025)Ernst, Rekatsinas, and
  Urban]{ErnstRekatsinasUrban25}
Lewin Ernst, Nikolaos Rekatsinas, and Karsten Urban.
\newblock A posteriori certification for physics-informed neural networks.
\newblock \emph{arXiv preprint arXiv:2502.20336v1}, 2025.

\bibitem[Evans(2010)]{Evans}
Lawrence~C. Evans.
\newblock \emph{Partial Differential Equations}, volume~19 of \emph{Graduate
  Studies in Mathematics}.
\newblock American Mathematical Society, Providence, RI, 2nd edition, 2010.
\newblock \doi{10.1090/gsm/019}.

\bibitem[Fahl \& Sachs(2003)Fahl and Sachs]{FahlSachs03}
Marco Fahl and Ekkehard~W. Sachs.
\newblock Reduced order modelling approaches to {PDE}-constrained optimization
  based on proper orthogonal decomposition.
\newblock In Lorenz~T. Biegler, Matthias Heinkenschloss, Omar Ghattas, and Bart
  van Bloemen~Waanders (eds.), \emph{Large-Scale {PDE}-Constrained
  Optimization}, volume~30 of \emph{Lecture Notes in Computational Science and
  Engineering}, pp.\  268--280. Springer, Berlin, Heidelberg, 2003.
\newblock \doi{10.1007/978-3-642-55508-4_16}.

\bibitem[Fanaskov et~al.(2024)Fanaskov, Yu, Rudikov, and Oseledets]{Fanaskov24}
Vladimir Fanaskov, Tianchi Yu, Alexander Rudikov, and Ivan Oseledets.
\newblock Astral: training physics-informed neural networks with error
  majorants.
\newblock \emph{arXiv preprint arXiv:2406.02645}, 2024.
\newblock ICLR 2026 Workshop on AI and Partial Differential Equations.

\bibitem[Fannjiang \& Listgarten(2020)Fannjiang and
  Listgarten]{FannjiangListgarten20}
Clara Fannjiang and Jennifer Listgarten.
\newblock Autofocused oracles for model-based design.
\newblock In \emph{Advances in Neural Information Processing Systems},
  volume~33, pp.\  12945--12956, 2020.
\newblock URL
  \url{https://proceedings.neurips.cc/paper/2020/hash/972cda1e62b72640cb7ac702714a115f-Abstract.html}.

\bibitem[Fischetti \& Jo(2018)Fischetti and Jo]{FischettiJo18}
Matteo Fischetti and Jason Jo.
\newblock Deep neural networks and mixed integer linear optimization.
\newblock \emph{Constraints}, 23\penalty0 (3):\penalty0 296--309, 2018.
\newblock \doi{10.1007/s10601-018-9285-6}.

\bibitem[Forrester \& Keane(2009)Forrester and Keane]{ForresterKeane09}
Alexander I.~J. Forrester and Andy~J. Keane.
\newblock Recent advances in surrogate-based optimization.
\newblock \emph{Progress in Aerospace Sciences}, 45\penalty0 (1-3):\penalty0
  50--79, 2009.
\newblock \doi{10.1016/j.paerosci.2008.11.001}.

\bibitem[Gratton et~al.(2008)Gratton, Sartenaer, and Toint]{Gratton08}
Serge Gratton, Annick Sartenaer, and Philippe~L. Toint.
\newblock Recursive trust-region methods for multiscale nonlinear optimization.
\newblock \emph{SIAM Journal on Optimization}, 19\penalty0 (1):\penalty0
  414--444, 2008.
\newblock \doi{10.1137/050623012}.

\bibitem[Grisvard(2011)]{Grisvard}
Pierre Grisvard.
\newblock \emph{Elliptic Problems in Nonsmooth Domains}, volume~69 of
  \emph{Classics in Applied Mathematics}.
\newblock SIAM, Philadelphia, 2011.
\newblock \doi{10.1137/1.9781611972030}.
\newblock Reprint of the 1985 original.

\bibitem[Gr{\"u}ndler et~al.(2026)Gr{\"u}ndler, Maibaum, and
  Petersen]{GruendlerMaibaumPetersen26}
Johannes Gr{\"u}ndler, Moritz Maibaum, and Philipp Petersen.
\newblock Certified and accurate computation of function space norms of deep
  neural networks.
\newblock \emph{arXiv preprint arXiv:2603.06431}, 2026.

\bibitem[Haasdonk et~al.(2023)Haasdonk, Kleikamp, Ohlberger, Schindler, and
  Wenzel]{Haasdonk23}
Bernard Haasdonk, Hendrik Kleikamp, Mario Ohlberger, Felix Schindler, and
  Tizian Wenzel.
\newblock A new certified hierarchical and adaptive {RB}-{ML}-{ROM} surrogate
  model for parametrized {PDE}s.
\newblock \emph{SIAM Journal on Scientific Computing}, 45\penalty0
  (3):\penalty0 A1039--A1065, 2023.
\newblock \doi{10.1137/22M1493318}.

\bibitem[Hao et~al.(2023)Hao, Ying, Su, Zhu, Song, and Cheng]{Hao23}
Zhongkai Hao, Chengyang Ying, Hang Su, Jun Zhu, Jian Song, and Ze~Cheng.
\newblock Bi-level physics-informed neural networks for {PDE} constrained
  optimization using {B}royden's hypergradients.
\newblock In \emph{International Conference on Learning Representations
  (ICLR)}, 2023.
\newblock URL \url{https://openreview.net/forum?id=kkpL4zUXtiw}.

\bibitem[Haugen et~al.(2025)Haugen, Stepanenko, and
  Hansen]{HaugenStepanenkoHansen25}
Emil Haugen, Alexei Stepanenko, and Anders~C. Hansen.
\newblock Trustworthy {AI} in numerics: On verification algorithms for neural
  network-based {PDE} solvers.
\newblock \emph{arXiv preprint arXiv:2509.26122}, 2025.

\bibitem[Heinkenschloss \& Vicente(2002)Heinkenschloss and
  Vicente]{HeinkenschlossVicente}
Matthias Heinkenschloss and Lu\'is~N. Vicente.
\newblock Analysis of inexact trust-region {SQP} algorithms.
\newblock \emph{SIAM Journal on Optimization}, 12\penalty0 (2):\penalty0
  283--302, 2002.
\newblock \doi{10.1137/S1052623499361543}.

\bibitem[Hillebrecht \& Unger(2022)Hillebrecht and Unger]{HillebrechtUnger}
Birgit Hillebrecht and Benjamin Unger.
\newblock Certified machine learning: {A} posteriori error estimation for
  physics-informed neural networks.
\newblock In \emph{2022 International Joint Conference on Neural Networks
  (IJCNN)}, pp.\  1--8, 2022.
\newblock \doi{10.1109/IJCNN55064.2022.9892569}.

\bibitem[Hillebrecht \& Unger(2025)Hillebrecht and Unger]{HillebrechtUnger25}
Birgit Hillebrecht and Benjamin Unger.
\newblock Rigorous a posteriori error bounds for {PDE}-defined {PINNs}.
\newblock \emph{IEEE Transactions on Neural Networks and Learning Systems},
  36\penalty0 (1):\penalty0 1583--1593, 2025.
\newblock \doi{10.1109/TNNLS.2023.3335837}.

\bibitem[Hinterm{\"u}ller \& Hoppe(2008)Hinterm{\"u}ller and
  Hoppe]{HintermuellerHoppe08}
M.~Hinterm{\"u}ller and R.~H.~W. Hoppe.
\newblock Goal-oriented adaptivity in control constrained optimal control of
  partial differential equations.
\newblock \emph{{SIAM} Journal on Control and Optimization}, 47\penalty0
  (4):\penalty0 1721--1743, 2008.
\newblock \doi{10.1137/070683891}.

\bibitem[Hinterm{\"u}ller \& Kunisch(2006)Hinterm{\"u}ller and
  Kunisch]{HintermullerKunisch}
Michael Hinterm{\"u}ller and Karl Kunisch.
\newblock Feasible and noninterior path-following in constrained minimization
  with low multiplier regularity.
\newblock \emph{SIAM Journal on Control and Optimization}, 45\penalty0
  (4):\penalty0 1198--1221, 2006.
\newblock \doi{10.1137/050637480}.

\bibitem[Hinze et~al.(2009)Hinze, Pinnau, Ulbrich, and Ulbrich]{HPUU}
Michael Hinze, Ren\'e Pinnau, Michael Ulbrich, and Stefan Ulbrich.
\newblock \emph{Optimization with {PDE} Constraints}, volume~23 of
  \emph{Mathematical Modelling: Theory and Applications}.
\newblock Springer, Dordrecht, 2009.
\newblock \doi{10.1007/978-1-4020-8839-1}.

\bibitem[Holl et~al.(2020)Holl, Koltun, and Thuerey]{Holl20}
Philipp Holl, Vladlen Koltun, and Nils Thuerey.
\newblock Learning to control {PDE}s with differentiable physics.
\newblock In \emph{International Conference on Learning Representations
  (ICLR)}, 2020.
\newblock URL \url{https://openreview.net/forum?id=HyeSin4FPB}.

\bibitem[Hsieh et~al.(2019)Hsieh, Zhao, Eismann, Mirabella, and
  Ermon]{HsiehEtAl19}
Jun-Ting Hsieh, Shengjia Zhao, Stephan Eismann, Lucia Mirabella, and Stefano
  Ermon.
\newblock Learning neural {PDE} solvers with convergence guarantees.
\newblock In \emph{International Conference on Learning Representations
  ({ICLR})}, 2019.
\newblock URL \url{https://openreview.net/forum?id=rklaWn0qK7}.

\bibitem[Huang et~al.(2020)Huang, Wang, and Yang]{HuangWangYang20}
Jianguo Huang, Haoqin Wang, and Haizhao Yang.
\newblock {Int-Deep}: A deep learning initialized iterative method for
  nonlinear problems.
\newblock \emph{Journal of Computational Physics}, 419:\penalty0 109675, 2020.
\newblock \doi{10.1016/j.jcp.2020.109675}.

\bibitem[Hwang et~al.(2022)Hwang, Lee, Shin, and Hwang]{Hwang22}
Rakhoon Hwang, Jae~Yong Lee, Jin~Young Shin, and Hyung~Ju Hwang.
\newblock Solving {PDE}-constrained control problems using operator learning.
\newblock \emph{Proceedings of the AAAI Conference on Artificial Intelligence},
  36\penalty0 (4):\penalty0 4504--4512, 2022.
\newblock \doi{10.1609/aaai.v36i4.20373}.

\bibitem[Jha(2024)]{Jha24}
Prashant~K. Jha.
\newblock Residual-based error corrector operator to enhance accuracy and
  reliability of neural operator surrogates of nonlinear variational
  boundary-value problems.
\newblock \emph{Computer Methods in Applied Mechanics and Engineering},
  419:\penalty0 116595, 2024.
\newblock \doi{10.1016/j.cma.2023.116595}.

\bibitem[K{\"a}rcher \& Grepl(2014)K{\"a}rcher and Grepl]{KaercherGrepl14}
Mark K{\"a}rcher and Martin~A. Grepl.
\newblock A certified reduced basis method for parametrized elliptic optimal
  control problems.
\newblock \emph{ESAIM: Control, Optimisation and Calculus of Variations},
  20\penalty0 (2):\penalty0 416--441, 2014.
\newblock \doi{10.1051/cocv/2013069}.

\bibitem[K{\"a}rcher et~al.(2018)K{\"a}rcher, Tokoutsi, Grepl, and
  Veroy]{Kaercher18}
Mark K{\"a}rcher, Zoi Tokoutsi, Martin~A. Grepl, and Karen Veroy.
\newblock Certified reduced basis methods for parametrized elliptic optimal
  control problems with distributed controls.
\newblock \emph{Journal of Scientific Computing}, 75\penalty0 (1):\penalty0
  276--307, 2018.
\newblock \doi{10.1007/s10915-017-0539-z}.

\bibitem[Kartmann et~al.(2024)Kartmann, Keil, Ohlberger, Volkwein, and
  Kaltenbacher]{Kartmann24}
Michael Kartmann, Tim Keil, Mario Ohlberger, Stefan Volkwein, and Barbara
  Kaltenbacher.
\newblock Adaptive reduced basis trust region methods for parameter
  identification problems.
\newblock \emph{Computational Science and Engineering}, 1\penalty0
  (1):\penalty0 3, 2024.
\newblock \doi{10.1007/s44207-024-00002-z}.

\bibitem[Keil \& Ohlberger(2024)Keil and Ohlberger]{KeilOhlberger24}
Tim Keil and Mario Ohlberger.
\newblock A relaxed localized trust-region reduced basis approach for
  optimization of multiscale problems.
\newblock \emph{{ESAIM}: Mathematical Modelling and Numerical Analysis},
  58\penalty0 (1):\penalty0 79--105, 2024.
\newblock \doi{10.1051/m2an/2023089}.

\bibitem[Keil et~al.(2021)Keil, Mechelli, Ohlberger, Schindler, and
  Volkwein]{Keil21}
Tim Keil, Luca Mechelli, Mario Ohlberger, Felix Schindler, and Stefan Volkwein.
\newblock A non-conforming dual approach for adaptive trust-region reduced
  basis approximation of {PDE}-constrained parameter optimization.
\newblock \emph{ESAIM: Mathematical Modelling and Numerical Analysis},
  55\penalty0 (3):\penalty0 1239--1269, 2021.
\newblock \doi{10.1051/m2an/2021019}.

\bibitem[Keil et~al.(2022)Keil, Kleikamp, Lorentzen, Oguntola, and
  Ohlberger]{Keil22}
Tim Keil, Hendrik Kleikamp, Rolf~J. Lorentzen, Micheal~B. Oguntola, and Mario
  Ohlberger.
\newblock Adaptive machine learning-based surrogate modeling to accelerate
  {PDE}-constrained optimization in enhanced oil recovery.
\newblock \emph{Advances in Computational Mathematics}, 48\penalty0
  (6):\penalty0 73, 2022.
\newblock \doi{10.1007/s10444-022-09981-z}.

\bibitem[Kochkov et~al.(2021)Kochkov, Smith, Alieva, Wang, Brenner, and
  Hoyer]{KochkovEtAl21}
Dmitrii Kochkov, Jamie~A. Smith, Ayya Alieva, Qing Wang, Michael~P. Brenner,
  and Stephan Hoyer.
\newblock Machine learning--accelerated computational fluid dynamics.
\newblock \emph{Proceedings of the National Academy of Sciences}, 118\penalty0
  (21):\penalty0 e2101784118, 2021.
\newblock \doi{10.1073/pnas.2101784118}.

\bibitem[Kouri \& Ridzal(2018)Kouri and Ridzal]{KouriRidzal18}
Drew~P. Kouri and Denis Ridzal.
\newblock Inexact trust-region methods for {PDE}-constrained optimization.
\newblock In Harbir Antil, Drew~P. Kouri, Martin-D. Lacasse, and Denis Ridzal
  (eds.), \emph{Frontiers in {PDE}-Constrained Optimization}, volume 163 of
  \emph{The IMA Volumes in Mathematics and its Applications}, pp.\  83--121.
  Springer, New York, NY, 2018.
\newblock \doi{10.1007/978-1-4939-8636-1_3}.

\bibitem[Kouri et~al.(2013)Kouri, Heinkenschloss, Ridzal, and van
  Bloemen~Waanders]{Kouri13}
Drew~P. Kouri, Matthias Heinkenschloss, Denis Ridzal, and Bart~G. van
  Bloemen~Waanders.
\newblock A trust-region algorithm with adaptive stochastic collocation for
  {PDE} optimization under uncertainty.
\newblock \emph{SIAM Journal on Scientific Computing}, 35\penalty0
  (4):\penalty0 A1847--A1879, 2013.
\newblock \doi{10.1137/120892362}.

\bibitem[Kouri et~al.(2014)Kouri, Heinkenschloss, Ridzal, and van
  Bloemen~Waanders]{Kouri14}
Drew~P. Kouri, Matthias Heinkenschloss, Denis Ridzal, and Bart~G. van
  Bloemen~Waanders.
\newblock Inexact objective function evaluations in a trust-region algorithm
  for {PDE}-constrained optimization under uncertainty.
\newblock \emph{SIAM Journal on Scientific Computing}, 36\penalty0
  (6):\penalty0 A3011--A3029, 2014.
\newblock \doi{10.1137/140955665}.

\bibitem[Kovachki et~al.(2023)Kovachki, Li, Liu, Azizzadenesheli, Bhattacharya,
  Stuart, and Anandkumar]{Kovachki23}
Nikola Kovachki, Zongyi Li, Burigede Liu, Kamyar Azizzadenesheli, Kaushik
  Bhattacharya, Andrew Stuart, and Anima Anandkumar.
\newblock Neural operator: Learning maps between function spaces with
  applications to {PDEs}.
\newblock \emph{Journal of Machine Learning Research}, 24\penalty0
  (89):\penalty0 1--97, 2023.
\newblock URL \url{https://jmlr.org/papers/v24/21-1524.html}.

\bibitem[Krishnapriyan et~al.(2021)Krishnapriyan, Gholami, Zhe, Kirby, and
  Mahoney]{Krishnapriyan21}
Aditi~S. Krishnapriyan, Amir Gholami, Shandian Zhe, Robert~M. Kirby, and
  Michael~W. Mahoney.
\newblock Characterizing possible failure modes in physics-informed neural
  networks.
\newblock In \emph{Advances in Neural Information Processing Systems},
  volume~34, pp.\  26548--26560, 2021.
\newblock URL
  \url{https://proceedings.neurips.cc/paper/2021/hash/df438e5206f31600e6ae4af72f2725f1-Abstract.html}.

\bibitem[Kumar \& Levine(2020)Kumar and Levine]{KumarLevine20}
Aviral Kumar and Sergey Levine.
\newblock Model inversion networks for model-based optimization.
\newblock In \emph{Advances in Neural Information Processing Systems},
  volume~33, pp.\  5126--5137, 2020.
\newblock URL
  \url{https://proceedings.neurips.cc/paper/2020/hash/373e4c5d8edfa8b74fd4b6791d0cf6dc-Abstract.html}.

\bibitem[Lanthaler et~al.(2022)Lanthaler, Mishra, and
  Karniadakis]{LanthalerMishraKarniadakis22}
Samuel Lanthaler, Siddhartha Mishra, and George~E. Karniadakis.
\newblock Error estimates for {DeepONets}: a deep learning framework in
  infinite dimensions.
\newblock \emph{Transactions of Mathematics and Its Applications}, 6\penalty0
  (1):\penalty0 tnac001, 2022.
\newblock \doi{10.1093/imatrm/tnac001}.

\bibitem[Lions \& Magenes(1972)Lions and Magenes]{LionsMagenes72}
Jacques-Louis Lions and Enrico Magenes.
\newblock \emph{Non-Homogeneous Boundary Value Problems and Applications,
  Vol.~{I}}, volume 181 of \emph{Die Grundlehren der mathematischen
  Wissenschaften}.
\newblock Springer, Berlin, Heidelberg, 1972.
\newblock \doi{10.1007/978-3-642-65161-8}.

\bibitem[Lu et~al.(2021{\natexlab{a}})Lu, Jin, Pang, Zhang, and
  Karniadakis]{Lu21DeepONet}
Lu~Lu, Pengzhan Jin, Guofei Pang, Zhongqiang Zhang, and George~Em Karniadakis.
\newblock Learning nonlinear operators via {DeepONet} based on the universal
  approximation theorem of operators.
\newblock \emph{Nature Machine Intelligence}, 3\penalty0 (3):\penalty0
  218--229, 2021{\natexlab{a}}.
\newblock \doi{10.1038/s42256-021-00302-5}.

\bibitem[Lu et~al.(2021{\natexlab{b}})Lu, Pestourie, Yao, Wang, Verdugo, and
  Johnson]{LuHardConstraints21}
Lu~Lu, Rapha{\"e}l Pestourie, Wenjie Yao, Zhicheng Wang, Francesc Verdugo, and
  Steven~G. Johnson.
\newblock Physics-informed neural networks with hard constraints for inverse
  design.
\newblock \emph{SIAM Journal on Scientific Computing}, 43\penalty0
  (6):\penalty0 B1105--B1132, 2021{\natexlab{b}}.
\newblock \doi{10.1137/21M1397908}.

\bibitem[Luo et~al.(2025)Luo, O'Leary-Roseberry, Chen, and
  Ghattas]{Luo25DINOOUU}
Dingcheng Luo, Thomas O'Leary-Roseberry, Peng Chen, and Omar Ghattas.
\newblock Efficient {PDE}-constrained optimization under high-dimensional
  uncertainty using derivative-informed neural operators.
\newblock \emph{SIAM Journal on Scientific Computing}, 47\penalty0
  (4):\penalty0 C899--C931, 2025.
\newblock \doi{10.1137/23M157956X}.

\bibitem[March \& Willcox(2012)March and Willcox]{MarchWillcox12}
Andrew March and Karen Willcox.
\newblock Provably convergent multifidelity optimization algorithm not
  requiring high-fidelity derivatives.
\newblock \emph{{AIAA} Journal}, 50\penalty0 (5):\penalty0 1079--1089, 2012.
\newblock \doi{10.2514/1.J051125}.

\bibitem[Markidis(2021)]{Markidis21}
Stefano Markidis.
\newblock The old and the new: Can physics-informed deep-learning replace
  traditional linear solvers?
\newblock \emph{Frontiers in Big Data}, 4:\penalty0 669097, 2021.
\newblock \doi{10.3389/fdata.2021.669097}.

\bibitem[Meidner \& Vexler(2007)Meidner and Vexler]{MeidnerVexler07}
Dominik Meidner and Boris Vexler.
\newblock Adaptive space-time finite element methods for parabolic optimization
  problems.
\newblock \emph{{SIAM} Journal on Control and Optimization}, 46\penalty0
  (1):\penalty0 116--142, 2007.
\newblock \doi{10.1137/060648994}.

\bibitem[Minakowski \& Richter(2023)Minakowski and
  Richter]{MinakowskiRichter23}
P.~Minakowski and T.~Richter.
\newblock A priori and a posteriori error estimates for the {Deep Ritz} method
  applied to the {Laplace} and {Stokes} problem.
\newblock \emph{Journal of Computational and Applied Mathematics},
  421:\penalty0 114845, 2023.
\newblock \doi{10.1016/j.cam.2022.114845}.

\bibitem[Mishra \& Molinaro(2023)Mishra and Molinaro]{MishraMolinaro23}
Siddhartha Mishra and Roberto Molinaro.
\newblock Estimates on the generalization error of physics-informed neural
  networks for approximating {PDEs}.
\newblock \emph{IMA Journal of Numerical Analysis}, 43\penalty0 (1):\penalty0
  1--43, 2023.
\newblock \doi{10.1093/imanum/drab093}.

\bibitem[Mowlavi \& Nabi(2023)Mowlavi and Nabi]{MowlaviNabi23}
Saviz Mowlavi and Saleh Nabi.
\newblock Optimal control of {PDE}s using physics-informed neural networks.
\newblock \emph{Journal of Computational Physics}, 473:\penalty0 111731, 2023.
\newblock \doi{10.1016/j.jcp.2022.111731}.

\bibitem[Muzalevskiy \& Repin(2023)Muzalevskiy and Repin]{Muzalevskiy}
A.~V. Muzalevskiy and S.~I. Repin.
\newblock A posteriori error control of approximate solutions to boundary value
  problems found by neural networks.
\newblock \emph{Journal of Mathematical Sciences}, 273\penalty0 (4):\penalty0
  492--510, 2023.
\newblock \doi{10.1007/s10958-023-06516-9}.

\bibitem[O'Leary-Roseberry et~al.(2024)O'Leary-Roseberry, Chen, Villa, and
  Ghattas]{OLearyRoseberry24DINO}
Thomas O'Leary-Roseberry, Peng Chen, Umberto Villa, and Omar Ghattas.
\newblock Derivative-informed neural operator: An efficient framework for
  high-dimensional parametric derivative learning.
\newblock \emph{Journal of Computational Physics}, 496:\penalty0 112555, 2024.
\newblock \doi{10.1016/j.jcp.2023.112555}.

\bibitem[Pazy(1983)]{Pazy83}
A.~Pazy.
\newblock \emph{Semigroups of Linear Operators and Applications to Partial
  Differential Equations}, volume~44 of \emph{Applied Mathematical Sciences}.
\newblock Springer, New York, 1983.
\newblock \doi{10.1007/978-1-4612-5561-1}.

\bibitem[Peherstorfer et~al.(2018)Peherstorfer, Willcox, and
  Gunzburger]{Peherstorfer18}
Benjamin Peherstorfer, Karen Willcox, and Max Gunzburger.
\newblock Survey of multifidelity methods in uncertainty propagation,
  inference, and optimization.
\newblock \emph{SIAM Review}, 60\penalty0 (3):\penalty0 550--591, 2018.
\newblock \doi{10.1137/16M1082469}.

\bibitem[Qian et~al.(2017)Qian, Grepl, Veroy, and Willcox]{Qian17}
Elizabeth Qian, Martin Grepl, Karen Veroy, and Karen Willcox.
\newblock A certified trust region reduced basis approach to {PDE}-constrained
  optimization.
\newblock \emph{SIAM Journal on Scientific Computing}, 39\penalty0
  (5):\penalty0 S434--S460, 2017.
\newblock \doi{10.1137/16M1081981}.

\bibitem[Raissi et~al.(2019)Raissi, Perdikaris, and Karniadakis]{Raissi19}
Maziar Raissi, Paris Perdikaris, and George~E. Karniadakis.
\newblock Physics-informed neural networks: A deep learning framework for
  solving forward and inverse problems involving nonlinear partial differential
  equations.
\newblock \emph{Journal of Computational Physics}, 378:\penalty0 686--707,
  2019.
\newblock \doi{10.1016/j.jcp.2018.10.045}.

\bibitem[Repin(2000)]{Repin00}
Sergey Repin.
\newblock A posteriori error estimation for variational problems with uniformly
  convex functionals.
\newblock \emph{Mathematics of Computation}, 69\penalty0 (230):\penalty0
  481--500, 2000.
\newblock \doi{10.1090/S0025-5718-99-01190-4}.

\bibitem[Repin(2008)]{Repin08}
Sergey Repin.
\newblock \emph{A Posteriori Estimates for Partial Differential Equations},
  volume~4 of \emph{Radon Series on Computational and Applied Mathematics}.
\newblock De Gruyter, Berlin, 2008.
\newblock \doi{10.1515/9783110203042}.

\bibitem[Robinson(1980)]{Robinson80}
Stephen~M. Robinson.
\newblock Strongly regular generalized equations.
\newblock \emph{Mathematics of Operations Research}, 5\penalty0 (1):\penalty0
  43--62, 1980.
\newblock \doi{10.1287/moor.5.1.43}.

\bibitem[Robinson et~al.(2008)Robinson, Eldred, Willcox, and
  Haimes]{RobinsonEtAl08}
T.~D. Robinson, M.~S. Eldred, K.~E. Willcox, and R.~Haimes.
\newblock Surrogate-based optimization using multifidelity models with variable
  parameterization and corrected space mapping.
\newblock \emph{{AIAA} Journal}, 46\penalty0 (11):\penalty0 2814--2822, 2008.
\newblock \doi{10.2514/1.36043}.

\bibitem[Roth et~al.(2022)Roth, Schr{\"o}der, and Wick]{RothSchroederWick22}
Julian Roth, Max Schr{\"o}der, and Thomas Wick.
\newblock Neural network guided adjoint computations in dual weighted residual
  error estimation.
\newblock \emph{SN Applied Sciences}, 4\penalty0 (2):\penalty0 62, 2022.
\newblock \doi{10.1007/s42452-022-04938-9}.

\bibitem[Schweidtmann \& Mitsos(2019)Schweidtmann and
  Mitsos]{SchweidtmannMitsos19}
Artur~M. Schweidtmann and Alexander Mitsos.
\newblock Deterministic global optimization with artificial neural networks
  embedded.
\newblock \emph{Journal of Optimization Theory and Applications}, 180\penalty0
  (3):\penalty0 925--948, 2019.
\newblock \doi{10.1007/s10957-018-1396-0}.

\bibitem[Shin et~al.(2020)Shin, Darbon, and
  Karniadakis]{ShinDarbonKarniadakis20}
Yeonjong Shin, J{\'e}r{\^o}me Darbon, and George~Em Karniadakis.
\newblock On the convergence of physics informed neural networks for linear
  second-order elliptic and parabolic type {PDEs}.
\newblock \emph{Communications in Computational Physics}, 28\penalty0
  (5):\penalty0 2042--2074, 2020.
\newblock \doi{10.4208/cicp.OA-2020-0193}.

\bibitem[Shukla et~al.(2024)Shukla, Oommen, Peyvan, Penwarden, Plewacki, Bravo,
  Ghoshal, Kirby, and Karniadakis]{Shukla24}
Khemraj Shukla, Vivek Oommen, Ahmad Peyvan, Michael Penwarden, Nicholas
  Plewacki, Luis Bravo, Anindya Ghoshal, Robert~M. Kirby, and George~Em
  Karniadakis.
\newblock Deep neural operators as accurate surrogates for shape optimization.
\newblock \emph{Engineering Applications of Artificial Intelligence},
  129:\penalty0 107615, 2024.
\newblock \doi{10.1016/j.engappai.2023.107615}.

\bibitem[Son et~al.(2023)Son, Jang, Han, and Hwang]{SonEtAl23}
Hwijae Son, Jin~Woo Jang, Woo~Jin Han, and Hyung~Ju Hwang.
\newblock Sobolev training for physics-informed neural networks.
\newblock \emph{Communications in Mathematical Sciences}, 21\penalty0
  (6):\penalty0 1679--1705, 2023.
\newblock \doi{10.4310/CMS.2023.v21.n6.a11}.

\bibitem[Song et~al.(2024)Song, Yuan, and Yue]{Song24ADMMPINN}
Yongcun Song, Xiaoming Yuan, and Hangrui Yue.
\newblock The {ADMM}-{PINNs} algorithmic framework for nonsmooth
  {PDE}-constrained optimization: A deep learning approach.
\newblock \emph{SIAM Journal on Scientific Computing}, 46\penalty0
  (6):\penalty0 C659--C687, 2024.
\newblock \doi{10.1137/23M1566935}.

\bibitem[Sun \& Nocedal(2023)Sun and Nocedal]{SunNocedal23}
Shigeng Sun and Jorge Nocedal.
\newblock A trust region method for noisy unconstrained optimization.
\newblock \emph{Mathematical Programming}, 202\penalty0 (1--2):\penalty0
  445--472, 2023.
\newblock \doi{10.1007/s10107-023-01941-9}.

\bibitem[Temam(1977)]{Temam77}
Roger Temam.
\newblock \emph{{Navier--Stokes} Equations: Theory and Numerical Analysis},
  volume~2 of \emph{Studies in Mathematics and its Applications}.
\newblock North-Holland, Amsterdam, 1977.

\bibitem[Trabucco et~al.(2021)Trabucco, Kumar, Geng, and
  Levine]{Trabucco21COMs}
Brandon Trabucco, Aviral Kumar, Xinyang Geng, and Sergey Levine.
\newblock Conservative objective models for effective offline model-based
  optimization.
\newblock In \emph{Proceedings of the 38th International Conference on Machine
  Learning}, volume 139 of \emph{Proceedings of Machine Learning Research},
  pp.\  10358--10368. PMLR, 2021.
\newblock URL \url{https://proceedings.mlr.press/v139/trabucco21a.html}.

\bibitem[Trabucco et~al.(2022)Trabucco, Geng, Kumar, and
  Levine]{Trabucco22DesignBench}
Brandon Trabucco, Xinyang Geng, Aviral Kumar, and Sergey Levine.
\newblock Design-bench: Benchmarks for data-driven offline model-based
  optimization.
\newblock In \emph{Proceedings of the 39th International Conference on Machine
  Learning}, volume 162 of \emph{Proceedings of Machine Learning Research},
  pp.\  21658--21676. PMLR, 2022.
\newblock URL \url{https://proceedings.mlr.press/v162/trabucco22a.html}.

\bibitem[Tr{\"o}ltzsch(2010)]{Troeltzsch}
Fredi Tr{\"o}ltzsch.
\newblock \emph{Optimal Control of Partial Differential Equations: Theory,
  Methods and Applications}, volume 112 of \emph{Graduate Studies in
  Mathematics}.
\newblock American Mathematical Society, Providence, RI, 2010.
\newblock \doi{10.1090/gsm/112}.

\bibitem[Um et~al.(2020)Um, Brand, Fei, Holl, and Thuerey]{UmEtAl20}
Kiwon Um, Robert Brand, Yun~(Raymond) Fei, Philipp Holl, and Nils Thuerey.
\newblock Solver-in-the-loop: Learning from differentiable physics to interact
  with iterative {PDE}-solvers.
\newblock In \emph{Advances in Neural Information Processing Systems},
  volume~33, pp.\  6111--6122, 2020.
\newblock URL
  \url{https://proceedings.neurips.cc/paper/2020/hash/43e4e6a6f341e00671e123714de019a8-Abstract.html}.

\bibitem[Veroy \& Patera(2005)Veroy and Patera]{VeroyPatera05}
Karen Veroy and Anthony~T. Patera.
\newblock Certified real-time solution of the parametrized steady
  incompressible {Navier--Stokes} equations: rigorous reduced-basis a
  posteriori error bounds.
\newblock \emph{International Journal for Numerical Methods in Fluids},
  47\penalty0 (8--9):\penalty0 773--788, 2005.
\newblock \doi{10.1002/fld.867}.

\bibitem[Wang et~al.(2021{\natexlab{a}})Wang, Bhouri, and
  Perdikaris]{WangBhouriPerdikaris21}
Sifan Wang, Mohamed~Aziz Bhouri, and Paris Perdikaris.
\newblock Fast {PDE}-constrained optimization via self-supervised operator
  learning.
\newblock \emph{arXiv preprint arXiv:2110.13297}, 2021{\natexlab{a}}.
\newblock \doi{10.48550/arXiv.2110.13297}.

\bibitem[Wang et~al.(2021{\natexlab{b}})Wang, Wang, and
  Perdikaris]{WangWangPerdikaris21}
Sifan Wang, Hanwen Wang, and Paris Perdikaris.
\newblock Learning the solution operator of parametric partial differential
  equations with physics-informed {DeepONets}.
\newblock \emph{Science Advances}, 7\penalty0 (40):\penalty0 eabi8605,
  2021{\natexlab{b}}.
\newblock \doi{10.1126/sciadv.abi8605}.

\bibitem[Wang et~al.(2022)Wang, Yu, and Perdikaris]{WangYuPerdikaris}
Sifan Wang, Xinling Yu, and Paris Perdikaris.
\newblock When and why {PINNs} fail to train: A neural tangent kernel
  perspective.
\newblock \emph{Journal of Computational Physics}, 449:\penalty0 110768, 2022.
\newblock \doi{10.1016/j.jcp.2021.110768}.

\bibitem[Xu et~al.(2020)Xu, Shi, Zhang, Wang, Chang, Huang, Kailkhura, Lin, and
  Hsieh]{XuEtAl20}
Kaidi Xu, Zhouxing Shi, Huan Zhang, Yihan Wang, Kai-Wei Chang, Minlie Huang,
  Bhavya Kailkhura, Xue Lin, and Cho-Jui Hsieh.
\newblock Automatic perturbation analysis for scalable certified robustness and
  beyond.
\newblock In \emph{Advances in Neural Information Processing Systems},
  volume~33, pp.\  1129--1141, 2020.
\newblock URL
  \url{https://proceedings.neurips.cc/paper/2020/hash/0cbc5671ae26f67871cb914d81ef8fc1-Abstract.html}.

\bibitem[Xu \& Darve(2021)Xu and Darve]{XuDarve21}
Kailai Xu and Eric Darve.
\newblock Trust region method for coupled systems of {PDE} solvers and deep
  neural networks.
\newblock \emph{arXiv preprint arXiv:2105.07552}, 2021.

\bibitem[Yin et~al.(2024)Yin, Xiao, Tang, and Yang]{Yin24AONN}
Pengfei Yin, Guangqiang Xiao, Kejun Tang, and Chao Yang.
\newblock {AONN}: An adjoint-oriented neural network method for all-at-once
  solutions of parametric optimal control problems.
\newblock \emph{SIAM Journal on Scientific Computing}, 46\penalty0
  (1):\penalty0 C127--C153, 2024.
\newblock \doi{10.1137/22M154209X}.

\bibitem[Yu et~al.(2022)Yu, Lu, Meng, and Karniadakis]{YuEtAl22}
Jeremy Yu, Lu~Lu, Xuhui Meng, and George~Em Karniadakis.
\newblock Gradient-enhanced physics-informed neural networks for forward and
  inverse {PDE} problems.
\newblock \emph{Computer Methods in Applied Mechanics and Engineering},
  393:\penalty0 114823, 2022.
\newblock \doi{10.1016/j.cma.2022.114823}.

\bibitem[Yue \& Meerbergen(2013)Yue and Meerbergen]{Yue13}
Yao Yue and Karl Meerbergen.
\newblock Accelerating optimization of parametric linear systems by model order
  reduction.
\newblock \emph{SIAM Journal on Optimization}, 23\penalty0 (2):\penalty0
  1344--1370, 2013.
\newblock \doi{10.1137/120869171}.

\bibitem[Zahr \& Farhat(2015)Zahr and Farhat]{ZahrFarhat}
Matthew~J. Zahr and Charbel Farhat.
\newblock Progressive construction of a parametric reduced-order model for
  {PDE}-constrained optimization.
\newblock \emph{International Journal for Numerical Methods in Engineering},
  102\penalty0 (5):\penalty0 1111--1135, 2015.
\newblock \doi{10.1002/nme.4770}.

\bibitem[Zeinhofer et~al.(2025)Zeinhofer, Masri, and
  Mardal]{ZeinhoferMasriMardal25}
Marius Zeinhofer, Rami Masri, and Kent-Andr{\'e} Mardal.
\newblock A unified framework for the error analysis of physics-informed neural
  networks.
\newblock \emph{IMA Journal of Numerical Analysis}, 45\penalty0 (5):\penalty0
  2988--3025, 2025.
\newblock \doi{10.1093/imanum/drae081}.

\bibitem[Zhang et~al.(2024)Zhang, Kahana, Kopani{\v{c}}{\'a}kov{\'a}, Turkel,
  Ranade, Pathak, and Karniadakis]{ZhangEtAl24}
Enrui Zhang, Adar Kahana, Alena Kopani{\v{c}}{\'a}kov{\'a}, Eli Turkel,
  Rishikesh Ranade, Jay Pathak, and George~Em Karniadakis.
\newblock Blending neural operators and relaxation methods in {PDE} numerical
  solvers.
\newblock \emph{Nature Machine Intelligence}, 6\penalty0 (11):\penalty0
  1303--1313, 2024.
\newblock \doi{10.1038/s42256-024-00910-x}.

\bibitem[Ziems \& Ulbrich(2011)Ziems and Ulbrich]{ZiemsUlbrich}
J.~Carsten Ziems and Stefan Ulbrich.
\newblock Adaptive multilevel inexact {SQP} methods for {PDE}-constrained
  optimization.
\newblock \emph{SIAM Journal on Optimization}, 21\penalty0 (1):\penalty0 1--40,
  2011.
\newblock \doi{10.1137/080743160}.

\bibitem[Zuazua(2005)]{Zuazua05}
Enrique Zuazua.
\newblock Propagation, observation, and control of waves approximated by finite
  difference methods.
\newblock \emph{SIAM Review}, 47\penalty0 (2):\penalty0 197--243, 2005.
\newblock \doi{10.1137/S0036144503432862}.

\end{thebibliography}
\bibliographystyle{iclr2027_conference}

\clearpage
\appendix
\section*{Appendix overview}
The appendix contains the standing assumptions, full statements and
proofs of every result, the six instantiations, the implementation
layer, and all experimental details.  Restated results carry their
original numbers.

\begin{itemize}[leftmargin=2em,itemsep=1pt,topsep=2pt]
\item \cref{app:nomenclature}: nomenclature.
\item \cref{app:certproofs}: a proof map of \cref{sec:certificates,sec:theory},
and proofs of the certificate results of
\cref{sec:certificates} (assembly, anchoring, grid transfer).
\item \cref{app:theory}: standing assumptions; proofs of the
convergence theory of \cref{sec:theory}.
\item \cref{app:cases}: \oh{the five instantiations C1--C5 and the state-constrained extension C6} with explicit
constants.
\item \cref{app:events}: \vfi{the two solve events (\cref{def:events});} complete pseudo-code
(\cref{alg:sacpitr,alg:events}); mapping of the two events onto the
reference implementation.
\item \cref{app:exp}: experimental details, the audit of the theory against ground truth, \vth{the ground-truth comparison of every case}, the classical optimizer stopped by the same certified test, a run with validated certificates inside the loop, and additional figures.
\item \cref{app:ablation}: the $240$-run ablation study, the
\vsv{frozen-surrogate baseline} with a solver check after the run, and the
control dimension.
\item \cref{app:stress}: \vfo{surrogates out of distribution, where
mode A executes,} and paired runs that isolate the effect of mode A.
\item \cref{app:related}: related work.
\end{itemize}

\section{Nomenclature}\label{app:nomenclature}

{\footnotesize
\begin{longtable}{@{}p{4.2cm}p{6.9cm}p{2.0cm}@{}}
\caption{Symbols used throughout the paper.}\label{tab:nomenclature}\\
\toprule
symbol & meaning & where\\
\midrule
\endfirsthead
\multicolumn{3}{@{}l}{\cref{tab:nomenclature} (continued)}\\[2pt]
\toprule
symbol & meaning & where\\
\midrule
\endhead
\midrule
\multicolumn{3}{r@{}}{continued on the next page}\\
\endfoot
\bottomrule
\endlastfoot
\multicolumn{3}{@{}l}{Problem}\\
$\Om$, $Q=\Om\times(0,T)$ & spatial domain; space--time cylinder & \cref{sec:setting}\\
$c\in\mathbb R^p$, $\Cad$ & control coefficients; nonempty closed convex feasible set & \cref{sec:setting}\\
$z(c)=z_0+\sum_jc_j\varphi_j$ & parametrized control function & \cref{sec:setting}\\
$u(c)$, $w_j(c)=\partial_{c_j}u(c)$ & exact state and sensitivities & \cref{sec:setting}\\
$\Jh(c)=J(u(c),c)$, $\chi(c)$ & true reduced objective; true projected-gradient criticality & \cref{sec:setting}\\
$\Pc$ & Euclidean projection onto $\Cad$ ($1$-Lipschitz) & \cref{sec:setting}\\
$H$, \oh{$V\subset L^2(\Om)\subset V^*$} & separable Hilbert space of the tracking term; Gelfand triple & \cref{thm:assembly}\\
$\Osc$ & region of the pointwise state constraint (C6) & \cref{app:C6}\\
\multicolumn{3}{@{}l}{Surrogate}\\
$\uth(\cdot;c)$, $\wth j$ & parametric PINN state and its sensitivities (autodiff) & \cref{sec:setting}\\
$\Jth$, $\gth=\nabla\Jth$, $\chit$ & surrogate objective, gradient, criticality & \cref{sec:setting}\\
$r(v;c)$, $r_{V,j}(\omega;\cdot)$ & strong state residual; tangent residual of a candidate & \cref{app:cases}\\
\multicolumn{3}{@{}l}{Certificates}\\
$\Mst(v;c)$, $\Mtan j(\omega;c,v,\mu)$ & state and tangent majorant functionals (\cref{as:cert}) & \cref{sec:certificates}\\
$\muS(c)$, $\muV j(c)$ & majorants evaluated at the surrogate & \cref{def:surrcerts}\\
$\mathcal E_J$, $\mathcal E_{g,j}$ & assembly maps from majorants to objective/gradient bounds & \cref{thm:assembly}\\
$\etaJ$, $\etag$ & assembled surrogate certificates, $|\Jth-\Jh|\le\etaJ$, $\norm{\gth-\nabla\Jh}\le\etag$ & \cref{def:assembled}\\
$\val$ & validity flag ($0\Rightarrow$ certificate $=+\infty$) & \cref{as:cert}\\
$\varsigma$, $C_B$ & control-shift function and constant & \cref{as:cert}, \cref{tab:CB}\\
\multicolumn{3}{@{}l}{Anchors}\\
$a=(c_a,\uh,\{\wh j\},\delta_a,\{\delta_{a,j}\})$ & anchor: solver output with its own majorants & \cref{def:anchor}\\
$\mathcal A_k$ & anchors collected up to iteration $k$ & \cref{def:anchor}\\
$\muhS$, $\muhV j$, $\etahJ$, $\etahg$ & anchored majorants and certificates (minima over branches) & \cref{def:anchor}\\
$\ga$, $\etaga$, $\etaJa$, $\chia$ & anchored gradient, its certificate, anchored value certificate, anchored criticality & \cref{def:anchor}\\
\multicolumn{3}{@{}l}{Trust region}\\
$\Delta_k$, $s_k$, $m_k$ & radius, step, model ($\Jth$ in surrogate mode, $m^A_k$ in mode A) & \cref{sec:algorithm}\\
$\pred_k$, $\ared_k$, $\ared^-_k$ & predicted, true and certified decrease & \cref{sec:algorithm}, \cref{thm:descent}\\
$\hat\rho_k$, $\rho^{\mathrm{raw}}_k$ & certified and raw acceptance ratios & \eqref{eq:rho}, \cref{def:events}\\
$\eta_1,\eta_2,\gamma_s,\gamma_e$ & acceptance thresholds and radius factors & \cref{sec:base}\\
$\Delta_{\max}$ & radius cap & \cref{sec:base}\\
$\kappa_g$, $\kappa_J$, $\beta$ & gate constants and Cauchy fraction, \eqref{eq:smallness} & \cref{sec:base}\\
$\tol$ & target criticality tolerance & \cref{sec:base}\\
$\chi^m_k$, $g^m_k$ & model criticality and gradient at $c_k$ (either mode) & \cref{def:modeuniform}\\
$\kH$, $\khat^{\mathrm C}_k$, $\khat^{\mathrm s}_k$, $\khat$ & model curvature bound; observed arc/step curvature; their supremum & (A2), \eqref{eq:observed}\\
$L$, $J_{\inf}$ & Lipschitz constant of $\nabla\Jh$; lower bound of $\Jh$ & (A3)\\
$\zeta$, $\widehat\zeta$ & strong-monotonicity modulus of $\nabla\Jh$ (C1, C2, C4, C6) and its estimate & \cref{thm:gap}\\
\multicolumn{3}{@{}l}{Events}\\
$d_k$, $\tau_k$ & deficit of the gradient certificate and current demand & \cref{def:events}\\
E$_J$, E$_g$ & value-limited / gradient-limited events & \cref{def:events}\\
$N_{\max}$, $\vartheta$, $n_{\mathrm{ns}}$, $n_g$ & solve budget, gain factor, patience parameters & \cref{def:events}\\
\multicolumn{3}{@{}l}{Constants of the instantiations}\\
$\CF$ & sharp Friedrichs constant ($1/\pi$ on $(0,1)$, $1/(\pi\sqrt2)$ on $(0,1)^2$) & \cref{lem:friedrichs}\\
$D$, $a$, $\nu$ & diffusivity (C2), wave speed (C4), viscosity (C5) & \cref{app:cases}\\
$\kappa(d)$, $d_-$, $\kappa_{\mathrm{lin}}$ & Burgers coercivity margin, verified error radius, linearized margin & \cref{app:C5}\\
$\varepsilon_\infty$ & certified $L^\infty$ margin of the state constraint & \cref{app:C6}\\
\end{longtable}}
\section{Proofs and supporting results for \texorpdfstring{\cref{sec:certificates}}{Section \ref{sec:certificates}}}
\label{app:certproofs}

\begin{figure}[h]
\centering
\includegraphics{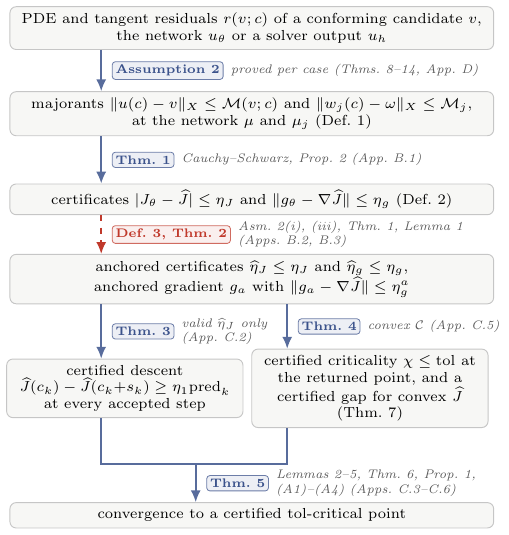}
\caption{\textbf{Proof map.}  The boxes follow the chain from the PDE residuals
to convergence, and each arrow carries the assumption or theorem that leads to
the next box, labelled as in \cref{fig:overview}.  Grey notes name the
hypotheses and earlier statements that each proof uses and the appendix that
contains it, and red marks the anchored certificates, which use solver
outputs.}
\label{fig:chain}
\end{figure}

\Cref{fig:chain} maps the chain of \cref{sec:certificates,sec:theory} from the PDE
residuals to convergence, with the hypotheses and earlier statements that each
proof uses and the appendix that contains it.

\subsection{Proof of the assembly theorem}\label{app:assembly}

\thmassembly*

\begin{proof}
\emph{(A), objective.}  Let $H$ be a separable Hilbert space; all
functions below are elements of $H$\oh{ (the concrete spaces of the
instantiations are recalled in \cref{rem:spaces} below)}.  With
$a:=v-u_d$, $b:=u-u_d$ and $a-b=v-u$, the polarization identity
$\norm a^2-\norm b^2=\ip{a+b}{a-b}$ gives
$J^v-\Jh=\tfrac12\ip{a+b}{a-b}$.  By Cauchy--Schwarz and
$\norm{a+b}\le2\norm a+\norm{a-b}$,
\[
|J^v-\Jh|\le\tfrac12\bigl(2\norm a+\norm{a-b}\bigr)\norm{a-b}
\le\tfrac12\bigl(2\norm a+\mu\bigr)\mu,
\]
using $\norm{a-b}=\norm{v-u}\le\mu$ and monotonicity of
$t\mapsto(2\norm a+t)t$ on $t\ge0$.  This is \eqref{eq:etaJ}.

\emph{(A), gradient.}  The reduced objective is differentiable with
$\partial_{c_j}\Jh=\ip{u-u_d}{w_j}+\alpha c_j$ (chain rule in $H$\oh{, justified for every instantiation by \cref{prop:ctrl2state}}).  The $\alpha c_j$ terms cancel against those of
$g^v_j$; adding and subtracting $\ip{u-u_d}{\omega_j}$,
\[
g^v_j-\partial_{c_j}\Jh=\ip{v-u}{\omega_j}+\ip{u-u_d}{\omega_j-w_j}.
\]
Cauchy--Schwarz bounds this by $\mu\norm{\omega_j}+\norm{u-u_d}\mu_j$,
and $\norm{u-u_d}\le\norm{v-u_d}+\mu$ yields \eqref{eq:etag}, whose
right-hand side involves only $v,\omega_j$ and the majorants.  Summing
squares gives the Euclidean bound.

\emph{(B).}  \begin{ohpart}
By hypothesis $u$ and the $w_j$ lie in $C([0,T];V)\cap C^1([0,T];L^2(\Om))$,
so $u(T),w_j(T)\in V\subset L^2(\Om)$ and $u_t(T),\partial_tw_j(T)\in L^2(\Om)$
are well defined (for the wave equation this is the energy regularity of
\cref{lem:wavegroup}, and the derivative identity is \cref{prop:ctrl2state}); the candidate $v$ is smooth.
\end{ohpart}
Apply the polarization step
of (A) in \oh{$L^2(\Om)$} separately to $\tfrac12\norm{u(T)-u_d}^2$ (with the bound
$\mu^{(0)}$) and to $\tfrac12\norm{u_t(T)}^2$ (with $u_d=0$ and the bound
$\mu^{(1)}$) and sum:
\begin{equation}\label{eq:etaJB}
|J^v-\Jh|\le\bigl(\norm{v(T)-u_d}+\tfrac12\mu^{(0)}\bigr)\mu^{(0)}
+\bigl(\norm{v_t(T)}+\tfrac12\mu^{(1)}\bigr)\mu^{(1)};
\end{equation}
the gradient statement is identical term by term,
with $\partial_{c_j}\Jh=\ip{u(T)-u_d}{w_j(T)}+\ip{u_t(T)}{\partial_tw_j(T)}
+\alpha c_j$.  Monotonicity in $\mu,\mu_j$ is inspected directly in
\eqref{eq:etaJ}--\eqref{eq:etaJB}.  Nothing in the argument uses the
dimension of $H$ or of $c$.
\end{proof}

\begin{remark}[The function spaces behind the templates]\label{rem:spaces}
\oh{For space--time tracking, $H=L^2(0,T;L^2(\Om))$ is the Bochner
space of strongly measurable $L^2(\Om)$-valued functions with
$\int_0^T\norm{u(t)}^2dt<\infty$, isometric to $L^2(Q)$; for the
second-order-in-time template, $V=H^1_0(\Om)$\oh{and
$V\subset L^2(\Om)\cong L^2(\Om)^*\subset V^*$} with dense continuous embeddings.}
Separability of $H$ guarantees that the $H$-valued functions appearing
in the space--time and terminal templates are strongly measurable and
that the Bochner spaces are the classical ones.  \oh{\oh{Time continuity is derived, not assumed:} the parabolic solutions of \cref{app:C2}
lie in the Hilbert space $W(0,T):=\{u\in L^2(0,T;V):u_t\in
L^2(0,T;V^*)\}$, which embeds continuously into \oh{$C([0,T];L^2(\Om))$} and carries
the integration-by-parts formula
\oh{$\tfrac{d}{dt}\norm{u(t)}^2_{L^2(\Om)}=2\ip{u_t(t)}{u(t)}_{V^*,V}$}
\citep[Ch.~1, Thm.~3.1]{LionsMagenes72}; \citep[Thm.~5.9.3]{Evans}; 
\oh{the
hyperbolic solutions are energy solutions (\cref{lem:wavegroup}) and lie in
$C([0,T];V)\cap C^1([0,T];L^2(\Om))$}.}
\end{remark}

\subsection{Anchored certificates: proof of \texorpdfstring{\cref{thm:T1}}{Theorem \ref{thm:T1}}}\label{app:T1}
For completeness, the anchored tangent majorant of \cref{def:anchor} is
\begin{equation}\label{eq:muhV}
\begin{aligned}
\muhV j(c):=\min\Bigl\{&\Mtan j(\wth j(c);c,\uth(c),\muhS(c)),\\
&\min_{a\in\mathcal A_k}\bigl[\Mtan j(\wh j;c,\uh,\Mst(\uh;c))
+\norm{\wh j-\wth j(c)}_X\bigr]\Bigr\}.
\end{aligned}
\end{equation}

\thmanchored*

\begin{proof}
(i) The first branch of \eqref{eq:muhS} bounds
$\norm{u(c)-\uth(c)}_X$ by \cref{as:cert}(i) with $v=\uth(c)$.  For the
anchor branch, the triangle inequality in $X$ and \cref{as:cert}(i) with
$v=\uh$ give
\[
\norm{u(c)-\uth(c)}_X\le\norm{u(c)-\uh}_X+\norm{\uh-\uth(c)}_X
\le\Mst(\uh;c)+\norm{\uh-\uth(c)}_X ;
\]
a minimum of valid upper bounds is a valid upper bound.  For the
sensitivities, the first branch is \cref{as:cert}(i) with
$\omega=\wth j(c)$, $v=\uth(c)$, $\mu=\muhS(c)$, admissible because
$\muhS(c)\ge\norm{u(c)-\uth(c)}_X$ by the state claim just proved and
$\Mtan j$ is nondecreasing in $\mu$; the anchor branch is the triangle
inequality $\norm{w_j(c)-\wth j(c)}_X\le\norm{w_j(c)-\wh j}_X
+\norm{\wh j-\wth j(c)}_X$ followed by \cref{as:cert}(i) with
$\omega=\wh j$, $v=\uh$, $\mu=\Mst(\uh;c)$.  The assembled claims are
\cref{thm:assembly} with the surrogate pair and the just-validated
majorants.

(ii) The first branches with $\mu=\muhS(c)\le\muS(c)$ are respectively
equal to, and by monotonicity of $\Mtan j$ no larger than, the
unanchored certificates; a minimum over a superset cannot be larger;
assembled dominance follows from the monotonicity in
\cref{thm:assembly}.  Gates: left-hand sides shrink, right-hand sides
are unchanged.

(iii) is \cref{as:cert}(iii) applied to the fixed $v=\uh$ between $c_a$
and $c$.

(iv) is \cref{thm:assembly} applied to the pair $(\uh,\wh j)$ with the
majorants $(\delta_a,\delta_{a,j})$, valid for that pair by
\cref{as:cert}(i) and \cref{def:anchor}; \eqref{eq:ga} is exactly the
assembled gradient expression of \eqref{eq:etag} for that pair.
\end{proof}

\begin{remark}[Adjoint option]\label{rem:adjoint}
For large $p$, one adjoint solve replaces the $p$ tangent solves in
\eqref{eq:ga}: with $p_h$ approximating the adjoint state, the assembled
gradient is $\ip{p_h}{\partial_{c_j}f}+\alpha c_j$, certified by the same
assembly argument with an adjoint majorant.  \vth{The statements of
this paper, and the implementation, use the tangent route.}
\end{remark}

\subsection{Certificate transfer between evaluation grids; state-only
anchors}\label{app:transfer}

\cref{def:anchor} presumes that the surrogate branch and the anchor
branch of each minimum are evaluated with the same quadrature.  An
implementation will in general not do this: the surrogate carries its
own certification grid, the reference solver its own, and forcing either
onto the other would be wasteful and, for the solver, impossible (its
majorants are exact only on the grid the reconstruction was built for).

\begin{lemma}[Certificate transfer between evaluation grids]\label{lem:transfer}
Let $(J_1,g_1)$ and $(J_2,g_2)$ be two computed pairs approximating the
reduced objective and gradient at the same control $c$, with certified
bounds $|J_2-\Jh(c)|\le E_J$ and $\norm{g_2-\nabla\Jh(c)}_2\le E_g$.  Then
$|J_1-\Jh(c)|\le E_J+|J_1-J_2|$ and
$\norm{g_1-\nabla\Jh(c)}_2\le E_g+\norm{g_1-g_2}_2$, with computable
correction terms.  Consequently, if $(J_1,g_1)$ carries its own
certificates $(E_J^{(1)},E_g^{(1)})$, then
$\min\{E_J^{(1)},E_J+|J_1-J_2|\}$ and
$\min\{E_g^{(1)},E_g+\norm{g_1-g_2}_2\}$ are valid certificates for
$(J_1,g_1)$, never larger than $(E_J^{(1)},E_g^{(1)})$.
\end{lemma}
\begin{proof}
\begin{ohpart}
Triangle inequality; a minimum of valid upper bounds is a valid upper bound.
\end{ohpart}
\end{proof}

\vth{The reference implementation applies the lemma with $(J_1,g_1)$
the surrogate pair on its own grid and $(J_2,g_2)$ the anchored assembly
on the solver's grid, which gives the anchored certificates
$\etahJ,\etahg$; the statements of \cref{sec:theory} use only their
validity and dominance.  A state-only anchor (event E$_J$) has no
$\wh j$, so its tangent branch is $+\infty$: it sharpens $\etahJ$,
whose assembly does not involve $\muV j$, and leaves $\etahg$ to the
surrogate, which is what a value-limited iteration needs.}
\section{Standing assumptions and proofs for \texorpdfstring{\cref{sec:theory}}{Section \ref{sec:theory}}}
\label{app:theory}

The proof map of \cref{fig:chain} at the start of \cref{app:certproofs} also
covers the proofs of this appendix.

\subsection{Standing assumptions}\label{app:standing}
\setcounter{assumption}{0}%
\begin{assumption}[Standing hypotheses]\label{as:standing}
\begin{enumerate}[label=(A\arabic*),leftmargin=2.6em,itemsep=0pt,topsep=1pt]
\item\label{as:A1} (\emph{training oracle}) For every $c$ in the visited
region and every $\tau>0$, finitely many surrogate refinement rounds
(training steps, width increases) produce a surrogate whose majorants
satisfy $\muS(c)\le\tau$ and $\muV j(c)\le\tau$ (\cref{def:surrcerts}).
\item\label{as:A2} (\emph{bounded model curvature}) The trust-region
models $m_k$ of \cref{sec:algorithm} satisfy
$\sup_k\sup_{\norm{c-c_k}\le\Delta_k}\norm{\nabla^2m_k(c)}_2\le\kH<\infty$.
\item\label{as:A3} (\emph{smoothness of the truth}) $\Jh$ is bounded
below on $\Cad$ by $J_{\inf}$ \oh{and
$\norm{\nabla\Jh(y)-\nabla\Jh(c)}\le L\norm{y-c}$ for all
$c\in S_0:=\{c\in\Cad:\Jh(c)\le\Jh(c_0)\}$ and all $y\in\Cad$ with
$\norm{y-c}\le\Delta_{\max}$}.
\item\label{as:A4} (\emph{solver consistency}) For every visited $c$ and
every $\tau>0$ there is a computable solver output, a conforming pair
$(\uh,\{\wh j\}_{j\le p})$ in the admissible class of \cref{as:cert},
with $\Mst(\uh;c)\le\tau$ and $\Mtan j(\wh j;c,\uh,\Mst(\uh;c))\le\tau$
for all $j$.
\end{enumerate}
\end{assumption}
(A3) is proved for C1--C6 in \cref{app:cases} \oh{(for C5 under the explicit bound
$\norm{z(c)}<2\nu^2/\CF^2$ on the feasible set, which holds for the data of the experiment)}.  (A1) is an
honest hypothesis about training\vsv{, not guaranteed by it; its
violation is detectable at run time (\cref{thm:race})}.  (A4) is the only
place where discretization convergence enters; it is never used inside
a certificate, only to prove that triggered solves can succeed.
\nw{(A2) is different in kind: $m_k$ is (a linear correction of) the
network $\Jth$, so $\kH$ is a property of the trained network on the
current trust region, not of the PDE, and it changes every time the
network is refined.  It cannot be proved per case, which is why it is
retained only as the name of the classical hypothesis:
\cref{prop:observable} \oh{restates it as} a condition on quantities the
algorithm computes anyway, and every statement below that invokes (A2)
may equivalently invoke \cref{prop:observable}(ii)\oh{, and is then conditional on $\khat<\infty$}.}

\subsection{Guaranteed descent}\label{app:descent}

\thmdescent*

\begin{proof}
Let $\theta$ and $\theta'$ be the networks used at $c_k$ and at
$c_k+s_k$ (possibly equal).  Validity of the certificates at the
respective (point, network) pairs (\cref{thm:T1}(i); for
$\mathcal A_k=\emptyset$, \cref{def:assembled}) gives
$J_\theta(c_k)\ge\Jh(c_k)-\etahJ(c_k)$ and
$J_{\theta'}(c_k+s_k)\le\Jh(c_k+s_k)+\etahJ(c_k+s_k)$; subtracting,
\begin{equation}\label{eq:aredsandwich}
\ared_k-2\etahJ(c_k)-2\etahJ(c_k+s_k)\ \le\ \ared^-_k\ \le\ \ared_k,
\qquad \ared_k:=\Jh(c_k)-\Jh(c_k+s_k),
\end{equation}
where $\ared^-_k:=\bigl(J_\theta(c_k)-J_{\theta'}(c_k+s_k)\bigr)
-\etahJ(c_k)-\etahJ(c_k+s_k)$ is the certified numerator of
\eqref{eq:rho}: the right inequality is the two validity bounds, the
left one their reverses.  Acceptance means $\ared^-_k\ge\eta_1\pred_k>0$,
so $\ared_k\ge\ared^-_k\ge\eta_1\pred_k$.
\end{proof}

\subsection{Projected-path facts and Cauchy decrease}\label{app:cauchy}

\begin{lemma}[Projected path]\label{lem:path}
Let $\Cad\subseteq\mathbb R^p$ be nonempty, closed and convex,
$c\in\Cad$, $g\in\mathbb R^p$, and $s(t):=\Pc(c-tg)-c$ for $t\ge0$.  Then
(i) $\ip g{s(t)}\le-\norm{s(t)}^2/t$ for $t>0$; (ii) $t\mapsto\norm{s(t)}$
is nondecreasing; (iii) $t\mapsto\norm{s(t)}/t$ is nonincreasing on
$t>0$; (iv) $\norm{s(t)}\le t\norm g$ and $s(\cdot)$ is continuous.
\end{lemma}
\begin{proof}
Write $p_t:=\Pc(c-tg)$.  The variational characterization of the
projection onto a closed convex set is
\begin{equation}\label{eq:projchar}
\ip{c-tg-p_t}{\,y-p_t}\le0\qquad\forall y\in\Cad .
\end{equation}
(i) Take $y=c$: since $c-p_t=-s(t)$,
$\ip{-tg-s(t)}{-s(t)}\le0$, i.e.\ $t\ip g{s(t)}+\norm{s(t)}^2\le0$.
\begin{ohpart}
(ii)--(iii) are the classical monotonicity properties of the projected
gradient path \citep[Lemma~3.1]{CalamaiMore87}; see also
\citep[\S12.1]{ConnGouldToint}.
\end{ohpart}  (iv) $\Pc$ is $1$-Lipschitz and
$\Pc(c)=c$.
\end{proof}

\begin{theorem}[Generalized Cauchy decrease]\label{thm:cauchy}
Let $\Cad$ be closed convex, $c_k\in\Cad$, and let
$m(s)=m(0)+\ip gs+\tfrac12\ip s{Hs}$ with $\norm H_2\le\kH$.  Put
$\chi^m:=\norm{\Pc(c_k-g)-c_k}$.  Then there is $t\in(0,1]$ such that
$s^{\mathrm C}:=s(t)$ satisfies $c_k+s^{\mathrm C}\in\Cad$,
$\norm{s^{\mathrm C}}\le\Delta$ and
\begin{equation}\label{eq:cauchy}
m(0)-m(s^{\mathrm C})\ \ge\ \tfrac12\chi^m\min\bigl(\Delta,\chi^m/\kH,\chi^m\bigr).
\end{equation}
Consequently any step with $\pred_k\ge\beta[m(0)-m(s^{\mathrm C})]$,
$\beta\in(0,1]$, satisfies
$\pred_k\ge\tfrac\beta2\chi^m\min(\Delta,\chi^m/\kH,\chi^m)$.  The same
conclusion holds for a $C^{1,1}$ model $m$ whose gradient is
$\kH$-Lipschitz on the ball, by Taylor's theorem with integral remainder.
\end{theorem}
\begin{proof}
Set $\sigma:=\min(\Delta,\chi^m/\kH,\chi^m)$ ($\chi^m/\kH=+\infty$ if
$\kH=0$).  If $\chi^m=0$ the claim is trivial; else $\sigma>0$.  Since
$\norm{s(0)}=0$, $\norm{s(1)}=\chi^m\ge\sigma$ and $t\mapsto\norm{s(t)}$
is continuous, there is $t\in(0,1]$ with $\norm{s(t)}=\sigma$;
feasibility is automatic and $\norm{s(t)}\le\Delta$.  By
\cref{lem:path}(iii), $\norm{s(t)}/t\ge\chi^m$, hence
$1/t\ge\chi^m/\sigma$.  Using \cref{lem:path}(i) and
$|\ip s{Hs}|\le\kH\norm s^2$,
\[
m(0)-m(s(t))\ \ge\ \frac{\norm{s(t)}^2}{t}-\frac\kH2\norm{s(t)}^2
\ \ge\ \chi^m\sigma-\frac\kH2\sigma^2\ \ge\ \tfrac12\chi^m\sigma ,
\]
the last step since $\sigma\le\chi^m/\kH$.
\end{proof}

\subsection{Mode-uniform acceptance theory}\label{app:accept}

\begin{definition}[Mode-uniform properties]\label{def:modeuniform}
At iteration $k$, with model $m_k$, model gradient $g^m_k:=\nabla m_k(c_k)$,
model criticality $\chi^m_k:=\norm{\Pc(c_k-g^m_k)-c_k}$ and certified
bounds $\eta^g_k,\eta^J_k(\cdot)$:
\begin{itemize}[leftmargin=2.5em,itemsep=0pt,topsep=1pt]
\item[(P1)] $|R^m_k|\le\tfrac\kH2\norm{s_k}^2$ for the model's Taylor
remainder $R^m_k:=m_k(c_k+s_k)-m_k(c_k)-\ip{g^m_k}{s_k}$ along the computed
step, which (A2) implies by Taylor's theorem;
\item[(P2)] $\norm{g^m_k-\nabla\Jh(c_k)}\le\eta^g_k$ and the gate
$\eta^g_k\le\kappa_g\min(\chi^m_k,\Delta_k)$;
\item[(P3)] $|J_\theta-\Jh|\le\eta^J_k\le\kappa_J\pred_k$ at $c_k$ and
at $c_k+s_k$ (each with the network used there), and acceptance uses
\eqref{eq:rho} with these certificates;
\item[(P4)] $\pred_k\ge\tfrac\beta2\chi^m_k\min(\Delta_k,\chi^m_k/\kH,\chi^m_k)$.
\end{itemize}
Surrogate mode realizes these with $m_k=\Jth$, $g^m_k=\gth(c_k)$,
$\eta^g_k=\etahg(c_k)$, $\eta^J_k=\etahJ$; mode A with $m_k=m^A_k$,
$g^m_k=\ga$, $\eta^g_k=\etaga(c_k)$, $\eta^J_k=\etahJ$ (validity of all
these bounds: \cref{thm:T1,thm:T5}).
\end{definition}

\begin{lemma}[Model--truth discrepancy]\label{lem:disc}
Under (A3), (P1) and (P2), for the computed feasible step with
$\norm{s_k}\le\Delta_k$,
\begin{equation}\label{eq:disc}
|\ared_k-\pred_k|\le\eta^g_k\Delta_k+\tfrac12(L+\kH)\Delta_k^2 .
\end{equation}
\end{lemma}
\begin{proof}
By (A3) \oh{($c_k\in S_0$ by \cref{thm:descent}, and $\norm{s_k}\le\Delta_k\le\Delta_{\max}$)} and Taylor's theorem,
$\Jh(c_k+s_k)=\Jh(c_k)+\ip{\nabla\Jh(c_k)}{s_k}+R$ with
$|R|\le\tfrac L2\norm{s_k}^2$.  Also
$\pred_k=-\ip{g^m_k}{s_k}-R^m_k$ with the model remainder
$R^m_k:=m_k(c_k+s_k)-m_k(c_k)-\ip{g^m_k}{s_k}$, $|R^m_k|\le\tfrac\kH2\norm{s_k}^2$
by (P1).  Therefore $\ared_k-\pred_k=\ip{g^m_k-\nabla\Jh(c_k)}{s_k}-R+R^m_k$,
and \eqref{eq:disc} follows from Cauchy--Schwarz, (P2) and
$\norm{s_k}\le\Delta_k$.  (In mode A the correction term of
\eqref{eq:modelA} lives inside $m_k$ and never appears explicitly: only
the certified anchored gradient error enters.)
\end{proof}

\begin{lemma}[Acceptance at small radius]\label{lem:accept}
Assume (P1)--(P4) with $\chi^m_k\ge\varepsilon>0$ and the gate constants
\eqref{eq:smallness}.  If
\begin{equation}\label{eq:radiuscond}
\Delta_k\le\Delta_\star(\varepsilon):=\min\Bigl(\varepsilon,\
\frac\varepsilon\kH,\ \frac{\beta(1-\eta_2)\varepsilon}{8(L+\kH)}\Bigr),
\end{equation}
then $\hat\rho_k\ge\eta_2$; in particular the step is accepted and
$\Delta_{k+1}\ge\Delta_k$.
\end{lemma}
\begin{proof}
By \eqref{eq:radiuscond} and $\chi^m_k\ge\varepsilon$ the minimum in (P4)
equals $\Delta_k$, so $\pred_k\ge\tfrac\beta2\varepsilon\Delta_k$.  From
\eqref{eq:aredsandwich}, $|\ared^-_k-\pred_k|\le|\ared_k-\pred_k|
+2\eta^J_k(c_k)+2\eta^J_k(c_k+s_k)$, so by \cref{lem:disc} and (P3)
\[
|\hat\rho_k-1|\le\frac{\eta^g_k\Delta_k+\tfrac12(L+\kH)\Delta_k^2}{\pred_k}
+4\kappa_J
\le\frac{2\Delta_k}{\beta\varepsilon}\Bigl(\kappa_g+\frac{L+\kH}2\Bigr)+4\kappa_J,
\]
using the gate $\eta^g_k\le\kappa_g\Delta_k$.  By \eqref{eq:radiuscond},
$\tfrac{2\Delta_k}{\beta\varepsilon}\tfrac{L+\kH}2\le\tfrac{1-\eta_2}8$;
by $\Delta_k\le\varepsilon$ and \eqref{eq:smallness},
$\tfrac{2\Delta_k}{\beta\varepsilon}\kappa_g\le\tfrac{2\kappa_g}\beta
\le\tfrac{1-\eta_2}8$; and $4\kappa_J\le\tfrac{1-\eta_2}2$.  Summing,
$|\hat\rho_k-1|\le\tfrac34(1-\eta_2)<1-\eta_2$, hence $\hat\rho_k>\eta_2$.
\end{proof}
\begin{newpart}
\paragraph{Observed model adequacy.}
The proof of \cref{thm:T3} uses the curvature bound $\kH$ of (A2)
(\cref{as:standing}) in exactly two places: the projected Cauchy floor
$\pred_k\ge\tfrac\beta2\chi^m_k\min(\Delta_k,\chi^m_k/\kH,\chi^m_k)$
and the model's Taylor remainder along the accepted step.  Both are
quantities the algorithm computes.  Let $g^m_k,\chi^m_k$ be the model
gradient and criticality at $c_k$ and define, for every iteration with
$\chi^m_k>0$,
\begin{equation}\label{eq:observed}
\khat^{\mathrm C}_k:=\begin{cases}0,&\pred_k\ge\tfrac\beta2\chi^m_k
\min(\Delta_k,\chi^m_k),\\[2pt]
\beta(\chi^m_k)^2/(2\pred_k),&\text{otherwise},\end{cases}
\qquad
\khat^{\mathrm s}_k:=\frac{2\,|R^m_k|}{\norm{s_k}^2},
\end{equation}
with $R^m_k:=m_k(c_k+s_k)-m_k(c_k)-\ip{g^m_k}{s_k}$ the model's Taylor
remainder along the step: the implied arc curvature (the
smallest $\kappa$ for which the observed $\pred_k$ satisfies the Cauchy
floor with $\kH=\kappa$) and the observed step curvature.
\begin{proposition}[Observable Cauchy condition]\label{prop:observable}
Let $\khat:=\sup_k\max(\khat^{\mathrm C}_k,\khat^{\mathrm s}_k)$.
\begin{enumerate}[label=(\roman*),leftmargin=2em,itemsep=0pt,topsep=1pt]
\item The properties (P1) and (P4) of \cref{def:modeuniform} hold at
every iteration with $\kH$ replaced by $\khat^{\mathrm s}_k$ and
$\khat^{\mathrm C}_k$ respectively, by construction and without any
hypothesis on the network.
\item If $\khat<\infty$, then \cref{lem:disc,lem:accept} and
\cref{thm:T3} hold verbatim with $\kH:=\khat$; in particular
the radius floor \oh{$\Delta_k\ge\Delta_{\min}$} of the
proof holds with the observed constant.
\item \og{If $\khat=\infty$ along a subsequence with
$\chi^m_k\ge\varepsilon>0$, the progress guarantees of
\cref{thm:T3} are void for that run.  Along such a subsequence
either the guaranteed decrease $\eta_1\pred_k$ of accepted steps tends
to zero, or all but finitely many steps are rejected and the radius
collapses at a center whose certified criticality stays above
$\varepsilon-\eta^g_k$; both regimes are observable and reported
(\cref{app:events}).  Every certificate-level claim is unaffected:
validity, \cref{thm:descent} at accepted steps, and the terminal
certificate of \cref{thm:T5} are proved without $\kH$.}
\end{enumerate}
\end{proposition}

\begin{proof}
(i) By definition of $\khat^{\mathrm C}_k$, if
$\pred_k\ge\tfrac\beta2\chi^m_k\min(\Delta_k,\chi^m_k)$ then (P4) holds
with $\kH=0$ (the middle argument of the minimum is $+\infty$); otherwise
$\chi^m_k/\khat^{\mathrm C}_k=2\pred_k/(\beta\chi^m_k)<\min(\Delta_k,\chi^m_k)$,
so the minimum equals $\chi^m_k/\khat^{\mathrm C}_k$ and
$\tfrac\beta2\chi^m_k\cdot\chi^m_k/\khat^{\mathrm C}_k=\pred_k$: (P4)
holds with equality.  For (P1), the definition of $\khat^{\mathrm s}_k$ in
\eqref{eq:observed} turns $|R^m_k|\le\tfrac\kH2\norm{s_k}^2$ into an
equality.  Both are identities between computed numbers.

(ii) \cref{lem:disc} holds with $\kH$ replaced by $\khat^{\mathrm s}_k$,
\cref{lem:accept} with $\kH$ replaced by
$\max(\khat^{\mathrm C}_k,\khat^{\mathrm s}_k)$ (the first argument of
the minimum in (P4) and the remainder bound are the only two entries),
and since $\Delta_\star(\varepsilon)$ is nonincreasing in $\kH$, the
uniform constant $\khat$ gives a uniform threshold
$\Delta_\star(\varepsilon)$ valid at every iteration.  The proof of
\cref{thm:T3} uses (P1) and (P4) only through
\cref{lem:disc,lem:accept} and through the decrease bound
$\eta_1\tfrac\beta2\varepsilon\min(\Delta_{\min},\varepsilon/\kH,\varepsilon)$,
which is monotone in $\kH$; it therefore goes through verbatim with
$\kH:=\khat$.

\og{(iii) $\khat^{\mathrm C}_k\to\infty$ with $\chi^m_k\ge\varepsilon$
forces $\pred_k\to0$ by \eqref{eq:observed}, and
$\khat^{\mathrm s}_k\to\infty$ forces
$|R^m_k|/\norm{s_k}^2\to\infty$.  Neither forces rejection: acceptance
tests the certified true decrease $\ared^-_k\ge\eta_1\pred_k$, whose
sign the model remainder does not control, so a step with vanishing
$\pred_k$ can still be accepted.  If infinitely many steps of the
subsequence are accepted, their guaranteed decrease $\eta_1\pred_k$
tends to zero and the summable-decrease argument of \cref{thm:T3} no
longer yields a contradiction: no progress conclusion is available,
which is the claim.  If all but finitely many are rejected,
$\Delta_k\to0$ geometrically while the certified criticality stays
above $\varepsilon-\eta^g_k$: a stalled radius collapse (trigger E3 of
\cref{app:mapping}).
The certificate layer is proved without $\kH$: validity is
\cref{thm:T1}(i), descent is \cref{thm:descent}, and \cref{thm:T5}
uses only the $1$-Lipschitz property of $\Pc$.}
\end{proof}
\oh{For a run that stops after $K$ iterations the same quantity
$\khat_K:=\max_{k\le K}\max(\khat^{\mathrm C}_k,\khat^{\mathrm s}_k)$ is computed, and every
per-iteration statement holds up to iteration $K$ with $\kH:=\khat_K$; nothing
is claimed about later iterations.}
\vth{The network hypothesis of \cref{thm:T3} is thus monitored: in the campaign $\pred_k$ exceeded the curvature-free
floor $\tfrac12\chi^m_k\min(\Delta_k,\chi^m_k)$ at every stepping
iteration by factors between $2.6$ and $780$, i.e.\
$\khat^{\mathrm C}_k=0$ throughout (\cref{app:curv}).}
\end{newpart}

\subsection{Certified criticality, the inexact-gradient bridge, and the
optimality gap}\label{app:T5}

\thmcrit*

\begin{proof}
$\Pc$ is $1$-Lipschitz, hence by the reverse triangle inequality
\begin{align*}
\bigl|\norm{\Pc(c-g)-c}-\norm{\Pc(c-\nabla\Jh(c))-c}\bigr|
&\le\norm{\Pc(c-g)-\Pc(c-\nabla\Jh(c))}\\
&\le\norm{g-\nabla\Jh(c)}\ \le\ \eta.
\end{align*}
The proof is indifferent to the provenance of $g$, which is what makes
the terminal test candidate-agnostic.
\end{proof}

\gr{The anchored instance turns the classical inexact-gradient
hypothesis into a finite test: by \cref{thm:T1}(iv) the mode-A gate
compares the computable $\etaga(c_k)$ against its demand, and (P2) of
\cref{def:modeuniform} holds whenever it passes.  The next lemma shows
the test can always be passed at a noncritical center; it is where
\cref{thm:T3} consumes (A4).}

\begin{lemma}[Anchored gate passability]\label{lem:passable}
\gr{Let (A4) hold, let $c_k$ be a center with $\chi(c_k)>0$ and let
$\underline\Delta>0$ be any lower bound for the radius.  Then, with
$\delta:=\max(\delta_a,\max_j\delta_{a,j})$ the solver accuracy,
$\etaga(c_k)\le P(\delta)$ for a polynomial $P$ with $P(0)=0$, and
finitely many mesh refinements produce an anchor at $c_k$ whose
certificate passes the mode-A gate of \cref{sec:modeA}; each
$\vartheta$-reduction round of \cref{def:events} can be met the same
way.}
\end{lemma}
\begin{proof}
\gr{By \eqref{eq:etag},
$\etaga(c_k)^2=\sum_j\bigl(\delta_a\norm{\wh j}+(\norm{\uh-u_d}+\delta_a)
\delta_{a,j}\bigr)^2$ \oh{(for C4, the sum of this expression over position and velocity, \cref{thm:assembly}(B))}, and along solver outputs of (A4) with
$\delta\to0$, \cref{as:cert}(i) keeps \oh{the observed norms of $\wh j$ and of $\uh-u_d$ bounded ($\norm{\wh j}$ and $\norm{\uh-u_d}$ for Template A, their values and time derivatives at $T$ for C4), because it bounds the errors in exactly these norms}, so
$\etaga(c_k)\le P(\delta)$ for a polynomial $P$ with $P(0)=0$.  By
\cref{thm:T5}, $\chia\ge\chi(c_k)-\etaga(c_k)$, so once
$\etaga(c_k)\le\tfrac12\chi(c_k)$ we have $\chia\ge\tfrac12\chi(c_k)>0$
and the gate threshold $\kappa_g\min(\chia,\Delta_k)\ge\kappa_g
\min(\tfrac12\chi(c_k),\underline\Delta)$ is independent of $\delta$,
while $\etaga(c_k)\to0$; (A4) supplies such an anchor after
finitely many refinements.}
\end{proof}

\begin{theorem}[Optimality gap for a convex reduced objective]\label{thm:gap}
\vth{Let $\Cad$ be closed convex and let $\nabla\Jh$ be $L$-Lipschitz and
\oh{$\zeta$}-strongly monotone on $\Cad$, i.e.\
\oh{$\ip{\nabla\Jh(c)-\nabla\Jh(c')}{c-c'}\ge\zeta\norm{c-c'}^2$} for all
$c,c'\in\Cad$ (the affine-state cases C1, C2, C4 and C6,
\cref{prop:linA3}), and let $c^\star$ be the minimizer of $\Jh$ on
$\Cad$.}  Set \oh{$\tau:=\zeta/L^2$} and
$\chi_\tau(c):=\tfrac1\tau\norm{\Pc(c-\tau\nabla\Jh(c))-c}$.  Then
for every $c\in\Cad$
\begin{ohpart}
\begin{equation}\label{eq:gapc}
\norm{c-c^\star}\le\frac2\zeta\chi_\tau(c),\qquad
\Jh(c)-\Jh(c^\star)\le
\begin{cases}\norm{\nabla\Jh(c)}\cdot2\chi_\tau(c)/\zeta,&\\
\tfrac L2(2\chi_\tau(c)/\zeta)^2&\text{if }\nabla\Jh(c^\star)=0,\end{cases}
\end{equation}
\end{ohpart}
and, with \cref{thm:T5} applied at step $\tau$, the fully computable
anchored bound \oh{$\norm{c-c^\star}\le\tfrac2\zeta\bigl(\tfrac1\tau
\norm{\Pc(c-\tau\ga)-c}+\etaga(c)\bigr)$} holds.
\end{theorem}
\begin{proof}
Write $T(c):=\Pc(c-\tau\nabla\Jh(c))$, so $\norm{c-T(c)}=\tau\chi_\tau(c)$.
\begin{ohpart}
\emph{Contraction, existence and uniqueness.}  For $c,c'\in\Cad$ put
$\Delta c:=c-c'$ and $\delta:=\nabla\Jh(c)-\nabla\Jh(c')$.  Nonexpansiveness of
$\Pc$ gives $\norm{T(c)-T(c')}\le\norm{\Delta c-\tau\delta}$, and expanding the
square,
$\norm{\Delta c-\tau\delta}^2=\norm{\Delta c}^2-2\tau\ip{\Delta c}{\delta}
+\tau^2\norm\delta^2\le(1-2\tau\zeta+\tau^2L^2)\norm{\Delta c}^2$, using
$\ip{\Delta c}{\delta}\ge\zeta\norm{\Delta c}^2$ (strong monotonicity) and
$\norm\delta\le L\norm{\Delta c}$ (Lipschitz continuity).  With $\tau=\zeta/L^2$ the
bracket is $q^2:=1-\zeta^2/L^2\in[0,1)$, so $T$ is a $q$-contraction of the complete set
$\Cad$ and has a unique fixed point (Banach).  By \eqref{eq:projchar} the fixed
points of $T$ are exactly the solutions of the variational inequality
$\ip{\nabla\Jh(c^\star)}{y-c^\star}\ge0$ ($y\in\Cad$), which for the convex
$\Jh$ are exactly the minimizers; hence the minimizer $c^\star$ exists, is unique
and is the fixed point of $T$.
\end{ohpart}
\oh{With $\Delta c:=c-c^\star$ and $T(c^\star)=c^\star$,}
$\norm{\Delta c}\le\norm{c-T(c)}+\norm{T(c)-c^\star}\le\tau\chi_\tau(c)+q\norm{\Delta c}$ and, using
$1-\sqrt{1-x}\ge x/2$ \oh{for $x\in[0,1]$}, \oh{$(1-q)\ge\zeta^2/(2L^2)$},
whence the first bound.
The objective bounds are the convexity inequality with Cauchy--Schwarz,
respectively $L$-smoothness at a stationary $c^\star$.  The anchored
bound is \cref{thm:T5} at step $\tau$ (the same argument at step $\tau$
gives $\chi_\tau(c)\le\tfrac1\tau\norm{\Pc(c-\tau g)-c}+\eta$).
\end{proof}
\begin{remark}[Nonconvex reduced objectives]\label{rem:gaplocal}
\vth{On the nonlinear cases C3 and C5 the reduced objective is not convex
on $\Cad$.  The proof above goes through verbatim on $\Cad\cap N$ if
$\nabla\Jh$ is $L$-Lipschitz and \oh{$\zeta$}-strongly monotone on a convex
neighbourhood $N$ of a local minimizer $c^\star$ that satisfies the
second-order sufficient condition \citep{CasasTroeltzsch15,Robinson80,
DontchevRockafellar} and if $c\in N$; the conclusions then hold with
$c^\star$ the unique minimizer on $\Cad\cap N$.  These hypotheses are
strong in general: they need a certified lower bound on the Hessian of
$\Jh$ over $N$, hence second-order sensitivities with their own
majorants, and a proof that $c^\star\in N$.  We do not pursue either.
On C3 and C5 the terminal certificate therefore certifies stationarity
and nothing about the gap (\cref{app:C3,app:C5}); on C5 even the
implementation's surrogate-Hessian estimate of \oh{$\zeta$} is not positive
at the returned point.}
\end{remark}

\begin{corollary}[From the unit-step to the step-normalized measure]
\label{cor:tauconv}
Let $c\in\Cad$, $g\in\mathbb R^p$, $\eta\ge\norm{g-\nabla\Jh(c)}_2$ and
$\chi_1^{\mathrm{cert}}:=\norm{\Pc(c-g)-c}+\eta$.  Then
$\chi_\tau(c)\le\chi_1^{\mathrm{cert}}$ for $\tau\ge1$ and
$\chi_\tau(c)\le\chi_1^{\mathrm{cert}}/\tau$ for $\tau<1$.
\end{corollary}
\begin{proof}
Apply \cref{lem:path} to $\nabla\Jh(c)$: (iii) gives
$\norm{s(\tau)}/\tau\le\norm{s(1)}$ for $\tau\ge1$ and (ii) gives
$\norm{s(\tau)}\le\norm{s(1)}$ for $\tau<1$; finally
$\chi_1(c)\le\chi_1^{\mathrm{cert}}$ by \cref{thm:T5}.
\end{proof}
This is what lets the implementation report the gap bound without
evaluating a projection at the step \oh{$\tau=\zetahat/\Lhat^2$}: the unit-step
residual it already computes is converted with a certified inflation
factor $\max(1,1/\tau)$; certifying computable \oh{$(\zeta,L)$} by second-order
tangent majorants is possible but not pursued, and \oh{$(\zeta,L)$} are taken
per case from \cref{app:cases}.

\subsection{Convergence: proof of \texorpdfstring{\cref{thm:T3}}{Theorem \ref{thm:T3}}}\label{app:T3}

\thmglobal*

\begin{proof}
Both modes satisfy (P1)--(P4) with the same constants: (P1) by
(A2), the construction \eqref{eq:modelA} and Taylor's theorem; (P2) by
\cref{thm:T1}(i)/\cref{thm:T5} with the respective gates; (P3) by
\cref{thm:T1}(i) and the value gate (the acceptance numerator uses
surrogate values and anchored certificates in both modes); (P4) by \cref{thm:cauchy} and the
safeguard.  Hence \cref{thm:descent,lem:disc,lem:accept} hold at every
iteration with mode-independent constants.  We first prove (ii) (unfloored
gate) and then derive (i).

Suppose, for contradiction, that $\chi(c_k)\ge\varepsilon_0>0$ for all
$k\ge k_0$.  By \cref{thm:T5} applied to the mode's gradient and
certificate, $|\chi^m_k-\chi(c_k)|\le\eta^g_k$, and the gate gives
$\eta^g_k\le\kappa_g\chi^m_k$; hence
\begin{equation}\label{eq:chilb}
\chi^m_k\ \ge\ \frac{\chi(c_k)}{1+\kappa_g}\ \ge\
\varepsilon:=\frac{\varepsilon_0}{1+\kappa_g}>0\qquad(k\ge k_0)
\end{equation}
in both modes.  (Well-definedness of each iteration under this
hypothesis: in surrogate mode (A1) makes the gates attainable in
finitely many refinements whenever $\chi^m_k>0$; in mode A,
\cref{lem:passable} with $\underline\Delta:=\Delta_{\min}$ below.)

\emph{Step 1: the radius is bounded below.}  By \cref{lem:accept},
whenever $\Delta_k\le\Delta_\star(\varepsilon)$ the step is accepted with
$\hat\rho_k\ge\eta_2$ and $\Delta_{k+1}\ge\Delta_k$.  Hence the radius
can be reduced only from values above $\Delta_\star(\varepsilon)$, each
time by the factor $\gamma_s$ (radius holds never decrease it), so
\oh{$\Delta_k\ge\Delta_{\min}:=\min\{\Delta_{k_0},\gamma_s\Delta_\star(\varepsilon)\}>0$} for all
$k\ge k_0$ \oh{(by induction: if $\Delta_k\le\Delta_\star(\varepsilon)$ the radius does not shrink, otherwise it
drops to at least $\gamma_s\Delta_k>\gamma_s\Delta_\star(\varepsilon)$)}.

\emph{Step 2: infinitely many accepted steps.}  Otherwise every step is
eventually rejected and, since the number of consecutive radius holds is
bounded by $n_{\mathrm{hold}}$, $\Delta_k\to0$ geometrically,
contradicting Step 1.

\emph{Step 3: summable decrease.}  For every accepted step, by
\cref{thm:descent}, (P4) and \eqref{eq:chilb},
$\Jh(c_k)-\Jh(c_{k+1})\ge\eta_1\tfrac\beta2\varepsilon
\min(\Delta_{\min},\varepsilon/\kH,\varepsilon)=:\delta_\star>0$, and on
rejected steps $c_{k+1}=c_k$, so $\Jh$ is nonincreasing along the whole
sequence.  Summing over infinitely many accepted steps contradicts
$\Jh\ge J_{\inf}$.  Hence no such $\varepsilon_0$ exists and
$\liminf_k\chi(c_k)=0$, which is (ii).

\og{(i) The argument runs on the computable bound
$\chi^m_k+\eta^g_k$, not on the unknown $\chi(c_k)$.  Suppose
$\chi^m_k+\eta^g_k>(1+\kappa_g)\tol$ for all $k\ge k_1$.  At each such
$k$ the floored gate \eqref{eq:ggate} leaves two cases.  Unfloored
branch: $\eta^g_k\le\kappa_g\min(\chi^m_k,\Delta_k)$, so
$(1+\kappa_g)\chi^m_k\ge\chi^m_k+\eta^g_k>(1+\kappa_g)\tol$ and also
$\eta^g_k\le\kappa_g\Delta_k$.  Floored branch:
$\eta^g_k\le\kappa_g\tol$, so
$\chi^m_k>(1+\kappa_g)\tol-\kappa_g\tol=\tol$.  In both branches
$\chi^m_k>\tol=:\varepsilon$ for all $k\ge k_1$.  Steps 1--3 above run
verbatim on this direct lower bound (they used the true criticality
only through \eqref{eq:chilb}, which is bypassed): \cref{lem:accept}
applies with $\chi^m_k\ge\varepsilon$, through
$\eta^g_k\le\kappa_g\Delta_k$ in the unfloored branch and\vsv{, in the
floored branch, through $\eta^g_k\le\kappa_g\varepsilon$, which bounds
the only gate term of its proof, $\eta^g_k\Delta_k/\pred_k$, by the same
$2\kappa_g/\beta$}, and the summable-decrease contradiction follows as
before.  Hence the run reaches an iterate with
$\chi^m_k+\eta^g_k\le(1+\kappa_g)\tol$, a computable certified bound;
the best-certified return, which tracks the smallest computable bound
over the run (\cref{app:impllayer}), returns a point carrying it, and
\cref{thm:T5} converts it into certified
$\chi\le(1+\kappa_g)\tol$.}

(iii) Descent is \cref{thm:descent}\vtw{.  After the event budget is
exhausted no event fires; every subsequent iteration is surrogate
mode with certificates $\muhS,\muhV j$, which satisfy validity
(\cref{thm:T1}(i)) and are dominated by the unanchored ones
(\cref{thm:T1}(ii)), so (A1) still makes the gates attainable and the
tail is the gate-enforced zero-solve loop, to which Steps 1--3 and the
argument for (i) apply.}  The
best-certified return selects the stored iterate with the
smallest certified terminal bound over a set that only grows.
\end{proof}

\begin{remark}[Why flooring is the right design]\label{rem:floor}
As $\chi\downarrow0$ the unfloored demand $\kappa_g\chi$ requires
unbounded \emph{relative} accuracy, whereas the terminal certificate
requires only absolute accuracy $\eta^g\lesssim\tol$.  Near convergence
the unfloored gate is strictly harder to satisfy than the goal it serves
and can block a certificate otherwise within reach; since a run with
finite tolerance never claims more than $\tol$-criticality, the floored
gate costs nothing that is actually claimed.
\end{remark}

\section{The six instantiations}\label{app:cases}

This appendix proves \cref{as:cert}, and (A3), for the six
classes of \cref{tab:casedata}, with every constant explicit.  Throughout,
candidates $v,\omega\in\mathcal V$ are conforming functions satisfying
the essential boundary/initial conditions exactly and regular enough to
evaluate the strong residual ($\Delta v\in L^2$ where required); solver
outputs enter as such candidates after conforming reconstruction
((A4)); nothing in the proofs uses the provenance of the
candidate.  The notation of the state equations is: $D>0$ the
diffusivity (C2), $a>0$ the wave speed (C4), $\nu>0$ the viscosity (C5);
\begin{ohpart}
$\varphi_j$ the control basis functions, so that the load is the control function
$z(c)=z_0+\sum_jc_j\varphi_j$ of \cref{sec:setting} (the fixed part $z_0$ vanishes in
every experiment); in the time-dependent problems C2 and C4 the basis functions, and
hence the load, may depend on $t$ (the experiments use time-independent loads for C2 and
time profiles for C4).  $\sigma_B:=(\sum_j\norm{\varphi_j}^2)^{1/2}$ in the case norm.
\end{ohpart}

\subsection{Function-space setting}\label{app:spaces}
\begin{ohpart}
\Cref{tab:spaces} fixes, for every case, the space in which the objective
is tracked and the spaces in which the majorants of \cref{as:cert}
measure errors.  Template~A (\cref{thm:assembly}(A)) covers C1--C3, C5
and C6; Template~B covers C4, where the observation $\Lambda$ of
\cref{as:cert} is the pair (position, velocity) at $t=T$.  The pivot
space of a Gelfand triple is written $L^2(\Om)$, not $H$, to keep it
apart from the tracking space $H$.  The $L^\infty$ arguments
(\cref{lem:embed}, the tangent bound of C3, C5 and C6) use
$H^1_0(0,1)\hookrightarrow L^\infty(0,1)$ and are intrinsically
one-dimensional; the C1 certificate uses only the Friedrichs inequality
and integration by parts.
\end{ohpart}

\begin{table}[h]\centering
\caption{Function-space setting of the six instantiations
($Q=(0,1)\times(0,T)$).  $V$ is the energy space of the state equation,
$C_{\mathrm F}$ the Friedrichs constant of \cref{lem:friedrichs} on the
relevant domain, ``state map'' refers to $c\mapsto u(c)$.}
\label{tab:spaces}
\resizebox{\linewidth}{!}{\footnotesize\setlength{\tabcolsep}{4pt}%
\begin{tabular}{@{}llclllll@{}}
\toprule
 & state equation & $d$ & tracking space $H$ & error norm(s) $X$ & $V$ & $C_{\mathrm F}$ & state map\\
\midrule
C1 & $-\Delta u=z(c)$ & 2 & $L^2(\Om)$, $\Om=(0,1)^2$ & $L^2(\Om)$ & $H^1_0(\Om)$ & $1/(\pi\sqrt2)$ & affine\\
C2 & $u_t-Du_{xx}=z(c)$ & 1 & $L^2(Q)$ & $L^2(Q)$ & $H^1_0(0,1)$ & $1/\pi$ & affine\\
C3 & $-u''+u^3=z(c)$ & 1 & $L^2(0,1)$ & $L^2(0,1)$ & $H^1_0(0,1)$ & $1/\pi$ & nonlinear, monotone\\
C4 & $u_{tt}-a^2u_{xx}=z(c)$ & 1 & $L^2(0,1)$ at $t=T$ (pos., vel.) & $L^2(0,1)^2$ & $H^1_0(0,1)\times L^2(0,1)$ & $1/\pi$ & affine\\
C5 & $-\nu u''+(u^2/2)'=z(c)$ & 1 & $L^2(0,1)$ & $L^2(0,1)$ & $H^1_0(0,1)$ & $1/\pi$ & nonlinear, unique for $\norm{z}<z_{\mathrm{crit}}$\\
C6 & $-u''=z(c)$ & 1 & $L^2(0,1)$ & $L^2(0,1)$, plus $L^\infty$ margin & $H^1_0(0,1)$ & $1/\pi$ & affine\\
\bottomrule
\end{tabular}}
\end{table}

\begin{ohpart}
\begin{proposition}[Control-to-state maps and sensitivities]\label{prop:ctrl2state}
In each of C1--C6 there is an open set $\mathcal O\supseteq\Cad$ ($\mathcal O=\mathbb R^p$ in
C1--C4 and C6; $\mathcal O=\{c:\norm{z(c)}<z_{\mathrm{crit}}\}$ in C5, which contains
$\Cad$ for the data of the experiment, \cref{app:expdata}) on which the exact state
$u(c)$ is uniquely defined with values in the state space $\mathcal S:=H^1_0(\Om)$ (C1, C3, C5,
C6), $W(0,T)$ (C2) or $C([0,T];V)\cap C^1([0,T];L^2(0,1))$ (C4).  The map
$c\mapsto u(c)\in\mathcal S$ is $C^\infty$ (affine in C1, C2, C4, C6), and
$\partial_{c_j}u(c)=w_j(c)$, where $w_j(c)\in\mathcal S$ is the unique solution of the
tangent equation: the state equation (linear part) with load $\varphi_j$ in C1, C2, C4, C6;
$-w''+3u^2w=\varphi_j$ in C3; $-\nu w''+(uw)'=\varphi_j$ in C5.  Consequently, for the
observation $\Lambda$ of \cref{as:cert} (a bounded linear map $\mathcal S\to H$, resp.\
$\mathcal S\to L^2(0,1)^2$), $\Jh$ is $C^\infty$ on $\mathcal O$ and the chain rule used in
\cref{thm:assembly} holds: $\partial_{c_j}\Jh=\ip{\Lambda u-u_d}{\Lambda w_j}+\alpha c_j$ for
Template~A and its Template~B analogue.
\end{proposition}
\begin{proof}
\emph{C1, C2, C4, C6.}  The solution operator $z\mapsto u$ is bounded and linear into
$\mathcal S$: Lax--Milgram in $H^1_0$ (C1, C6, with \cref{lem:friedrichs}), the energy
estimate of \citep[\S7.1]{Evans} for $z\in L^2(Q)$ (C2), and \cref{lem:wavegroup} for
$z\in L^1(0,T;L^2)$ (C4).  As $z(c)=z_0+\sum_jc_j\varphi_j$, $u(c)=u_0+\sum_jc_jw_j$.

\emph{C3, C5.}  $F(u,z)=-u''+u^3-z$ (C3), $F(u,z)=-\nu u''+(u^2/2)'-z$ (C5) is $C^\infty$
from $H^1_0(0,1)\times L^2(0,1)$ to $H^{-1}(0,1)$, since $u\mapsto u^3$ and
$u\mapsto(u^2/2)'$ are bounded polynomial maps $H^1_0\to L^2\subset H^{-1}$ ($H^1(0,1)$ is
an algebra).  $\partial_uF(u,z)w=-w''+3u^2w$, resp.\ $-\nu w''+(uw)'$, satisfies
$\ip{\partial_uF\,w}w\ge\norm{w'}^2$ (C3, as $3u^2\ge0$), resp.\ $\ge\kappa_{\min}(z)\norm{w'}^2$
(C5, \cref{lem:C5apriori}(iii), on $\norm z<z_{\mathrm{crit}}$), hence is an isomorphism
$H^1_0\to H^{-1}$ by Lax--Milgram.  The state is unique (C3: strict monotonicity,
\cref{thm:C3cert}; C5: \cref{lem:C5apriori}(iii)), so the implicit function theorem gives
that $z\mapsto u$ is $C^\infty$ and, differentiating $F(u(z),z)=0$ in the direction
$\varphi_j$, that $\partial_{c_j}u=w_j$; $c\mapsto z(c)$ is affine, and $\mathcal O$ is open in C5
by continuity of $z(\cdot)$.  The statement on $\Jh$ is the chain rule, $\Lambda$ being
bounded and linear.
\end{proof}
\end{ohpart}

\subsection{Two sharp embedding lemmas}

\begin{lemma}[Sharp Friedrichs constants]\label{lem:friedrichs}
For $v\in H^1_0(\Om)$, $\norm v\le\CF\norm{\nabla v}$ with
$\CF=\lambda_1(\Om)^{-1/2}$, $\lambda_1$ the first Dirichlet eigenvalue
of $-\Delta$.  In particular $\CF=1/\pi$ for $\Om=(0,1)$ and
$\CF=1/(\pi\sqrt2)$ for $\Om=(0,1)^2$.
\end{lemma}
\begin{proof}
\begin{ohpart}
This is the variational characterization
$\lambda_1=\min_{v\in H^1_0\setminus\{0\}}\norm{\nabla v}^2/\norm v^2$,
attained at the first eigenfunction \citep[\S6.5.1, Thm.~2]{Evans}; the
eigenfunctions are $\sin\pi x$ on $(0,1)$ and $\sin\pi x\sin\pi y$ on
$(0,1)^2$.
\end{ohpart}
\end{proof}

\begin{lemma}[Sharp 1D embedding]\label{lem:embed}
For $v\in H^1_0(0,1)$, $\norm v_{L^\infty}\le\tfrac12\norm{v'}_{L^2}$,
and $\tfrac12$ is attained.
\end{lemma}
\begin{proof}
$2v(x)=\int_0^xv'-\int_x^1v'$, so $2|v(x)|\le\int_0^1|v'|\le\norm{v'}$;
equality for the hat function $\min(x,1-x)$.
\end{proof}

\subsection{C1: linear elliptic}\label{app:C1}

\begin{theorem}[C1 certificate]\label{thm:C1cert}
Let \oh{$-\Delta u=z(c)$} in $\Om=(0,1)^2$, $u\in H^1_0(\Om)$, \oh{$z(c)$} affine
in $c$, and let $v$ be conforming with $v|_{\partial\Om}=0$,
$\Delta v\in L^2$, residual \oh{$r(v;c):=\Delta v+z(c)$}.  Then
\begin{equation}\label{eq:C1}
\norm{\nabla(u-v)}\le\CF\norm{r(v;c)},\qquad
\norm{u-v}\le\CF^2\norm{r(v;c)},
\end{equation}
and the same bounds hold for each sensitivity $w_j$ with $r$ replaced
by the tangent residual $r_{V,j}(\omega):=\Delta\omega+\varphi_j$.
\cref{as:cert} holds with $\Mst(v;c)=\CF^2\norm{r(v;c)}$,
$\Mtan j(\omega;c)=\CF^2\norm{r_{V,j}(\omega)}$ ($\mu$-independent),
$\val\equiv1$, and $\varsigma(t)=C_Bt$ with $C_B=\CF^2\sigma_B$; the
tangent majorants are independent of $c$\vth{, since in the linear
classes C1, C2, C4 and C6 the sensitivity $w_j$ itself does not depend
on $c$}.
\end{theorem}
\begin{proof}
Let $e:=u-v\in H^1_0$.  For all \oh{$\psi\in H^1_0$},
\oh{$\ip{\nabla u}{\nabla\psi}=\ip{z(c)}\psi$} and, integrating by parts
(legitimate since $\Delta v\in L^2$), \oh{$\ip{\nabla v}{\nabla\psi}
=-\ip{\Delta v}\psi$}; subtracting, \oh{$\ip{\nabla e}{\nabla\psi}=\ip{r}\psi$}.
Taking \oh{$\psi=e$}, Cauchy--Schwarz and \cref{lem:friedrichs} give
$\norm{\nabla e}^2\le\norm r\norm e\le\CF\norm r\norm{\nabla e}$, the
first bound; the second follows from \cref{lem:friedrichs} again.  The
tangent problem is $-\Delta w_j=\varphi_j$ with homogeneous data and no
dependence on $c$ or $u$, so the identical argument applies.  For (iii):
with $v$ fixed, $r(v;c')-r(v;c)=\sum_j(c'_j-c_j)\varphi_j$, so
$\norm{r(v;c')}\le\norm{r(v;c)}+\sigma_B\norm{c'-c}_2$; multiply by
$\CF^2$.
\end{proof}

\begin{proposition}[Smoothness of the truth in the linear classes]
\label{prop:linA3}
In C1, C2, C4 and C6 the control-to-state map $c\mapsto u(c)$ is affine,
so $\Jh$ is a convex quadratic, $\nabla\Jh$ is Lipschitz with
\oh{$L=\norm{\mathcal G}^2+\alpha$ where
$\mathcal G:\mathbb R^p\to H$, $c\mapsto\sum_jc_jw_j$ (with values in $H\times H$ for C4;
for C1 the columns are $(-\Delta)^{-1}\varphi_j$), so that
$\nabla^2\Jh=\mathcal G^*\mathcal G+\alpha I$ and $\nabla\Jh$ is $\zeta$-strongly monotone with
$\zeta=\sigma_{\min}(\mathcal G)^2+\alpha$}, and $\Jh\ge0$ is bounded
below: (A3) holds.  \oh{Here $\zeta>0$: in C1 ($p=1$, $\alpha=0$) $\zeta=\norm{w_1}^2>0$;
in C2 ($\alpha=0$) the sensitivities are proportional to $(1-e^{-D\lambda_kt})\sin k\pi x$,
$k=1,2$, hence linearly independent, so $\zeta>0$; in C4 $\zeta=\alpha$ since $\mathcal G$ has
rank at most $2<p$; in C6 $\zeta\ge\alpha$.} In C3 and C5 the control-to-state map is
$C^2$ on the bounded sets visited (\oh{\cref{prop:ctrl2state}; }implicit function theorem: the
linearized operators $-\partial_{xx}+3u^2$ and
$-\nu\partial_{xx}+\partial_x(u\,\cdot)$ are boundedly invertible on
\oh{$H^1_0$ under the monotonicity (C3),
respectively under the uniform coercivity $\kappa_{\min}>0$ of \cref{lem:C5apriori}(iii), which holds on
all of $\Cad$ when $\norm{z(c)}<z_{\mathrm{crit}}$ there (C5)}), so $\Jh$ is
$C^2$ with bounded Hessian on \oh{$\Cad\cap(S_0+\bar B_{\Delta_{\max}})$
(bounded because $\alpha>0$ in C3 and because $\Cad$ is compact in C5)} and
(A3) holds there.  (A2), by contrast, concerns the
network $\Jth$ and is covered by \cref{prop:observable}, not by any
property of the PDE.
\end{proposition}

\subsection{C2: parabolic}\label{app:C2}

Let $V:=H^1_0(0,1)$,  $V^*=H^{-1}(0,1)$, the Gelfand
triple \oh{$V\subset L^2(0,1)\subset V^*$}, and
\oh{$W(0,T):=\{u\in L^2(0,T;V):u_t\in L^2(0,T;V^*)\}\hookrightarrow C([0,T];L^2(0,1))$}
\citep[\S5.9.2]{Evans}.  The state equation is
\begin{equation}\label{eq:C2pde}
\partial_tu-D\,\partial_{xx}u=\oh{z(c)}\ \text{ in }Q=(0,1)\times(0,T),\qquad
u(0,\cdot)=u(1,\cdot)=0,\qquad u(\cdot,0)=0,
\end{equation}
with $D>0$ and \oh{$z(c)\in L^2(Q)$} affine in $c$; the problem is ill
posed for $D\le0$ (for $D<0$ it is a backward heat equation; for $D=0$
there is no smoothing and no Friedrichs absorption).  For
\oh{$z\in L^2(0,T;L^2(0,1))$} there is a unique weak solution $u\in W(0,T)$
\citep[Thm.~7.1.3--4]{Evans}.  \oh{The objective tracks the state
over the whole cylinder $Q$,}
$\Jh(c)=\tfrac12\norm{u(c)-u_d}^2_{L^2(Q)}$,
i.e.\ Template A with $H=L^2(0,T;L^2(0,1))$.

\begin{theorem}[C2 certificate]\label{thm:C2cert}
Let $v\in W(0,T)$ satisfy the boundary and initial conditions of
\eqref{eq:C2pde} exactly, with residual
\oh{$r(v;c):=z(c)-\partial_tv+D\partial_{xx}v\in L^2(Q)$}.  Then, with
$\CF=1/\pi$ and $e:=u-v$,
\begin{equation}\label{eq:C2}
\norm{\partial_xe}_{L^2(Q)}\le\frac\CF D\norm r_{L^2(Q)},\quad
\norm e_{L^2(Q)}\le\frac{\CF^2}D\norm r_{L^2(Q)},\quad
\norm{e(T)}_{L^2(0,1)}\le\frac{\CF}{\sqrt{2D}}\norm r_{L^2(Q)} .
\end{equation}
The tangent equations $\partial_tw_j-D\partial_{xx}w_j=\varphi_j$ carry
the same homogeneous data and the same bounds.  \cref{as:cert} holds
with these functionals ($\mu$-independent tangents, $\val\equiv1$) and
$C_B=(\CF^2/D)\sigma_B$ with $\sigma_B$ in $L^2(Q)$.
\end{theorem}
\begin{proof}
\emph{Energy route.}  The error $e=u-v\in W(0,T)$ satisfies
\oh{$\ip{e_t(t)}{\psi}_{V^*,V}+D\ip{e_x(t)}{\psi_x}=\ip{r(t)}\psi$} for all
\oh{$\psi\in V$} and a.e.\ $t$, with $e(0)=0$.  Since $e\in W(0,T)$, the map
\oh{$t\mapsto\norm{e(t)}^2_{L^2(0,1)}$} is absolutely continuous with
\oh{$\tfrac{d}{dt}\norm{e(t)}^2_{L^2(0,1)}=2\ip{e_t(t)}{e(t)}_{V^*,V}$} a.e.\
\citep[Thm.~5.9.3]{Evans}; this is the step that requires the Gelfand
triple, since \oh{$e_t(t)\notin L^2(0,1)$} in general.  Testing with \oh{$\psi=e(t)$} and
integrating over $(0,T)$,
\begin{ohpart}
\[
\begin{split}\tfrac12\norm{e(T)}^2_{L^2(0,1)}+D\norm{e_x}^2_{L^2(Q)}&=\int_0^T\ip{r(t)}{e(t)}dt\\
&\le\norm r_{L^2(Q)}\norm e_{L^2(Q)}\le\CF\norm r_{L^2(Q)}\norm{e_x}_{L^2(Q)},\end{split}
\]
\end{ohpart}
by Cauchy--Schwarz in $L^2(Q)$ and \cref{lem:friedrichs} applied for
a.e.\ $t$ followed by integration in $t$.  If $\norm{e_x}_{L^2(Q)}=0$
then $e=0$ a.e.\ by \cref{lem:friedrichs} and all bounds are trivial;
otherwise dividing by $D\norm{e_x}_{L^2(Q)}$ gives the first bound, the
second follows from \cref{lem:friedrichs} once more, and discarding the
gradient term instead gives $\tfrac12\norm{e(T)}^2\le\norm r\norm e
\le(\CF^2/D)\norm r^2$, i.e.\ $\norm{e(T)}\le\sqrt2\,\CF D^{-1/2}\norm r$.

\emph{Modal route (same constants, sharper terminal bound, and the
validation solution).}  Expand $e(\cdot,t)=\sum_{k\ge1}e_k(t)\sqrt2\sin(k\pi x)$
and $r$ likewise; each mode solves $e_k'+D\lambda_ke_k=r_k$, $e_k(0)=0$,
$\lambda_k=k^2\pi^2$, whence $e_k(t)=\int_0^te^{-D\lambda_k(t-s)}r_k(s)\,ds$.
Young's convolution inequality gives $\norm{e_k}_{L^2(0,T)}\le
\norm{e^{-D\lambda_k\,\cdot}}_{L^1(0,\infty)}\norm{r_k}_{L^2(0,T)}
=(D\lambda_k)^{-1}\norm{r_k}_{L^2(0,T)}$, so
$\norm e^2_{L^2(Q)}=\sum_k\norm{e_k}^2\le(D\lambda_1)^{-2}\norm r^2_{L^2(Q)}$
and $\norm{e_x}^2_{L^2(Q)}=\sum_k\lambda_k\norm{e_k}^2\le(D^2\lambda_1)^{-1}
\norm r^2$: exactly the two constants of the energy route, now seen to be
attained in the limit of a slowly varying first-mode residual on a long
horizon.  For the terminal value, Cauchy--Schwarz in $s$ gives
$|e_k(T)|\le\norm{r_k}_{L^2(0,T)}\bigl(\int_0^Te^{-2D\lambda_ks}ds\bigr)^{1/2}
\le(2D\lambda_k)^{-1/2}\norm{r_k}$, hence
$\norm{e(T)}\le(2D\lambda_1)^{-1/2}\norm r_{L^2(Q)}=\CF(2D)^{-1/2}\norm r_{L^2(Q)}$,
which is the third bound in \eqref{eq:C2} and improves the energy route
by a factor $2$.  The same expansion gives the exact solution by
superposition: $u(c)=u_0+\sum_jc_jU_j$ with
$U_j(x,t)=\sum_k\bigl(\int_0^te^{-D\lambda_k(t-s)}\hat\varphi_{j,k}(s)ds\bigr)
\sqrt2\sin k\pi x$; for the time-independent loads of the experiment
($\varphi_k=\sin k\pi x$, $k=1,2$) this is
\oh{$u=\sum_{k=1}^2c_k\,\tfrac{1-e^{-D\lambda_kt}}{D\lambda_k}\sin k\pi x$},
the ``Fourier solution'' used for validation in \cref{app:expdata}.
The shift bound is as in \cref{thm:C1cert}, with the $L^2(Q)$ norms of
the loads.
\end{proof}

\subsection{C3: semilinear monotone}\label{app:C3}
\vth{The reduced objective of this case is not convex on $\Cad$, so
\cref{thm:gap} does not apply (\cref{rem:gaplocal}); the terminal
certificate certifies stationarity.}

\begin{theorem}[C3 certificates]\label{thm:C3cert}
Let $-u''+u^3=z(c)$ on $(0,1)$, $u\in H^1_0$, $z(c)$ affine in $c$, and
let $v\in H^1_0$ with $v''\in L^2$ have residual $r(v;c):=v''-v^3+z(c)$.
Then with $\CF=1/\pi$,
\begin{equation}\label{eq:C3state}
\norm{(u-v)'}\le\CF\norm r,\qquad\norm{u-v}\le\CF^2\norm r,\qquad
\norm{u-v}_\infty\le\tfrac12\CF\norm r .
\end{equation}
Let $w_j$ solve the tangent equation $-w_j''+3u^2w_j=\varphi_j$ and let
$\omega\in H^1_0$ have tangent residual
$r_{V,j}(\omega;v):=\omega''-3v^2\omega+\varphi_j$.  Then, whenever
$\norm{u-v}\le\mu$,
\begin{equation}\label{eq:C3tan}
\norm{w_j-\omega}\le\CF^2\bigl(\norm{r_{V,j}(\omega;v)}
+3M_v\norm\omega_\infty\mu\bigr)=:\Mtan j(\omega;c,v,\mu),
\end{equation}
where $M_v:=2\norm v_\infty+\tfrac12\CF\norm{r(v;c)}\ge\norm{u+v}_\infty$
is computable.
\cref{as:cert} holds with these functionals ($\Mtan j$ affine, hence
nondecreasing, in $\mu$; $\val\equiv1$), and the state shift bound is
the C1 formula.
\end{theorem}
\begin{proof}
\emph{Existence and uniqueness.}  $A(u):=-u''+u^3$ is strictly monotone:
$\ip{A(u_1)-A(u_2)}{u_1-u_2}=\norm{(u_1-u_2)'}^2+\int(u_1^3-u_2^3)(u_1-u_2)
\ge\norm{(u_1-u_2)'}^2$, coercive and hemicontinuous, so by Browder--Minty
it is a bijection $H^1_0\to H^{-1}$ \citep{Troeltzsch,HPUU}.
\emph{State bound.}  With $e=u-v$, for all \oh{$\psi\in H^1_0$},
\oh{$\ip{e'}{\psi'}+\ip{u^3-v^3}\psi=\ip r\psi$}; taking \oh{$\psi=e$} and discarding the
nonnegative monotone term, $\norm{e'}^2\le\ip re\le\CF\norm r\norm{e'}$,
which yields \eqref{eq:C3state} with \cref{lem:friedrichs,lem:embed}.
\emph{Tangent bound.}  Let $\epsilon:=w_j-\omega$; for \oh{$\psi\in H^1_0$},
\oh{$\ip{\epsilon'}{\psi'}+\ip{3u^2w_j-3v^2\omega}\psi=\ip{r_{V,j}}\psi$}.  Using
$3u^2w_j-3v^2\omega=3u^2\epsilon+3(u^2-v^2)\omega$ and \oh{$\psi=\epsilon$},
$\norm{\epsilon'}^2+3\int u^2\epsilon^2=\ip{r_{V,j}}\epsilon
-3\int(u^2-v^2)\omega\epsilon$.  The second term on the left is
discarded; pointwise $|u^2-v^2|\le M_v|e|$ with
$\norm{u+v}_\infty\le2\norm v_\infty+\norm e_\infty\le M_v$ by
\eqref{eq:C3state}; hence $\norm{\epsilon'}^2\le(\norm{r_{V,j}}
+3M_v\norm\omega_\infty\norm e)\CF\norm{\epsilon'}$ and \eqref{eq:C3tan}
follows with $\norm e\le\mu$ and \cref{lem:friedrichs}.
\end{proof}

\subsection{C4: hyperbolic (wave)}\label{app:C4}

Let \oh{$u_{tt}-a^2u_{xx}=z(c)$} on $(0,1)\times(0,T)$, $a>0$, with
homogeneous Dirichlet lateral conditions and $u(\cdot,0)=u_t(\cdot,0)=0$,
\oh{$z(c)\in L^1(0,T;L^2(0,1))$} affine in $c$\oh{ (time dependence of the
load through the basis is allowed and used)}.  \begin{ohpart}
With $V=H^1_0(0,1)$ the state $u(c)$ is the energy solution of
\cref{lem:wavegroup} with load $z(c)$, so $(u,u_t)\in C([0,T];V\times L^2(0,1))$
and $u(T)\in V$, $u_t(T)\in L^2(0,1)$ are well defined; $u(c)=u_0+\sum_jc_jw_j$ is
affine in $c$, $w_j$ being the energy solution for the load $\varphi_j$ (this
settles differentiability of $c\mapsto(u(T),u_t(T))$ for C4), so Template B of
\cref{thm:assembly} applies with
$\Jh=\tfrac12\norm{u(T)-u_d}^2+\tfrac12\norm{u_t(T)}^2+\tfrac\alpha2|c|^2$.
\end{ohpart}

\begin{ohpart}
\begin{lemma}[Energy solutions of the wave equation]\label{lem:wavegroup}
Let $V=H^1_0(0,1)$, $a>0$, and let $\mathfrak X:=V\times L^2(0,1)$ carry the
energy norm $\norm{(y,\eta)}_{\mathfrak X}^2:=a^2\norm{y_x}^2+\norm\eta^2$.  The operator
$\mathcal A(y,\eta):=(\eta,\,a^2y_{xx})$, $D(\mathcal A)=(H^2\cap V)\times V$, generates a
unitary $C_0$-group $S(t)$ on $\mathfrak X$.  For $g\in L^1(0,T;L^2(0,1))$ the mild
solution $Y(t)=\int_0^tS(t-s)(0,g(s))\,ds$ lies in $C([0,T];\mathfrak X)$, satisfies
$\norm{Y(T)}_{\mathfrak X}\le\int_0^T\norm{g(s)}\,ds$, and $Y=(y,y_t)$ with
$y\in C([0,T];V)\cap C^1([0,T];L^2(0,1))$.  We call $y$ the \emph{energy solution}
of $y_{tt}-a^2y_{xx}=g$, $y(0)=y_t(0)=0$ \citep{CazenaveHaraux98}.
\end{lemma}
\begin{proof}
$\mathcal A$ is skew-symmetric by integration by parts, and $I\pm\mathcal A$ is onto:
$(y\mp\eta,\,\eta\mp a^2y_{xx})=(h_1,h_2)\in V\times L^2$ reduces to
$-a^2y_{xx}+y=h_1\pm h_2\in L^2$, solved in $H^2\cap V$ (Lax--Milgram), with
$\eta=\pm(y-h_1)\in V$.  Hence $\mathcal A$ is skew-adjoint and generates a unitary
group by Stone's theorem \citep[Ch.~1, \S10]{Pazy83}.  For the mild solution,
continuity and $\norm{Y(T)}\le\int_0^T\norm{S(T-s)(0,g(s))}ds=\int_0^T\norm{g(s)}ds$
are \citep[Ch.~4, \S2]{Pazy83} together with unitarity.  Finally the first row of
$\mathcal A$ is the bounded map $(y,\eta)\mapsto\eta$, so the integrated equation
$Y=\mathcal A\int_0^\cdot Y+\int_0^\cdot(0,g)$ gives $y=\int_0^\cdot y_2$ for
$Y=(y,y_2)$, i.e.\ $y\in C^1([0,T];L^2)$ with $y_t=y_2$.
\end{proof}
\end{ohpart}
\begin{theorem}[Wave energy certificate]\label{thm:C4cert}
\oh{Let $v\in C^2([0,T];L^2(0,1))\cap C^1([0,T];V)\cap C([0,T];H^2(0,1)\cap V)$
with $v(0)=v_t(0)=0$ (tanh networks with a smooth mask and spline--modal
reconstructions are of this form), and have} residual \oh{$r(v;c):=v_{tt}-a^2v_{xx}-z(c)\in L^1(0,T;L^2)$}.  Set
$e:=u-v$ and $R(v;c):=\int_0^T\norm{r(v;c)(\cdot,t)}dt$.  Then
\begin{equation}\label{eq:C4}
\norm{e_t(T)}\le R,\qquad a\norm{e_x(T)}\le R,\qquad
\norm{e(T)}\le\frac{\CF R}a,\qquad\CF=\tfrac1\pi,
\end{equation}
and the same bounds hold for each tangent variable with $r$ replaced by
the tangent residual.  \cref{as:cert} holds with these functionals
(Template B assembly, $\val\equiv1$) and with
$C_B^{(1)}=\bigl(\sum_j(\int_0^T\norm{\varphi_j(t)}dt)^2\bigr)^{1/2}$ for
the velocity/gradient components and $C_B^{(0)}=\tfrac\CF aC_B^{(1)}$
for the position component; tangent majorants are $c$-independent.
\end{theorem}
\begin{proof}
\begin{ohpart}
Let $u$ be the energy solution of \cref{lem:wavegroup} for the load $z(c)$.
$Y_v:=(v,v_t)\in C^1([0,T];\mathfrak X)\cap C([0,T];D(\mathcal A))$ is a classical
solution of $Y_v'=\mathcal AY_v+(0,g_v)$ with $g_v:=v_{tt}-a^2v_{xx}=z(c)+r$, hence
the mild solution for that forcing.  The mild formula is linear in the forcing, so
$\oh{Y_e}:=(u,u_t)-Y_v=(e,e_t)$ is the mild solution with forcing $(0,-r)$, and unitarity
gives $\norm{\oh{Y_e(T)}}_{\mathfrak X}\le\int_0^T\norm{r(s)}ds=R$, i.e.\
$a^2\norm{e_x(T)}^2+\norm{e_t(T)}^2\le R^2$, i.e.\ $E(T)\le R^2/2$ for the
energy $E:=\tfrac12\norm{(e,e_t)}_{\mathfrak X}^2$.  The first
two bounds of \eqref{eq:C4} follow, the third from \cref{lem:friedrichs}.  The
tangent $w_j$ is the energy solution for the load $\varphi_j$ ($u(c)=u_0+\sum_jc_jw_j$),
and the argument is identical with $r_{V,j}(\omega)=\omega_{tt}-a^2\omega_{xx}-\varphi_j$.
The shift bound follows from
$R(v;c')\le R(v;c)+\int_0^T\norm{\sum_j\delta c_j\varphi_j(t)}dt$ with
Minkowski's inequality and Cauchy--Schwarz in $\mathbb R^p$.
\end{ohpart}
\end{proof}

\begin{remark}[Closed form, dependence on the horizon, and the limits
of the certificate]\label{rem:C4closed}
In the instantiation the load is a single spatial mode,
$\oh{z(x,t;c)}=\oh{g(t;c)}\sin\pi x$ with $\oh{g(t;c)}=\sum_kc_kB_k(t)$ in a B-spline
basis.  Then $u(x,t)=y(t)\sin\pi x$ with the modal ODE
$y''+(a\pi)^2y=\oh{g}$, $y(0)=y'(0)=0$, solved by Duhamel's formula
\[
y(t)=\frac1{a\pi}\int_0^t\sin\bigl(a\pi(t-s)\bigr)\oh{g(s)}\,ds,\qquad
y'(t)=\int_0^t\cos\bigl(a\pi(t-s)\bigr)\oh{g(s)}\,ds .
\]
Both terminal values are linear in $c$, $y(T)=\ip{q_0}c$,
$y'(T)=\ip{q_1}c$ with $(q_0)_k=\tfrac1{a\pi}\int_0^T\sin(a\pi(T-s))B_k(s)ds$
and $(q_1)_k=\int_0^T\cos(a\pi(T-s))B_k(s)ds$, so (with
$u_d=\gamma\sin\pi x$ and $\norm{\sin\pi x}^2=\tfrac12$) the reduced
objective is the explicit convex quadratic
$\Jh(c)=\tfrac14\bigl[(\ip{q_0}c-\gamma)^2+\ip{q_1}c^2\bigr]+\tfrac\alpha2|c|^2$,
with Hessian $\tfrac12(q_0q_0^\top+q_1q_1^\top)+\alpha I$, hence
$L=\tfrac12(\norm{q_0}^2+\norm{q_1}^2)+\alpha$ and strong convexity
modulus \oh{$\zeta=\alpha$}.  This is the ``modal Duhamel'' reference solver of
\cref{app:expsolvers}, and it makes the dependence on the horizon
explicit: the reachable set of $(y(T),y'(T))$ is all of $\mathbb R^2$ for
every $T>0$ (the windows $\sin(a\pi(T-\cdot))$ and $\cos(a\pi(T-\cdot))$
are linearly independent on any interval), so this one-mode problem is
exactly controllable for every horizon, but $\norm{q_0}=O(T^{3/2})$ and
$\norm{q_1}=O(T^{1/2})$ as $T\to0$, so the control needed to reach a
given target grows like $T^{-3/2}$ and the energy budget becomes the
binding constraint.  For the full wave equation with a control acting on
a strict subregion the reachable set itself depends on $T$ through the
geometric control condition (on $(0,1)$, a time of order twice the
distance the waves must travel), and the corresponding observability
constants degenerate as $T$ approaches the critical time
\citep{Zuazua05}; the certificate \eqref{eq:C4} is unaffected by this
(it is a statement about $\norm{u-v}$ for the given $c$), but its
right-hand side $R$ grows linearly in $T$ for a residual of fixed size:
hyperbolic problems provide no contraction, so certified accuracy
degrades with the horizon, a property of the PDE rather than of the
certification technique; long horizons require restarts or sharper
flux-based majorants.
\end{remark}

\subsection{C5: nonlinear advective (steady Burgers)}\label{app:C5}
\vth{As for C3, \cref{thm:gap} does not apply (\cref{rem:gaplocal}).}

\begin{theorem}[Conditional state certificate]\label{thm:C5cert}
Let $-\nu u''+(u^2/2)'=z(c)$ on $(0,1)$, $\nu>0$, $u\in H^1_0$, and let
$v\in H^1_0$ have residual $r(v;c):=\nu v''-vv'+z(c)$.  Put
$M:=\norm{u+v}_{L^\infty}$ and $\kappa:=\nu-\tfrac12M\CF$, $\CF=1/\pi$.
If $\kappa>0$ then, with $e=u-v$,
\begin{equation}\label{eq:C5state}
\norm{e'}\le\frac{\CF\norm r}\kappa,\qquad\norm e\le\frac{\CF^2\norm r}\kappa,
\qquad\norm e_\infty\le\frac{\CF\norm r}{2\kappa} .
\end{equation}
\end{theorem}
\begin{proof}
For \oh{$\psi\in H^1_0$}: \oh{$\nu\ip{e'}{\psi'}+\ip{\tfrac12(u^2-v^2)'}\psi=\ip r\psi$}.
Taking \oh{$\psi=e$} and integrating the advection term by parts,
$\nu\norm{e'}^2-\int_0^1\tfrac{u+v}2\,e\,e'\,dx=\ip re$.  With
$\norm{(u+v)/2}_\infty=M/2$ and \cref{lem:friedrichs},
$|\int\tfrac{u+v}2ee'|\le\tfrac M2\CF\norm{e'}^2$; hence
$\kappa\norm{e'}^2\le\ip re\le\CF\norm r\norm{e'}$, which is
\eqref{eq:C5state} after division and \cref{lem:friedrichs,lem:embed}.
\end{proof}

\begin{ohpart}
\begin{lemma}[Burgers: a-priori bound, uniqueness, coercivity]\label{lem:C5apriori}
Let $\nu>0$, $z\in L^2(0,1)$, $\CF=1/\pi$ and $z_{\mathrm{crit}}:=2\nu^2/\CF^2$.
(i) $-\nu u''+(u^2/2)'=z$ has a weak solution $u\in H^1_0(0,1)$.
(ii) Every weak solution satisfies $\nu\norm{u'}\le\CF\norm z$ and
$\norm u_{L^\infty}\le U_a(z):=\CF\norm z/(2\nu)$.
(iii) If $\norm z<z_{\mathrm{crit}}$ the solution is unique, and with
$\kappa_{\min}(z):=\nu(1-\norm z/z_{\mathrm{crit}})>0$
\[
\nu\norm{w'}^2+\ip{(uw)'}{w}\ \ge\ \kappa_{\min}(z)\,\norm{w'}^2\qquad\forall w\in H^1_0 .
\]
Hence $w\mapsto-\nu w''+(uw)'$ is an isomorphism $H^1_0\to H^{-1}$ and
$z\mapsto u$ is $C^\infty$ from $\{\norm z<z_{\mathrm{crit}}\}\subset L^2$ to $H^1_0$.
\end{lemma}
\begin{proof}
(ii) Testing with $u$, $\int_0^1(u^2/2)'u\,dx=[u^3/3]_0^1=0$, so
$\nu\norm{u'}^2=\ip zu\le\CF\norm z\norm{u'}$; then \cref{lem:embed}.
(i) Galerkin approximation in the sine basis and Brouwer's theorem, as for the
stationary Navier--Stokes equations \citep[Ch.~II, Lemma~1.4]{Temam77}: by (ii),
$\ip{F_n(u)}u=\nu\norm{u'}^2-\ip zu>0$ on a large sphere; the bound is uniform in
$n$, and the quadratic term passes to the limit by the compact embedding
$H^1_0(0,1)\hookrightarrow C([0,1])$.
(iii) For two solutions and $e=u_1-u_2$, testing the difference with $e$ gives
$\nu\norm{e'}^2=\int\tfrac{u_1+u_2}2ee'\le U_a\CF\norm{e'}^2$ by (ii), and
$\nu-\CF U_a=\kappa_{\min}>0$ forces $e=0$.  The same bound with
$\norm u_\infty\le U_a$ gives the coercivity; the isomorphism is Lax--Milgram and the
smoothness of $z\mapsto u$ the implicit function theorem, as in the proof of
\cref{prop:ctrl2state}.
\end{proof}
\end{ohpart}
The margin $\kappa$ involves the unknown $u$ through $M$; the next
theorem replaces it by a computable quantity \oh{(using the a-priori bound of
\cref{lem:C5apriori})}, the validity
flag of \cref{as:cert}(ii) for C5.

\begin{theorem}[Verified fixed-point closure]\label{thm:C5fp}
Let $U:=\norm v_{L^\infty}$, $\rho:=\norm{r(v;c)}$,
$\kappa(d):=\nu-(U+\tfrac d2)\CF$, and consider
$d\,\kappa(d)=\tfrac12\CF\rho$, i.e.
\begin{equation}\label{eq:quadfp}
\tfrac\CF2d^2-(\nu-U\CF)d+\tfrac12\CF\rho=0,\qquad
\mathcal D:=(\nu-U\CF)^2-\CF^2\rho .
\end{equation}
Assume (V1) $\nu-U\CF>0$ and $\mathcal D\ge0$, with
$d_-:=(\nu-U\CF-\sqrt{\mathcal D})/\CF$ the smaller root (so
\oh{$\kappa(d_-)>0$}); \oh{(V2$'$) $U+U_a(z(c))<d_+$, where
$d_+:=(\nu-U\CF+\sqrt{\mathcal D})/\CF$ is the larger root and $U_a$ is the bound of
\cref{lem:C5apriori}.}  Then \oh{every weak solution $u$ satisfies} $\norm e_\infty\le d_-$, and
\eqref{eq:C5state} holds with $\kappa$ replaced by the computable
$\kappa(d_-)>0$.
\end{theorem}
\begin{proof}
\begin{ohpart}
Let $u$ be any weak solution and $d^*:=\norm{u-v}_\infty$.  By
\cref{lem:C5apriori}(ii), $d^*\le U+U_a<d_+\le d_-+d_+$, hence $\kappa(d^*)>0$ (the sum
of the roots is $2(\nu-U\CF)/\CF$, the zero of $\kappa$).  Since
$M=\norm{u+v}_\infty\le2U+d^*$, the margin of \cref{thm:C5cert} is $\ge\kappa(d^*)>0$, and
\eqref{eq:C5state} with \cref{lem:embed} gives $d^*\kappa(d^*)\le\tfrac12\CF\rho$, i.e.\
$\tfrac\CF2d^{*2}-(\nu-U\CF)d^*+\tfrac12\CF\rho\ge0$, so $d^*\le d_-$ or $d^*\ge d_+$;
the latter is excluded.  As $\kappa$ is nonincreasing, the margin is
$\ge\kappa(d^*)\ge\kappa(d_-)=\tfrac12\bigl((\nu-U\CF)+\sqrt{\mathcal D}\bigr)>0$.
\end{ohpart}
\end{proof}

\begin{ohpart}
(V2$'$) is a computable inequality; it is not binding for small $\rho$, since
$d_+\to2(\nu-U\CF)/\CF$ as $\rho\to0$.
\end{ohpart}

\begin{ohpart}
\begin{theorem}[Linearized (tangent) certificate]\label{thm:C5tan}
Let $w$ solve $-\nu w''+(uw)'=\varphi_j$ in $H^1_0$ and let $\omega\in H^1_0$
have tangent residual $r_V(\omega;v):=\nu\omega''-(v\omega)'+\varphi_j$.  Put
$\kappa_{\mathrm{lin}}:=\nu-\norm u_{L^\infty}\CF$ and
$\underline\kappa_{\mathrm{lin}}:=\max\{\kappa_{\min}(z(c)),\ \nu-(\norm v_\infty+d_-)\CF\}$;
the first term counts only if $\norm{z(c)}<z_{\mathrm{crit}}$ (\cref{lem:C5apriori}), the second
is computable via \cref{thm:C5fp}, and both are lower bounds for $\kappa_{\mathrm{lin}}$.  If
$\underline\kappa_{\mathrm{lin}}>0$ then, whenever $\norm{u-v}\le\mu$,
\begin{equation}\label{eq:C5tanbound}
\begin{aligned}
\norm{(w-\omega)'}&\le\frac1{\underline\kappa_{\mathrm{lin}}}
\bigl(\CF\norm{r_V(\omega;v)}+\norm\omega_{L^\infty}\mu\bigr),\\
\norm{w-\omega}&\le\frac{\CF}{\underline\kappa_{\mathrm{lin}}}
\bigl(\CF\norm{r_V(\omega;v)}+\norm\omega_{L^\infty}\mu\bigr).
\end{aligned}
\end{equation}
The validity flag for C5 tests $\nu-U\CF>0$, $\mathcal D\ge0$, (V2$'$) and
$\underline\kappa_{\mathrm{lin}}>0$.
\end{theorem}
\end{ohpart}
\begin{proof}
With $\epsilon:=w-\omega$ and $(uw)'-(v\omega)'=(u\epsilon)'+((u-v)\omega)'$,
for \oh{$\psi\in H^1_0$}: \oh{$\nu\ip{\epsilon'}{\psi'}+\ip{(u\epsilon)'}\psi=\ip{r_V}\psi
-\ip{((u-v)\omega)'}\psi$}.  Take \oh{$\psi=\epsilon$}: integrating by parts,
$|\ip{(u\epsilon)'}\epsilon|=|\int u\epsilon\epsilon'|\le\norm u_\infty\CF
\norm{\epsilon'}^2$, $|\ip{((u-v)\omega)'}\epsilon|=|\int(u-v)\omega\epsilon'|
\le\norm\omega_\infty\norm{u-v}\norm{\epsilon'}$ and
$|\ip{r_V}\epsilon|\le\CF\norm{r_V}\norm{\epsilon'}$.  Collecting gives
the claim; \oh{the two lower bounds for $\kappa_{\mathrm{lin}}$ use
$\norm u_\infty\le U_a$ (\cref{lem:C5apriori}) and $\norm u_\infty\le\norm v_\infty+d_-$
(\cref{thm:C5fp}), and the $L^2$ bound follows from \cref{lem:friedrichs}}.
\end{proof}

\vth{For fixed $v$, $\rho(c')\le\rho(c)+
\sigma_B\norm{c'-c}$, and $\rho\mapsto\CF^2\rho/\kappa(d_-(\rho))$ is
nondecreasing, so \cref{as:cert}(iii) holds for C5 with
$\varsigma$ given by this map evaluated at $\rho(c)+\sigma_B\norm{c'-c}$.}

\subsection{C6: pointwise state constraints}\label{app:C6}

\begin{ohpart}
C6 is an \emph{extension} of the framework, not an instance of its full theory:
the state constraint makes the feasible set depend on the state, whereas the
theory of \cref{sec:theory} needs one fixed convex feasible set
(\cref{lem:path}, \cref{thm:T5}).  What is proved and certified for C6 is
feasibility of every returned point (\cref{thm:C6feas}) and descent of every
accepted step (\cref{thm:descent}); no criticality claim is made.
\end{ohpart}
Let $\Osc\subseteq[0,1]$ be a closed set (in the experiment
$\Osc=[0.4,0.6]$) on which the state is required to satisfy
$u(x)\le u_{\max}$; the feasible set of the true problem is
$\Cad=\{c\in B:|c|^2\le P_{\max},\ u(x;c)\le u_{\max}\ \forall x\in\Osc\}$\oh{,
where $B=\prod_j[c_j^-,c_j^+]$ is the box of coefficient bounds of
\cref{tab:casedata} (\cref{app:expdata})}
which is convex because $c\mapsto u(x;c)$ is affine.

\begin{theorem}[Certified feasibility]\label{thm:C6feas}
Let $-u''=z(c)$ on $(0,1)$, $u\in H^1_0$, $z(c)$ affine in $c$, and let
$v\in H^1_0$ have residual $r(v;c)=v''+z(c)$.  Define the computable
margin $\varepsilon_\infty(v;c):=\tfrac12\CF\norm{r(v;c)}\ge\norm{u-v}_{L^\infty}$,
$\CF=1/\pi$.  If the tightened surrogate constraint
\begin{equation}\label{eq:tight}
v(x)+\varepsilon_\infty(v;c)\le u_{\max}\qquad\text{for all }x\in\Osc
\end{equation}
holds, then the true state satisfies $u(x)\le u_{\max}$ on $\Osc$.
\cref{as:cert} holds with the one-dimensional C1 functionals, and
$\varepsilon_\infty(v;c')\le\varepsilon_\infty(v;c)+\tfrac12\CF\sigma_B\norm{c'-c}$.
\end{theorem}
\begin{proof}
By the one-dimensional case of \cref{thm:C1cert}, $\norm{(u-v)'}\le\CF\norm r$,
and by \cref{lem:embed} $\norm{u-v}_\infty\le\tfrac12\CF\norm r
=\varepsilon_\infty$.  Hence for $x\in\Osc$,
$u(x)\le v(x)+\varepsilon_\infty\le u_{\max}$ by \eqref{eq:tight}.
\end{proof}

\begin{vthpart}
The implementation solves the inner subproblem with $\varepsilon_\infty$
frozen at the value certified at the center and re-certifies the
returned point with a fresh margin; only a point that passes the fresh
test \eqref{eq:tight} is claimed feasible, and by \cref{thm:C6feas} it
then is.  Anchored margins
$\min\{\varepsilon_\infty(\uth(c);c),\
\tfrac12\CF\norm{r(\uh;c)}+\norm{\uh-\uth(c)}_\infty\}$ are valid by
the triangle inequality and \cref{lem:embed}.

\paragraph{Scope of the C6 claim.}
The algorithm projects onto the certified inner approximation
$\Cad_\theta:=\{c:\uth(x;c)+\varepsilon_\infty(c)\le u_{\max}
\text{ on }\Osc\}\cap(\text{box}\cap\text{power ball})\subseteq\Cad$,
which is convex only if $\uth$ is affine in $c$ there, while convexity
of the feasible set enters the theory through \cref{lem:path} and
\cref{thm:T5}.  No criticality claim is therefore made for C6; the
run's $\chit+\etahg$ relative to $\Cad_\theta$ ($8.0\cdot10^{-5}$) is a
diagnostic.  What is certified is feasibility of every returned point \oh{and}
descent of every accepted step.  \oh{The optimality gap is \emph{not} certified by the
method: it is verified offline with the exact solution map of the
one-dimensional problem (piecewise polynomial in $x$, affine in $c$), which the
majorants of \cref{thm:C6feas} do not enter.  With this map the exact quadratic
objective is minimized over the node relaxation of $\Cad$ (state constraint at
$2001$ nodes of $\Osc$, box, power ball; a superset of $\Cad$, so its minimum is
a lower bound on $\min_{\Cad}\Jh$), and weak duality at computed multipliers,
evaluated in exact arithmetic, certifies that lower bound.  The same computation
applies to any feasible control: it gives}
$\Jh(c_{\mathrm{ret}})-\min_{\Cad}\Jh\le5.73\cdot10^{-6}$ for the
SA-CPITR point\oh{,}  $5.43\cdot10^{-6}$ for the CPITR point \oh{and $3.70\cdot10^{-4}$ for the (feasible but
uncertified) frozen surrogate}, with dual and
primal values agreeing to $8\cdot10^{-16}$.  \oh{On feasibility: the runs use a margin
larger by $\sqrt2$ than \cref{thm:C6feas}; on the validation grid the solver-free point of the
campaign misses that margin by $2\cdot10^{-7}$ (surrogate maximum $0.059863$ plus
$1.373\cdot10^{-4}$) but passes the sharp margin with slack $4\cdot10^{-5}$.  Over the $26$
non-frozen C6 runs of the ablation, $24$ pass the sharp test and all $26$ are truly feasible
(smallest slack $1.2\cdot10^{-4}$).} The exact criticality of
the SA-CPITR point relative to $\Cad$ is $2.0\cdot10^{-3}$, twenty times
$\tol$: the conservatism of the inner set shows in the criticality and
is negligible in the objective.
\end{vthpart}

\cref{lem:embed} has no analogue for $d\ge2$ ($H^1\not\hookrightarrow
L^\infty$); for $d\le3$ one may use $H^2\hookrightarrow C^0$, which
requires a computable $H^2$ bound available only under additional
structure \citep{Grisvard}; classical theory for state-constrained
elliptic control is \citep{Casas86,HintermullerKunisch}.

\subsection{Anchor-growth constants and existence of certifying
surrogates}

\begin{table}[h]\centering\small
\caption{Anchor-growth constants of \cref{as:cert}(iii).  They are
diagnostic: the algorithm re-evaluates $\Mst(\uh;c)$ at the query
control, so no growth constant enters any certificate.}
\label{tab:CB}
\begin{tabular}{@{}lllll@{}}
\toprule
case & $\CF$ & state $C_B$ & tangent growth & conditional?\\
\midrule
C1 & $1/(\pi\sqrt2)$ & $\CF^2\sigma_B$ & none & no\\
C2 & $1/\pi$ & $(\CF^2/D)\sigma_B$ & none & no\\
C3 & $1/\pi$ & $\CF^2\sigma_B$ & via $\mu$ only & no\\
C4 & $1/\pi$ & $C_B^{(m)}$ per component & none & no\\
C5 & $1/\pi$ & monotone formula (\cref{app:C5}) & via $\kappa_{\mathrm{lin}},\mu$ & yes\\
C6 & $1/\pi$ & $\CF^2\sigma_B$ ($+$ margin) & none & no\\
\bottomrule
\end{tabular}
\end{table}

\vsv{No guarantee is claimed that training produces a network
satisfying (A1), and PINN training is known to fail on stiff or
advection-dominated regimes \citep{Krishnapriyan21,WangYuPerdikaris}.
(A1) is therefore a hypothesis; its violation is detectable at run time
by \cref{thm:race}, and there the solve events of \cref{def:events}
take over.}
\section{The full algorithm, the events, and the implementation
layer}\label{app:events}

\subsection{The two solve events}\label{app:eventsdef}
\begin{definition}[Events, roles, discipline, budget]\label{def:events}
Let $d_k:=\etahg(c_k)/\tau_k$ be the \emph{deficit} of the gradient
certificate, where $\tau_k$ is the current demand: the right-hand side of
\eqref{eq:ggate} outside tolerance, and $\tol-\chit(c_k)$ once
$\chit(c_k)\le\tfrac12\tol$.  A rejection is \emph{certificate-width
dominated} if $\rho^{\mathrm{raw}}_k:=(\Jth(c_k)-\Jth(c_k+s_k))/\pred_k
\ge\eta_1>\hat\rho_k$.  Solves are spent only on two events, subject to
\vred{an event budget $N_{\max}$ (counted in anchor events; the PDE
solves one event costs are stated in \cref{sec:expsetup})} and a gain
factor $\vartheta\in(0,1)$:
\emph{E$_J$ (value-limited $\to$ state anchor)}: $n_{\mathrm{ns}}$
consecutive certificate-width-dominated rejections; the solve is
committed only if it sharpens the anchored state majorant by the factor
$\vartheta$, else the role is disabled at that center.
\emph{E$_g$ (gradient-limited $\to$ gradient anchor)}: $d_k>1$ after the
refinement budget for $n_g$ consecutive iterations without a decrease of
$d_k$ (refinement is losing the race against the demand,
\cref{thm:race}); the anchor is evaluated first in the anchored terminal
test $\chia+\etaga(c_k)\le\tol$ (\cref{thm:T5}), with mesh refinements
each required to reduce $\etaga$ by $\vartheta$, and if the test fails
outside tolerance the algorithm enters mode A.  Events never fire once
$N_{\max}$ \vred{events} are spent; the run then continues in surrogate mode
with the (dominant) anchored certificates and reports its
best-certified iterate.
\end{definition}

\subsection{The full algorithm}\label{app:algorithm}
\cref{alg:sacpitr} states SA-CPITR in full: the offline training, the
outer trust-region loop of \cref{sec:base}, the mode switch of
\cref{sec:modeA} and the two events of \cref{def:events}; the panel
letters in the margin comments refer to \cref{fig:overview}.  To state
both modes in one loop we write, at the center $c_k$,
\begin{equation}\label{eq:curmodel}
(m_k,\;g^m_k,\;\chi^m_k,\;\eta^m_{g,k})
:=\begin{cases}
\bigl(\Jth,\ \gth(c_k),\ \chit(c_k),\ \etahg(c_k)\bigr) & \text{in surrogate mode,}\\[2pt]
\bigl(m^A_k,\ \ga,\ \chia,\ \etaga(c_k)\bigr) & \text{in mode A, model \eqref{eq:modelA},}
\end{cases}
\end{equation}
for the current model, its gradient, its criticality
$\chi^m_k=\norm{\Pc(c_k-g^m_k)-c_k}$ and its gradient certificate, so
that the terminal test, the gradient gate, the deficit and the
subproblem read the same in both modes.  The value gate and the
certified ratio always use the surrogate values $\Jth$ with the anchored
certificates $\etahJ$.  Every quantity in the
algorithm is computable; the only calls to a PDE solver are the two
lines marked \textsc{solve}.

\paragraph{Reading the algorithm.}
\vsv{Lines \ref{ln:cert}--\ref{ln:term} of \cref{alg:sacpitr} are the
certificate layer (\cref{sec:certificates}); the terminal test of line
\ref{ln:term} is the only claim a run makes, an inequality between
computed numbers at the returned point (\cref{thm:T5}).  Lines
\ref{ln:ggate}--\ref{ln:race} are the gradient gate with its refinement
loop and the deficit that drives E$_g$; line \ref{ln:Eg} and the first
procedure of \cref{alg:events} are E$_g$ itself.  Line \ref{ln:step}
computes the step with the projected Cauchy safeguard, so
\cref{thm:cauchy} holds whatever the NLP solver returned; lines
\ref{ln:vgate}--\ref{ln:rho} are the value gate and the certified ratio
\eqref{eq:rho}, and lines \ref{ln:acc}--\ref{ln:rejend} the acceptance
test with the radius update and E$_J$ (line \ref{ln:EJ} and the second
procedure of \cref{alg:events}).  \cref{thm:descent} is the statement
about line \ref{ln:accstep}, \cref{thm:T3} about the whole loop, and
\cref{thm:T5} about lines \ref{ln:term}, \ref{ln:aret} and
\ref{ln:best}.  The reference implementation adds the devices
(H1)--(H6) of \cref{app:impllayer}, none of which touches a certificate
(\cref{prop:impllayer}).}

\renewcommand{\algorithmicrequire}{\textbf{Input:}}
\renewcommand{\algorithmicensure}{\textbf{Output:}}
\algrenewcommand{\algorithmiccomment}[1]{\hfill\mbox{{\color{gray}$\triangleright$ #1}}}
\newcommand{\algsep}[1]{\Statex\hspace{\algorithmicindent}{\color{gray}\textit{--- #1 ---}}}
\begin{algorithm}[H]
\footnotesize
\caption{SA-CPITR: the outer loop.  Trust-region constants
$0<\eta_1\le\eta_2<1$, $0<\gamma_s<1<\gamma_e$, Cauchy fraction
$\beta\in(0,1]$, radius cap $\Delta_{\max}\in[\Delta_0,\infty]$, gate constants $\kappa_g,\kappa_J$ as in
\eqref{eq:smallness}; event parameters
$n_g,n_{\mathrm{ns}},n_{\mathrm{hold}}\in\mathbb N$, gain factor
$\vartheta\in(0,1)$, \vred{event budget $N_{\max}$ (anchor events)},
refinement budget $n_{\mathrm{ref}}$ per gate.  The two events are the
procedures of \cref{alg:events}, the only lines that call a PDE
solver.}
\label{alg:sacpitr}
\begin{algorithmic}[1]\raggedright
\Require initial control $c_0\in\Cad$, radius $\Delta_0>0$, tolerance $\tol>0$
\Ensure $c_{\mathrm{ret}}$ with certified $\chi(c_{\mathrm{ret}})\le\tol$ (\cref{thm:T5}), or the best certified iterate and an abstention
\State \textbf{offline:} train the parametric surrogate
$(\uth,\{\wth j\})$ on state and tangent residuals (\cref{app:pinn})
\State $\mathcal A\gets\emptyset$ (anchors); $N\gets0$ (\vred{events spent});
mode $\gets$ surrogate; $\mathcal S\gets\emptyset$ (snapshots);
$n_{\mathrm{race}},n_{\mathrm{wd}}\gets0$
\For{$k=0,1,2,\dots$}
\algsep{certificates at the center (C--D)}
\State anchored majorants \eqref{eq:muhS}--\eqref{eq:muhV} at $c_k$
over $\mathcal A$; assemble $\etahJ(c_k),\etahg(c_k)$ (\cref{thm:assembly,thm:T1});
form the current model \eqref{eq:curmodel}\label{ln:cert}
\State $\mathcal S\gets\mathcal S\cup\{(c_k,\ \chi^m_k+\eta^m_{g,k})\}$
\Comment{store every iterate with its bound}
\If{$\chi^m_k+\eta^m_{g,k}\le\tol$} \Return $c_k$: certified
$\chi(c_k)\le\chi^m_k+\eta^m_{g,k}\le\tol$
\Comment{terminal test, \cref{thm:T5}}\label{ln:term}
\EndIf
\algsep{gradient gate at the center and refinement (E)}
\While{$\eta^m_{g,k}>\max\{\kappa_g\min(\chi^m_k,\Delta_k),\
\kappa_g\tol\}$ \textbf{for at most} $n_{\mathrm{ref}}$ rounds}
\Comment{gate \eqref{eq:ggate} fails}\label{ln:ggate}
\State refine the surrogate at $c_k$ (training rounds); re-evaluate line \ref{ln:cert}
\EndWhile
\State $d_k\gets\eta^m_{g,k}/\tau_k$ with the demand $\tau_k$ of
\cref{def:events};\ \ $n_{\mathrm{race}}\gets n_{\mathrm{race}}+1$
\textbf{if} $d_k>1$ \textbf{and} $d_k\ge d_{k-1}$, \textbf{else} $0$
\Comment{\cref{thm:race}}\label{ln:race}
\If{$n_{\mathrm{race}}\ge n_g$ \textbf{and} $N<N_{\max}$ \textbf{and}
mode $=$ surrogate}
\Call{GradientAnchor}{}
\Comment{event E$_g$, \cref{alg:events}: may return certified or enter mode A}\label{ln:Eg}
\EndIf
\algsep{trust-region step on the current model (F)}
\State $s_k\gets$ the better of an approximate minimizer of
$m_k(c_k+s)$ over $\{c_k+s\in\Cad:\norm s\le\Delta_k\}$ (general NLP
solver) and the best point of $m_k$ on the projected Cauchy arc within
the radius;\ \ $\pred_k\gets m_k(c_k)-m_k(c_k+s_k)$
\Comment{$\ge\beta\,[\text{Cauchy decrease}]$, \cref{thm:cauchy}}\label{ln:step}
\algsep{value gate at both endpoints and certified ratio (E, G)}
\While{$\max\{\etahJ(c_k),\etahJ(c_k+s_k)\}>\kappa_J\pred_k$
\textbf{for at most} $n_{\mathrm{ref}}$ rounds}
\Comment{value gate fails}\label{ln:vgate}
\State refine the surrogate at the failing endpoint(s); re-evaluate
$\etahJ$
\EndWhile
\State $\hat\rho_k\gets\bigl[\Jth(c_k)-\Jth(c_k+s_k)-\etahJ(c_k)-\etahJ(c_k+s_k)\bigr]/\pred_k$;\ \
$\rho^{\mathrm{raw}}_k\gets\bigl[\Jth(c_k)-\Jth(c_k+s_k)\bigr]/\pred_k$
\Comment{\eqref{eq:rho}, \cref{def:events}}\label{ln:rho}
\If{$\hat\rho_k\ge\eta_1$}
\Comment{accept: $\Jh(c_{k+1})\le\Jh(c_k)-\eta_1\pred_k$, \cref{thm:descent}}\label{ln:acc}
\State $c_{k+1}\gets c_k+s_k$;\ \ $\Delta_{k+1}\gets\oh{\min\{\gamma_e\Delta_k,\Delta_{\max}\}}$
\textbf{if} $\hat\rho_k\ge\eta_2$, \textbf{else} $\Delta_k$;\ \
mode $\gets$ surrogate; $n_{\mathrm{race}},n_{\mathrm{wd}}\gets0$
\Comment{mode A ends with the first accepted step}\label{ln:accstep}
\Else
\Comment{reject: $c_{k+1}\gets c_k$; anchors persist, no re-solve}
\State $n_{\mathrm{wd}}\gets n_{\mathrm{wd}}+1$ \textbf{if}
$\rho^{\mathrm{raw}}_k\ge\eta_1$ (certificate-width dominated), \textbf{else} $0$
\If{$n_{\mathrm{wd}}\ge n_{\mathrm{ns}}$ \textbf{and} $N<N_{\max}$
\textbf{and} the state-anchor role is enabled at $c_k$}
\Call{StateAnchor}{}
\Comment{event E$_J$, \cref{alg:events}}\label{ln:EJ}
\ElsIf{$0<n_{\mathrm{wd}}\le n_{\mathrm{hold}}$} $\Delta_{k+1}\gets\Delta_k$;
refine the surrogate at $c_k$
\Comment{radius hold (H5)}
\Else\ $\Delta_{k+1}\gets\gamma_s\Delta_k$\label{ln:rejend}
\EndIf
\EndIf
\EndFor
\State \Return the best entry of $\mathcal S$ (an abstention if its
bound exceeds $\tol$)
\Comment{budget exhausted, or (H2)--(H3)}\label{ln:best}
\end{algorithmic}
\end{algorithm}

\begin{algorithm}[H]
\footnotesize
\caption{\vred{\textbf{The two anchor events.}  Entered at the current
center $c_k$ of \cref{alg:sacpitr}; the lines marked \textsc{solve}
are the only PDE-solver calls (one state solve, or a state and $p$
tangent solves, per event).  Solver mesh levels \oh{$\iota=0,1,\dots$}}}
\label{alg:events}
\begin{algorithmic}[1]\raggedright
\Procedure{GradientAnchor}{}
\Comment{E$_g$: the gradient certificate is binding (\cref{def:events})}
\State \textsc{solve} at $c_k$, level \oh{$\iota$}: $(\uh,\{\wh j\})$;
$\mathcal A\gets\mathcal A\cup\{a\}$, $a$ the anchor at $c_k$
(\cref{def:anchor}); $N\gets N+1$\label{ln:gsolve}
\State $(\ga,\etaga(c_k))$ by \eqref{eq:ga};\ \ $\chia\gets\norm{\Pc(c_k-\ga)-c_k}$
\While{$\chia+\etaga(c_k)>\tol$ \textbf{and} $\chit(c_k)\le\tfrac12\tol$
\textbf{and} a level \oh{$\iota+1$} exists}
\Comment{inside tolerance}
\State re-solve on level \oh{$\iota+1$}; \textbf{commit} only if $\etaga(c_k)$
drops by the factor $\vartheta$, \textbf{else break}
\Comment{$\vartheta$-discipline}
\EndWhile
\If{$\chia+\etaga(c_k)\le\tol$} \Return $c_k$ from \cref{alg:sacpitr}:
certified $\chi(c_k)\le\chia+\etaga(c_k)\le\tol$\label{ln:aret}
\ElsIf{$\chit(c_k)>\tfrac12\tol$} mode $\gets$ A with the model
\eqref{eq:modelA}
\Comment{outside tolerance, \cref{sec:modeA}}
\EndIf
\State $n_{\mathrm{race}}\gets0$
\Comment{no switch inside tolerance: the anchored certificates stay in use}\label{ln:Egend}
\EndProcedure
\Statex
\Procedure{StateAnchor}{}
\Comment{E$_J$: the objective certificate is binding (\cref{def:events})}
\State \textsc{solve} at $c_k$: $\uh$; $a\gets$ state-only anchor at
$c_k$ (\cref{def:anchor}); $N\gets N+1$\label{ln:Jsolve}
\State \textbf{commit} $\mathcal A\gets\mathcal A\cup\{a\}$ if it
reduces $\muhS(c_k)$ by the factor $\vartheta$, \textbf{else} disable
the role at $c_k$
\Comment{gain discipline}
\State $\Delta_{k+1}\gets\Delta_k$;\ \ $n_{\mathrm{wd}}\gets0$
\EndProcedure
\end{algorithmic}
\end{algorithm}

\subsection{The race test and its regime guard}
The event E$_g$ of \cref{def:events} fires when the gradient certificate
is losing against its demand.  Outside tolerance the demand is the gate
threshold $\kappa_g\min(\chit,\Delta_k)$, which shrinks on every
rejection; the following result makes ``the gate is losing against the
shrinking radius'' precise and shows that the test cannot fire while
refinement is winning.

\begin{theorem}[Race test]\label{thm:race}
Consider the regime $\mathcal R_k:=\{\Delta_k<\chit(c_k)$, gate
\eqref{eq:ggate} violated after the refinement budget, step rejected$\}$,
and on $\mathcal R_k$ let $d_k=\etahg(c_k)/(\kappa_g\Delta_k)$.  Then:
(i) on $\mathcal R_k$ the gate threshold decays geometrically,
$\kappa_g\Delta_{k+1}=\gamma_s\kappa_g\Delta_k$; (ii) if refinement
productivity satisfies $\etahg(c_{k+1})\ge(1-\delta)\etahg(c_k)$ with
$\delta<1-\gamma_s$, then $d_{k+1}>d_k$; conversely, if $d_{k+1}\le d_k$
then $\etahg(c_{k+1})\le\gamma_s\etahg(c_k)$, i.e.\ refinement reduced
the certificate at least as fast as the demand; (iii) consequently the
test ``flag after $n_g$ consecutive increases of $d_k$ within
$\mathcal R$'' never fires while refinement is winning in the sense of
(ii).
\end{theorem}
\begin{proof}
(i) In $\mathcal R_k$ the step is rejected, so $\Delta_{k+1}=\gamma_s\Delta_k$,
and the binding threshold is $\kappa_g\Delta$ because $\Delta_k<\chit(c_k)$.
(ii) $d_{k+1}/d_k=(\etahg(c_{k+1})/\etahg(c_k))/\gamma_s$; if the ratio
of certificates is $\ge1-\delta>\gamma_s$ this exceeds $1$; the converse
is the contrapositive.  (iii) is immediate.
\end{proof}

\vfo{Outside $\mathcal R_k$ the binding threshold is
$\kappa_g\chit(c_k)$, and along a convergent subsequence
$d_k\to\infty$ even when $\etahg(c_k)\downarrow0$ (take $\etahg=1/k$,
$\chit=1/k^2$); a test without the restriction to $\mathcal R_k$ would
fire when the optimizer succeeds.}

\subsection{The implementation layer}\label{app:impllayer}\label{app:mapping}
The implementation has four triggers and three anchor roles; they are
the two events of \cref{def:events} split by regime:
\begin{center}\footnotesize
\begin{tabular}{@{}p{4.3cm}p{2.5cm}p{2.5cm}p{3.1cm}@{}}
\toprule
implementation & regime & this paper & anchor\\
\midrule
E2 noise streak $\to$ R1 recentering & any & E$_J$ & state anchor\\
E4 terminal shortfall $\to$ R3 terminal certification & $\chit\le\tfrac12\tol$ & E$_g$ inside tolerance & gradient anchor, terminal test\\
E1 lost race $\to$ R2 gradient anchoring (mode A) & $\Delta_k<\chit$, \cref{thm:race} & E$_g$ outside tolerance & gradient anchor, mode A\\
E3 stalled radius collapse $\to$ R2 $+$ radius restart & \vfo{$\Delta_k$ below a floor, $\chit+\etahg>\tol$} & E$_g$ outside tolerance & gradient anchor, mode A\\
\bottomrule
\end{tabular}
\end{center}
\vth{The reference implementation contains six devices the theory does
not model.  None of them can invalidate a certificate
(\cref{prop:impllayer}), because the guarantee attached to a returned
point is the a~posteriori terminal test of \cref{thm:T5}, which is
indifferent to the history that produced the point.}
\begin{enumerate}[label=(H\arabic*),leftmargin=2.6em,itemsep=0pt,topsep=1pt]
\item Terminal-refinement mode.  When $\chit(c_k)\le\tfrac12\tol$
but $\chit(c_k)+\etahg(c_k)>\tol$, the iteration performs refinement
only and computes no step (a step cannot reduce $\etahg$); released as
soon as $\chit$ rises above the threshold.
\item Plateau termination.  Inside (H1), if $\etahg$ improves by
less than a fixed relative amount over a fixed number of refinement
iterations, the run stops and reports a capacity limit.
\item Futility termination.  Outside (H1), the deficit is also
used to stop: if the projected number of iterations needed to
close the gate exceeds a budget for several consecutive iterations, the
run stops.  \cref{thm:race} licenses $d_k$ only as a trigger; its use as
a stopping rule is a heuristic.
\item Symmetric scheduler.  When the gate is met but
$\etahg\ge\varrho\,\chit$ \vfo{for a fixed $\varrho=O(1)$}, a bounded number of additional refinement
rounds is performed before the step.
\item Noise-retry radius hold.  On a certificate-width-dominated
rejection the radius is held rather than shrunk, for at most
$n_{\mathrm{hold}}$ consecutive iterations, and refinement is performed
instead.
\item Scale-relative stopping.  An optional second stopping rule
$\chit+\etahg\le\tol_{\mathrm{rel}}S$ with a certified curvature scale
$S$, disabled by default.
\end{enumerate}

\begin{proposition}[The implementation layer does not affect certificates]
\label{prop:impllayer}
Let $c_{\mathrm{ret}}$ be returned by a run in which any subset of
(H1)--(H6) is active, with reported guarantee
$\chit(c_{\mathrm{ret}})+\etahg(c_{\mathrm{ret}})\le\tol$ (or its
anchored form).  Then $\chi(c_{\mathrm{ret}})\le\tol$ holds unchanged,
and every accepted step still satisfies \cref{thm:descent}.  Moreover
(H4) preserves every hypothesis of \cref{thm:T3} (additional refinement
only tightens certificates); (H5) preserves its conclusion provided the
number of consecutive holds is bounded (the radius is then multiplied by
$\gamma_s$ at least once every $n_{\mathrm{hold}}+1$ rejections, so
Step 2 of the proof applies); (H1)--(H3) and (H6) are stopping rules
that terminate the sequence, so \cref{thm:T3} neither applies nor is
contradicted: a run that invokes them reports a certificate or an
honest abstention, but no asymptotic claim.
\end{proposition}
\begin{proof}
\cref{thm:T5} is an inequality between quantities evaluated at
$c_{\mathrm{ret}}$ and quantifies over no history; (H1)--(H4), (H6)
alter only which iterations refine and when the loop exits; (H5) alters
the radius update, which \cref{thm:descent} does not involve.  The
statements about \cref{thm:T3} are read off its proof in \cref{app:T3}.
\end{proof}
\section{Experimental details}\label{app:exp}

\vth{This appendix fixes the discrete data of the six cases
(\cref{app:expdata}), the surrogate and its training (\cref{app:pinn})
and the certificate evaluation (\cref{app:expcert});} \vsv{it then gives
the reference solvers, costs, protocol and solve events
(\cref{app:expsolvers}), the comparison with ground truth
(\cref{app:groundtruth}), the exact evaluation of the solver-side
certificates (\cref{app:exactsolver}), the observed curvature
(\cref{app:curv}) and the fields (\cref{app:fields}).}

\subsection{Discrete problem data}\label{app:expdata}
Throughout, $\Om=(0,1)$ or $(0,1)^2$, $Q=\Om\times(0,T)$, and $\norm\cdot$
is the $L^2$ norm computed by the midpoint rule on the certification
grid of \cref{app:expcert}.  All problems use $\tol=10^{-4}$,
$\eta_1=0.1$, $\eta_2=0.75$, $\gamma_s=0.5$, $\gamma_e=2$, hence
$\kappa_g=\beta(1-\eta_2)/16=1.5625\cdot10^{-2}$ and
$\kappa_J=(1-\eta_2)/8=3.125\cdot10^{-2}$ with $\beta=1$.

\oh{No radius cap is used ($\Delta_{\max}=\infty$); the largest radius in the logged
runs is $8$ (C1, C2), $4$ (C4, C5) and $2$ (C3).}  \oh{C6 also reaches $8$, so any $\Delta_{\max}\ge8$ reproduces every campaign run; with such a finite cap the pair form of (A3) also holds for C3, whose set $S_0+\bar B_{\Delta_{\max}}$ is then bounded (\cref{prop:linA3}).}
\begin{table}[h]
{\footnotesize
\caption{\vfi{\textbf{The six instantiations and their discrete data.}}  \vred{$p$ control
coefficients, Tikhonov weight $\alpha$, initial radius $\Delta_0$,
certification-grid parameter $n_{\mathrm{cert}}$.  Only C3's basis is
$L^2$-orthonormal; elsewhere certified radii are coefficient
statements up to a fixed Gram factor.}}
\label{tab:casedata}
\begin{center}
\begin{tabular}{llrlllrr}
\toprule
 & PDE & $p$ & basis & $\alpha$ & constraints & $\Delta_0$ & $n_{\mathrm{cert}}$\\
\midrule
C1 & Poisson, $(0,1)^2$      & 1  & single mode      & $0$       & box                    & $1.0$ & $64$\\
C2 & heat, $Q$               & 2  & $\sin k\pi x$    & $0$       & box                    & $1.0$ & $64$\\
C3 & semilinear, $(0,1)$     & 4  & $\sqrt2\sin k\pi x$ & $10^{-2}$ & none                & $0.5$ & $256$\\
C4 & wave, $Q$               & 12 & cubic B-spline in $t$ & $10^{-3}$ & box, energy budget & $1.0$ & $48$\\
C5 & Burgers, $(0,1)$        & 16 & cubic B-spline in $x$ & $10^{-3}$ & box, mean-zero, power & $1.0$ & $192$\\
C6 & Poisson, $(0,1)$        & 10 & cubic B-spline in $x$ & $10^{-4}$ & box, power, state & $1.0$ & $128$\\
\bottomrule
\end{tabular}
\end{center}}
\end{table}

\paragraph{C1 (linear elliptic, scalar control).}
\oh{$-\Delta u=c\varphi$} on $(0,1)^2$, $\varphi=\sin\pi x\sin\pi y$, $u=0$ on
$\partial\Om$; \oh{$J(c)=\tfrac12\norm{u-u_d}^2$} with \oh{$u_d$}
the exact state at \oh{$c^\star=7.5$}; \oh{$c\in[1,10]$}, \oh{$c_0=1$}, $\alpha=0$.  The
analytic solution \oh{$u=c\varphi/(2\pi^2)$} is used for validation only.

\paragraph{C2 (parabolic, two-parameter inverse).}
\oh{$\partial_tu-D\partial_{xx}u=c_1\sin\pi x+c_2\sin2\pi x$} on $Q=(0,1)^2$,
$D=0.1$, homogeneous data; \oh{$J(c)=\tfrac12\norm{u-u_d}^2_{L^2(Q)}$}
with the target generated at \oh{$c^\star=(5,2)$}; \oh{$c\in[-1,7]\times[-1,4]$},
\oh{$c_0=(1,1)$}, $\alpha=0$.  The Fourier solution of \cref{thm:C2cert} is
used for validation only.  \oh{C1 and C2 were run with the objective
$\norm{u-u_d}^2$, twice the $J$ stated here; the objective values, gradients
and certificates reported for C1 and C2 refer to this scaling (the bounds of
\cref{thm:assembly} scale with the factor).}

\paragraph{C3 (semilinear).}
$-u''+u^3=z$, $u(0)=u(1)=0$, $z=\sum_{k=1}^4c_k\sqrt2\sin k\pi x$;
$J(c)=\tfrac12\norm{u-u_d}^2+\tfrac\alpha2|c|^2$, $u_d=0.2\sin\pi x$,
$\alpha=10^{-2}$, $c_0=0$, no constraints; offline controls from $[-2,2]^4$.

\paragraph{C4 (wave, energy budget).}
$u_{tt}-a^2u_{xx}=\oh{z(x,t)=g(t)}\sin\pi x$ on $(0,1)\times(0,1)$, $a=1$, $T=1$,
homogeneous data, $\oh{g(t)}=\sum_{k=1}^{12}c_kB_k(t)$ in a cubic B-spline
basis; $J(c)=\tfrac12\norm{u(\cdot,T)-u_d}^2+\tfrac12\norm{u_t(\cdot,T)}^2
+\tfrac\alpha2|c|^2$, $u_d=0.15\sin\pi x$, $|c|^2\le E_{\max}=9$,
$c_k\in[-4,4]$, $\alpha=10^{-3}$, $c_0=0$; offline controls from
$[-2,2]^{12}$.  This is the classical ``steer to a target and bring to
rest'' problem; its closed form is \cref{rem:C4closed}.

\paragraph{C5 (steady Burgers, active power budget).}
$-\nu u''+uu'=z$, $u(0)=u(1)=0$, $\nu=0.2$, $z=\sum_{k=1}^{16}c_kB_k$;
$J(c)=\tfrac12\norm{u-u_d}^2+\tfrac\alpha2|c|^2$, $u_d=0.30\sin\pi x$,
$\alpha=10^{-3}$, subject to $\int_0^1z=0$, $|c|^2\le P_{\max}=3$
(active at the optimum) and $c_k\in[-6,6]$; $c_0=0$, offline controls
from $[-3,3]^{16}$.  \oh{The certificate is valid whenever the computable flag of
\cref{thm:C5fp,thm:C5tan} holds; the run reports $\kappa_{\mathrm{lin}}$.  On the
feasible set $\norm{z(c)}\le\oh{0.47}<z_{\mathrm{crit}}=2\nu^2/\CF^2=0.79$
(\cref{lem:C5apriori}), so $u(c)$ exists, is unique and uniformly coercive, with
$\kappa_{\mathrm{lin}}\ge0.08$ on all of $\Cad$.}  \oh{The runs did not evaluate (V2$'$) of \cref{thm:C5fp}; evaluated after the run at every logged C5 center of both arms (with $U$ within $10^{-3}$ of the exact $\norm{u(c)}_\infty$, since $d_-<5\cdot10^{-4}$ there), $U+U_a(z(c))\le0.47$ against $d_+\ge0.96$.}

\paragraph{C6 (pointwise state constraint with certified margin).}
$-u''=z$, $u(0)=u(1)=0$, $z=\sum_{k=1}^{10}c_kB_k$;
$J(c)=\tfrac12\norm{u-u_d}^2+\tfrac\alpha2|c|^2$, $u_d=0.15\sin\pi x$,
$\alpha=10^{-4}$, subject to $u(x)\le u_{\max}=0.06$ for
$x\in\Osc=[0.4,0.6]$, $|c|^2\le64$ and $c_k\in[-8,8]$; $c_0=0$, offline
controls from $[-4,4]^{10}$.  The state constraint is handed to the inner
solver in the tightened form $\uth(x_j)+\varepsilon_\infty\le u_{\max}$
at the certification nodes $x_j\in\Osc$ (\cref{thm:C6feas}).
\vsx{The runs use the constant $1/\sqrt2$ in place of the sharp
$\tfrac12$ of \cref{lem:embed}, so their margin
$\varepsilon_\infty=\CF\norm{r_\theta}/\sqrt2$ ($1.36\cdot10^{-4}$ at the
SA-CPITR return) is $\sqrt2$ times that of \cref{thm:C6feas}, and
the feasibility guarantee holds a fortiori.}
\vth{\cref{thm:C6feas} asks for the tightened inequality on all of
$\Osc$, the campaign checks it at the $n_{\mathrm{cert}}$ nodes.  The
exact solution map of C6 is piecewise polynomial, so the supremum over
$\Osc$ is computable by root finding: at the SA-CPITR control the true
state's maximum is $0.0598538$ (at $x=0.508$; slack $1.46\cdot10^{-4}$
to $u_{\max}$), $4\cdot10^{-9}$ above the $41$-node maximum, and all
three arms are feasible on the continuum.}

\subsection{The parametric surrogate}\label{app:pinn}
\paragraph{Architecture.}
A single fully connected $\tanh$ MLP with $4$ hidden layers and width
$64$ (C1--C3) or $128$ (C4--C6) takes the coordinate and the
control as input and returns the state; sensitivities are obtained by
differentiating with respect to $c$.  Weights use PyTorch's default
initialization with seed $0$.  Essential conditions are imposed exactly
by a smooth mask ($\mathcal N_\theta$ the raw MLP):
\begin{alignat*}{2}
&\text{C1:}&\quad&\uth(x,y;A)=x(1-x)y(1-y)\,\mathcal N_\theta(x,y,A/10),\\
&\text{C2:}&\quad&\uth(x,t;A)=x(1-x)t\,\mathcal N_\theta(x,t,A/6),\\
&\text{C3, C6:}&\quad&\uth(x;c)=x(1-x)\,\mathcal N_\theta(x,c/\lambda),\quad\lambda=2\ (\text{C3}),\ 4\ (\text{C6}),\\
&\text{C4:}&\quad&\uth(x,t;c)=x(1-x)t^2\,\mathcal N_\theta(x,t,c),\qquad
\text{C5:}\quad\uth(x;c)=x(1-x)\,\mathcal N_\theta(x,c).
\end{alignat*}
The mask $t^2$ in C4 enforces $u=u_t=0$ at $t=0$; the control rescalings
keep the inputs $O(1)$.

\paragraph{Training loss.}
With $r(\cdot;c)$ the strong state residual and $r_{V,k}=\partial_{c_k}r$
the tangent residuals (both by automatic differentiation of the masked
network; the identity $\partial_{c_k}r=$ tangent residual is exact),
training minimizes the certificate-weighted residual loss
\begin{equation}\label{eq:loss}
\mathcal L_\theta=p\,\frac{\overline{r^2}}{(\overline{r^2})^{1/2}_{\mathrm{det}}}
+\sum_{k=1}^p\frac{\overline{r_{V,k}^2}}{(\overline{r_{V,k}^2})^{1/2}_{\mathrm{det}}},
\end{equation}
where $\overline{\,\cdot\,}$ is the empirical mean over the collocation
batch and ``det'' marks a detached normalizer.  The certificate $\etag$
is linear in the residual norms, and the gradient of
$n^2/n_{\mathrm{det}}$ equals that of $2n$, so \eqref{eq:loss} descends
a weighted sum of norms rather than of squared norms (a flat sum of
squares underweights small-but-binding terms near the certificate
floor); the state norm feeds all $p$ tangent majorants through the
coupling terms of \eqref{eq:etag}, hence the weight $p$.

\paragraph{Collocation, offline and refinement stages.}
Collocation points ($n_{\mathrm{col}}=1024$ per epoch) are redrawn
uniformly at every epoch; in the offline stage the control is redrawn
with the same batch size from the case's sampling distribution (the
design box for C1, C2; the cube of radius $c_{\mathrm{rad}}$ otherwise).
Offline: Adam, learning rate $10^{-3}$, $6000$ epochs (C4: $3000$), no
validation split and no early stopping.  Refinement (called when a gate
fails) is per instance: the control is clamped at the requested $c$ and
\eqref{eq:loss} is minimized over collocation points only, in two
phases: (a) annealed Adam with persistent state, learning rate
$\max(3\cdot10^{-4}\cdot0.97^{\text{rounds}},10^{-5})$, $800$ epochs per
round (C4: $300$); (b) an L-BFGS polish (strong Wolfe, history $40$,
$120$ iterations; C4: $60$) on a fixed collocation batch, kept only if it
decreases the certified $\etag$ at the clamped control.  The polish is
therefore monotone in the certified metric; the round is not (the
stochastic phase can end above its start), which is why the plateau and
futility diagnostics are per polish.

\begin{table}[h]
{\footnotesize
\caption{Surrogate and training configuration.  All cases: $\tanh$ MLP,
$4$ hidden layers, Adam, $n_{\mathrm{col}}=1024$, offline learning rate
$10^{-3}$, refinement learning rate $3\cdot10^{-4}$ annealed by $0.97$
per round with floor $10^{-5}$, seed $0$.}
\label{tab:pinncfg}
\begin{center}
\begin{tabular}{lrrrrrrr}
\toprule
 & width & params & offline epochs & refine epochs & L-BFGS steps & refine rounds & $c_{\mathrm{rad}}$\\
\midrule
C1 & 64  & 12\,801 & 6000 & 800 & 120 & 10 & box\\
C2 & 64  & 12\,865 & 6000 & 800 & 120 & 10 & box\\
C3 & 64  & 12\,929 & 6000 & 800 & 120 & 10 & 2\\
C4 & 128 & 51\,585 & 3000 & 300 & 60  & 5  & 2\\
C5 & 128 & 51\,969 & 6000 & 800 & 120 & 10 & 3\\
C6 & 128 & 51\,201 & 6000 & 800 & 120 & 10 & 4\\
\bottomrule
\end{tabular}
\end{center}}
\end{table}

\subsection{Certificate evaluation and the inner subproblem}\label{app:expcert}
\vth{The network certificates are evaluated on a fixed midpoint tensor
grid of parameter $n_{\mathrm{cert}}$ (nodes
$(i-\tfrac12)/n_{\mathrm{cert}}$): residuals and tangent residuals by
automatic differentiation at those nodes, the case formulas of
\cref{app:cases} applied to the resulting norms, and the surrogate
objective and gradient from the same midpoint sums.  The anchored branch
integrates the solver reconstruction by composite Gauss--Legendre
quadrature of the same parameter (\cref{app:exactsolver}).  \vfo{No
bound on the quadrature remainder is added to any of these integrals}
(\cref{sec:expsetup}).  \oh{The certificates at the returned points are re-verified
exactly in \cref{app:exactsolver}.}}  The subproblem
is solved by SciPy's \texttt{trust-constr} (IPOPT when available) with
at most $200$ iterations, followed by a $33$-point projected Cauchy-arc
safeguard, so the step is never worse than the best sampled arc point;
\vth{the finite sampling of the arc is covered by the observable Cauchy
condition, since $\khat^{\mathrm C}_k=0$ at every stepping iterate of
all $240$ runs (\cref{app:curv})}.

\subsection{Reference solvers, costs, protocol and solve events}
\label{app:expsolvers}\label{app:expprotocol}\label{app:anchors}
\begin{figure}[h]
\centering
\includegraphics[width=\textwidth]{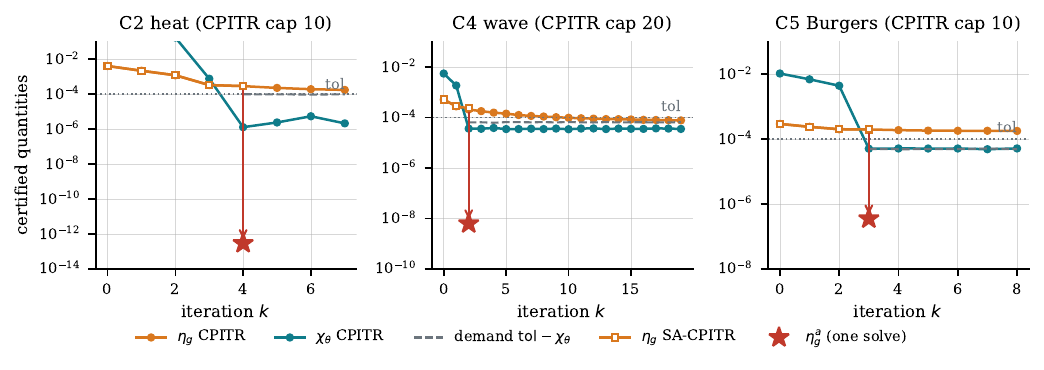}
\caption{\vred{\textbf{One solve versus the refinement plateau} on the
three decisive cases.  $\etag$ (orange) along \vsv{CPITR}
(circles; C4: the cap-$20$ re-run) and SA-CPITR (squares), $\chit$
(teal), the demand $\tol-\chit$ (dashed), and the anchored $\etaga$
(red star).}}
\label{fig:eta}
\end{figure}

\begin{vsvpart}
Anchors come from classical discretizations that return conforming
reconstructions, so the same majorant certifies them: the exact
single-mode solution (C1), the modal solution of \cref{thm:C2cert}
(C2), a sine-series Galerkin solution with Newton's method (C3), the
modal Duhamel solution of \cref{rem:C4closed} (C4), a quintic B-spline
Galerkin space (C5) and exact piecewise-polynomial integration of the
B-spline load (C6).  The reference optima $c^\star$ are computed on the
same discretizations by SLSQP at tolerance $10^{-14}$, with the
objective and constants of the run, from the case's own $c_0$;
multi-start checks on the nonconvex cases found no better basin.  When run
to its own tolerance with the SciPy version of the campaign, this
optimizer spends $16/30/55/91/4641/242$ PDE solves on C1--C6 (one state
and $p$ tangent solves per objective--gradient evaluation), whereas the
campaign's anchors cost $0/3/0/13/17/1$.  Below, SLSQP and SA-CPITR are
compared under the same certified stopping test.  A complete run, offline training
included (GPU surrogate, CPU solver), took $3/13/7/6/38/56$ minutes for
SA-CPITR, $3/30/8/33/108/69$ for CPITR and $0.30$\,h in total for the
frozen surrogate; one reference optimization, run to the tolerance
$10^{-14}$, took $0.1$--$79$\,s, and one PDE solve of the reference solvers
takes $0.01$--$18$\,ms.

The main campaign (budget $5$, cap $10$), the paired CPITR arm (budget
$0$, same seed and training budgets) and a C4 CPITR arm at cap $20$ ran
in one session on one machine.  The runs are deterministic: where
SA-CPITR spent no solve, its log equals CPITR's row for row.  The code
and the commands that regenerate every table and figure are available at
\codeurl.  Each of the three gradient anchors replaced
the plateaued surrogate certificate $\etag\approx2$--$3\cdot10^{-4}$ by an
anchored $\etaga$ of $2.9\cdot10^{-13}$ (C2), $6.3\cdot10^{-9}$ (C4) and
$3.5\cdot10^{-7}$ (C5) (\cref{fig:eta}); the state anchor of C6 cut
$\etaJ$ from $3.9\cdot10^{-6}$ to $1.5\cdot10^{-7}$.
\end{vsvpart}

\paragraph{Classical optimization with the same stopping test.}\label{app:matched}
The reference optimizer (SLSQP) is also run with the stopping test of SA-CPITR,
on the reference discretization of each case and from the campaign's $c_0$,
with objective and gradient passed separately.  It stops at the first feasible
iterate (constraint violation at most $10^{-10}$) that passes the anchored
terminal test $\chia+\etaga\le\tol$ of \cref{thm:T5}, which uses the solver
outputs that the iterate already computed.  Solves are counted in the tangent
convention of the paper ($1+p$ per gradient) and, for an adjoint that would
have to be derived and implemented first, as two per gradient plus the $p$
tangent solves where the certificate is evaluated.  \Cref{tab:matched} lists
the counts.  Every SLSQP run reaches the certified test, after $4$ to $18$
iterations from $c_0$.  On C5
SLSQP is an infeasible-path method, and its first iterate with a bound below
$\tol$ (iteration $12$) violates the constraints, so the first certified
feasible iterate is iteration $18$.  On C6 the two columns certify different
statements, since the single solve of SA-CPITR is a state anchor and its
certificate is relative to the certified inner set (\cref{app:C6}), whereas the
classical count is for criticality on the true feasible set.

\begin{table}[h]\centering\small
\caption{\textbf{PDE solves until the certified stop} $\chia+\etaga\le\tol$
(platform: Python 3.13, SciPy 1.18, two CPU cores).  Unmatched: SLSQP run to
its own tolerance $10^{-14}$ on the same platform.}
\label{tab:matched}
\begin{tabular}{@{}lrrrrrr@{}}
\toprule
 & C1 & C2 & C3 & C4 & C5 & C6\\
\midrule
$p$ & $1$ & $2$ & $4$ & $12$ & $16$ & $10$\\
SLSQP, tangent convention & $14$ & $24$ & $25$ & $78$ & $323$ & $143$\\
SLSQP, adjoint convention & $14$ & $18$ & $14$ & $24$ & $54$ & $36$\\
SLSQP unmatched, tangent / adjoint & $14/14$ & $27/20$ & $50/24$ & $78/24$ & $656/117$ & $220/50$\\
SA-CPITR (campaign) & $0$ & $3$ & $0$ & $13$ & $17$ & $1$\\
\bottomrule
\end{tabular}
\end{table}

\paragraph{When the offline training pays off.}
With $t_s$ the cost of one PDE solve, $T_{\mathrm{off}}$ the offline training,
$T_{\mathrm{on}}$ the online cost of one SA-CPITR run without its solves,
$N_a$ its solves and $N_{\mathrm{cl}}$ the solves of the classical optimizer
of \cref{tab:matched}, $Q$ optimizations on the same parametrized PDE (other
targets, weights, tolerances or constraints) cost
$T_{\mathrm{off}}+Q(T_{\mathrm{on}}+N_at_s)$ with SA-CPITR and $QN_{\mathrm{cl}}t_s$
classically.  The surrogate is cheaper for
$Q>T_{\mathrm{off}}/\bigl((N_{\mathrm{cl}}-N_a)t_s-T_{\mathrm{on}}\bigr)$
whenever the denominator is positive, and already for a single optimization once
$t_s\ge(T_{\mathrm{off}}+T_{\mathrm{on}})/(N_{\mathrm{cl}}-N_a)$.  With
$T_{\mathrm{off}}$ and $T_{\mathrm{on}}$ from the logged campaign runs (GPU),
this threshold is $13$, $37$, $17$, $6$, $7$ and $24$\,s on C1--C6 in the
tangent convention and $13$, $52$, $30$, $35$, $62$ and $96$\,s in the adjoint
convention.  The reference solvers of our cases take $0.01$--$18$\,ms per solve,
so a single classical optimization is faster in wall clock here (at most $6.4$\,s
to the certified stop), and the comparison in solves is the relevant one for
expensive solvers, for repeated optimizations on one trained surrogate, and for
solvers without an adjoint.

\subsection{Ground truth}\label{app:audit}\label{app:validation}\label{app:groundtruth}
\paragraph{Along the runs.}
\vfi{The exact objective $\Jh$ and criticality $\chi$ of the reference
discretization are evaluated at every logged control of both seed-$0$
arms and compared with what the loop saw (\cref{fig:audit},
\cref{tab:audit}).  Every conclusion the theory draws from the
certificates held: objective validity at all $71$ centers, the
criticality transfer of \cref{thm:T5} at all $53$ centers of C1--C5
(C6's $\chit$ refers to the inner set), true descent of at least
$\eta_1\pred_k$ at all $36$ accepted steps, and $\chi\le\tol$ at the
returned points of all ten C1--C5 arms, including the three returned
uncertified.  Of the $36$ accepted steps, $12$ were computed at a
center where the refinement budget of the gradient gate had run out with the
gate failing, and all $12$ decreased the true objective by at least
$\eta_1\pred_k$ (smallest true ratio $0.993$).  The gradient gate never passed on the certificate while
failing on the exact transfer error; at $31$ of its $35$ failures the
truth would have passed.  C5 is audited on the run's feasible set
(\cref{app:exactsolver}).}
\begin{vthpart}

\begin{table}[t]\centering\footnotesize
\caption{\vtw{\textbf{The theory against ground truth, per arm.}  $n$
logged centers; (A) and (B): worst ratio of true error to certificate
for the objective and for the criticality transfer; steps: accepted
steps, all with true descent; $\rho$: range of the true ratio; gate:
gradient-gate failures / those at which the transfer error met the
demand; last three columns: exact $\chi$ at the returned point, the
reported terminal bound, and its effectivity.  SF = solver-free arm.
C1, C3: both arms identical.  C6: criticality not comparable; its
claim is feasibility and descent (the gap of \cref{tab:validation} is verified offline).}}
\label{tab:audit}
\vtw{\begin{tabular}{@{}llrrrrlrlll@{}}
\toprule
 & arm & $n$ & (A) & (B) & steps & $\rho$ & gate & $\chi(c_{\mathrm{ret}})$ & bound & eff.\\
\midrule
C1 & both & $4$ & $0.72$ & $0.30$ & $3$ & $[0.997,1.003]$ & $0/0$ & $4.00\cdot10^{-5}$ & $4.16\cdot10^{-5}$ & $1.04$\\
C2 & SA   & $5$ & $0.04$ & $0.02$ & $4$ & $[0.998,1.004]$ & $2/2$ & $1.39\cdot10^{-6}$ & $1.39\cdot10^{-6}$ & $1.00$\\
C2 & SF   & $8$ & $0.04$ & $0.02$ & $4$ & $[0.998,1.004]$ & $5/4$ & $1.39\cdot10^{-6}$ & $1.77\cdot10^{-4}$ & $127$\\
C3 & both & $3$ & $0.02$ & $0.03$ & $2$ & $[1.000,1.001]$ & $1/1$ & $2.63\cdot10^{-5}$ & $3.44\cdot10^{-5}$ & $1.31$\\
C4 & SA   & $3$ & $0.05$ & $0.01$ & $2$ & $[0.993,1.000]$ & $3/3$ & $3.62\cdot10^{-5}$ & $3.62\cdot10^{-5}$ & $1.00$\\
C4 & SF   & $10$ & $0.05$ & $0.01$ & $2$ & $[0.993,1.000]$ & $10/8$ & $3.62\cdot10^{-5}$ & $1.38\cdot10^{-4}$ & $3.82$\\
C5 & SA   & $4$ & $0.03$ & $0.01$ & $3$ & $[1.003,1.018]$ & $4/3$ & $5.00\cdot10^{-5}$ & $5.04\cdot10^{-5}$ & $1.01$\\
C5 & SF   & $9$ & $0.03$ & $0.01$ & $3$ & $[1.003,1.018]$ & $9/9$ & $5.00\cdot10^{-5}$ & $2.27\cdot10^{-4}$ & $4.54$\\
C6 & SA   & $9$ & $0.93$ & --- & $4$ & $[0.993,1.000]$ & --- & --- & --- & ---\\
C6 & SF   & $9$ & $0.05$ & --- & $4$ & $[0.993,1.000]$ & --- & --- & --- & ---\\
\bottomrule
\end{tabular}}
\end{table}

\begin{table}[t]\centering\small
\caption{\vtw{\textbf{What each certificate rests on.}  Evaluation of
the quantities behind the SA-CPITR entries of \cref{tab:mainresults}
and along the runs, the theorems they rest on, and the check applied.}}
\label{tab:provenance}
\vtw{\begin{tabular}{@{}p{2.75cm}llp{1.75cm}p{4.75cm}@{}}
\toprule
entry & theorem & branch & evaluation & checked by\\
\midrule
certificates along the runs & Thms.~\ref*{thm:assembly}, \ref*{thm:T1} & network & midpoint grid & valid at all $71$ objective and $53$ criticality centers (\cref{fig:audit}a,b, \cref{tab:audit})\\
C1, C3 terminal criticality & Thms.~\ref*{thm:assembly}, \ref*{thm:T5} & network & midpoint grid & exact $\chi$ at the returned point ($4.00$, $2.63\cdot10^{-5}$); post-hoc anchor, exact quadrature ($4.00$, $2.63\cdot10^{-5}$); \vth{C3: continuum-valid network certificate $3.46\cdot10^{-5}$}\\
C2, C4, C5 terminal criticality & Thms.~\ref*{thm:T1}, \ref*{thm:T5} & solver & Gauss grid & exact quadrature reproduces the bounds to five digits; exact $\chi$ at the returned point\\
C6 feasibility, optimality gap & Thm.~\ref*{thm:C6feas} & solver & exact & exact solution map, root finding; dual bound\\
descent at accepted steps & Thm.~\ref*{thm:descent} & network & midpoint grid & true decrease $\ge\eta_1\pred_k$ at all $36$ steps, also at the $12$ steps after a stalled gradient gate\\
gate decisions along the runs & Thm.~\ref*{thm:T5} & network & midpoint grid & no false gate pass in $53$ centers; gates failed on $35$, at $31$ of them the truth would have passed\\
convergence & Thm.~\ref*{thm:T3} & --- & --- & not exercised (at most $10$ iterations), observed curvature bounded in all runs (\cref{app:curv})\\
\bottomrule
\end{tabular}}
\end{table}
\end{vthpart}

\begin{table}[tb]
{\footnotesize
\caption{\vth{\textbf{Ground-truth validation of the campaign.}
``cert.''/``true'': certified and independently computed state errors,
effectivity their ratio.  Last column: the optimality gap of
\cref{thm:gap} on the convex cases;  (\cref{app:C6}) verified offline with the exact solution map, not a certificate of the method; ---: not claimed (C3, C5:
\cref{rem:gaplocal}) or attempted and declined (C4).}}
\label{tab:validation}
\begin{center}
\begin{tabular}{llllll}
\toprule
 & $J_{\mathrm{true}}$ & cert.\ error & true error & effectivity & certified gap\\
\midrule
C1 & $6.242\cdot10^{-7}$ & $2.832\cdot10^{-5}$ & $2.434\cdot10^{-6}$ & $11.6$ & $6.74\cdot10^{-7}$ (global)\\
C2 & $1.815\cdot10^{-11}$ & $4.448\cdot10^{-4}$ & $1.193\cdot10^{-5}$ & $37.3$ & $1.61\cdot10^{-9}$ (global)\\
C3 & $4.938\cdot10^{-3}$ & $2.608\cdot10^{-5}$ & $2.314\cdot10^{-7}$ & $112.7$ & \vth{---}\\
C4 & $1.525\cdot10^{-3}$ & $3.757\cdot10^{-4}$ & $2.261\cdot10^{-5}$ & $16.6$ & ---\\
C5 & $9.663\cdot10^{-3}$ & $1.500\cdot10^{-4}$ & $3.527\cdot10^{-6}$ & $42.5$ & ---\\
C6 & $1.950\cdot10^{-3}$ & $6.139\cdot10^{-5}$ & $4.940\cdot10^{-6}$ & $12.4$ & \vred{$5.73\cdot10^{-6}$ \oh{(offline, exact map)}}\\
\bottomrule
\end{tabular}
\end{center}}
\end{table}

\paragraph{At the returned controls.}
\vsv{\cref{tab:validation} compares the certified and the true state
errors.  The returned controls lie $3.12\cdot10^{-2}$ (C1),
$2.88\cdot10^{-5}$ (C2), $2.44\cdot10^{-3}$ (C3), $3.06\cdot10^{-2}$
(C4), $1.39\cdot10^{-2}$ (C5) and $1.40\cdot10^{-2}$ (C6) from the
reference optima.}  Constraint activity is as designed: C5 terminates with
$|c|^2=3.000=P_{\max}$ and coercivity margin
$\kappa_{\mathrm{lin}}=0.154>0$, so its conditional certificate is
valid; C4 uses $2.22$ of its energy budget $9$.

\begin{figure}[p]
\centering
\includegraphics[width=0.92\textwidth]{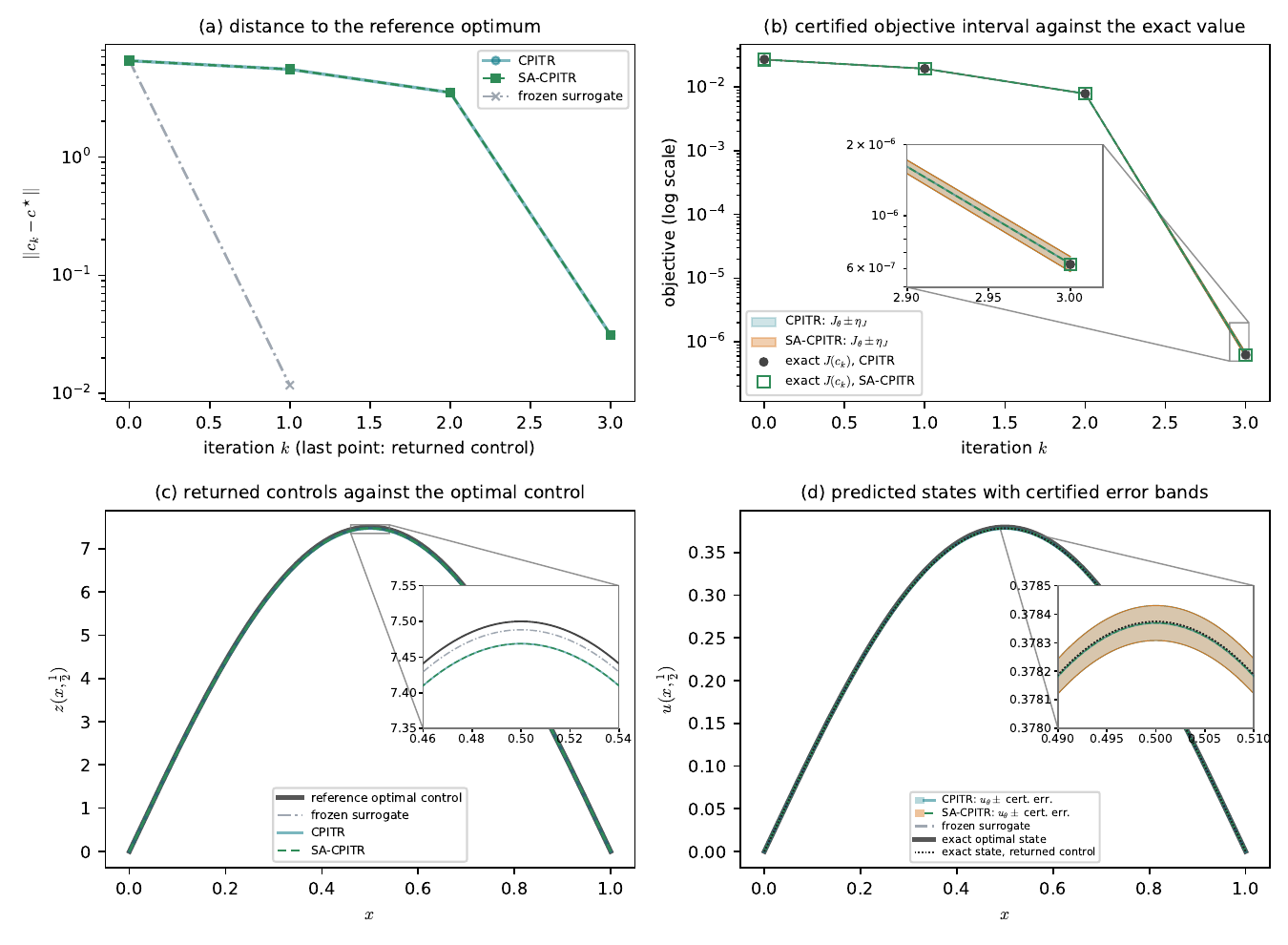}
\caption{\vsx{\textbf{C1, linear elliptic, against the exact optimum.}  Panels as in \cref{app:groundtruth}.}}
\label{fig:gt1}
\end{figure}

\begin{figure}[p]
\centering
\includegraphics[width=0.92\textwidth]{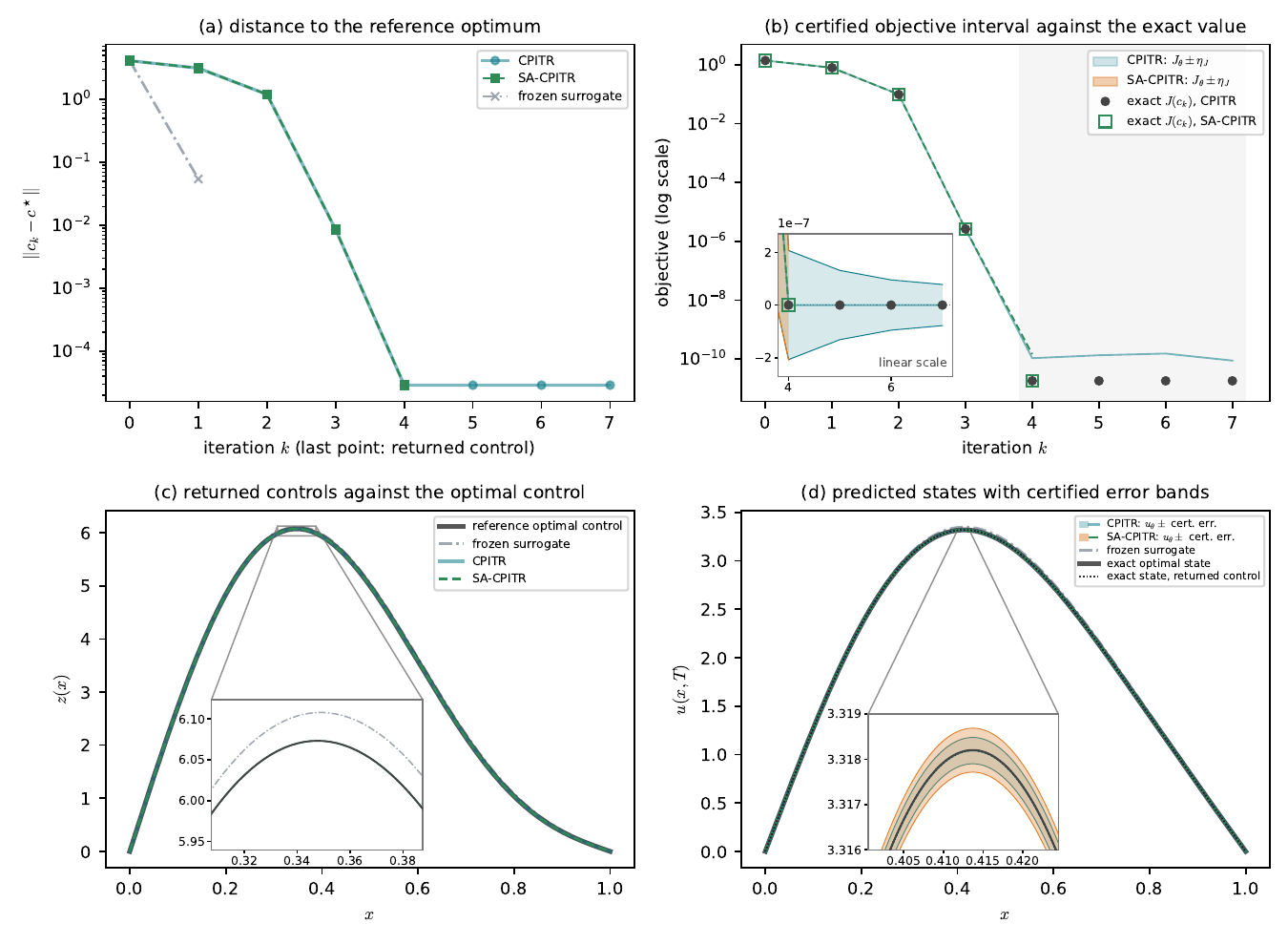}
\caption{\vsx{\textbf{C2, parabolic, against the exact optimum.}  Panels as in \cref{app:groundtruth}.}}
\label{fig:gt2}
\end{figure}

\begin{figure}[p]
\centering
\includegraphics[width=0.92\textwidth]{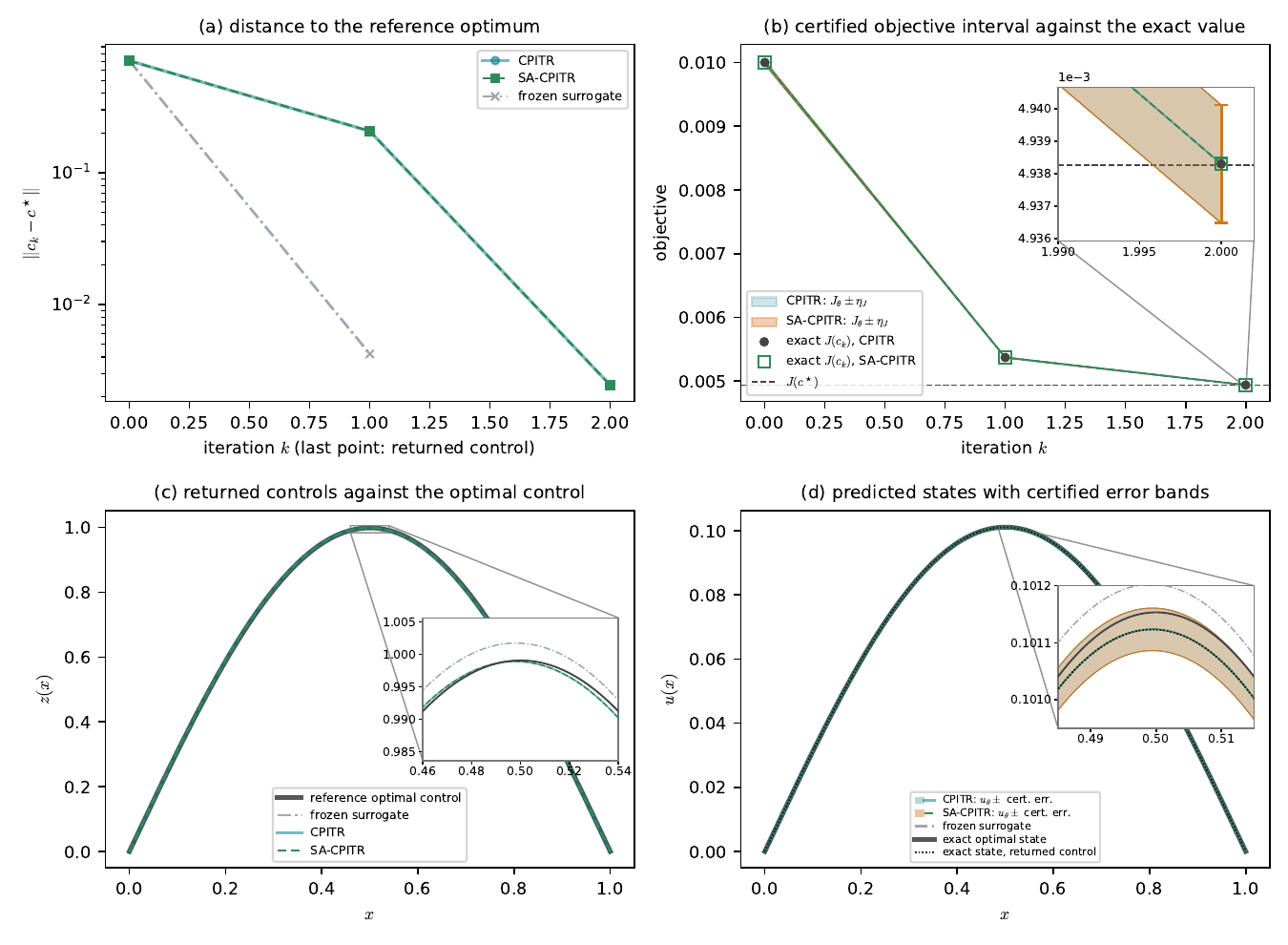}
\caption{\vsx{\textbf{C3, semilinear, against the exact optimum.}  Panels as in \cref{app:groundtruth}.}}
\label{fig:gt3}
\end{figure}

\begin{figure}[p]
\centering
\includegraphics[width=0.92\textwidth]{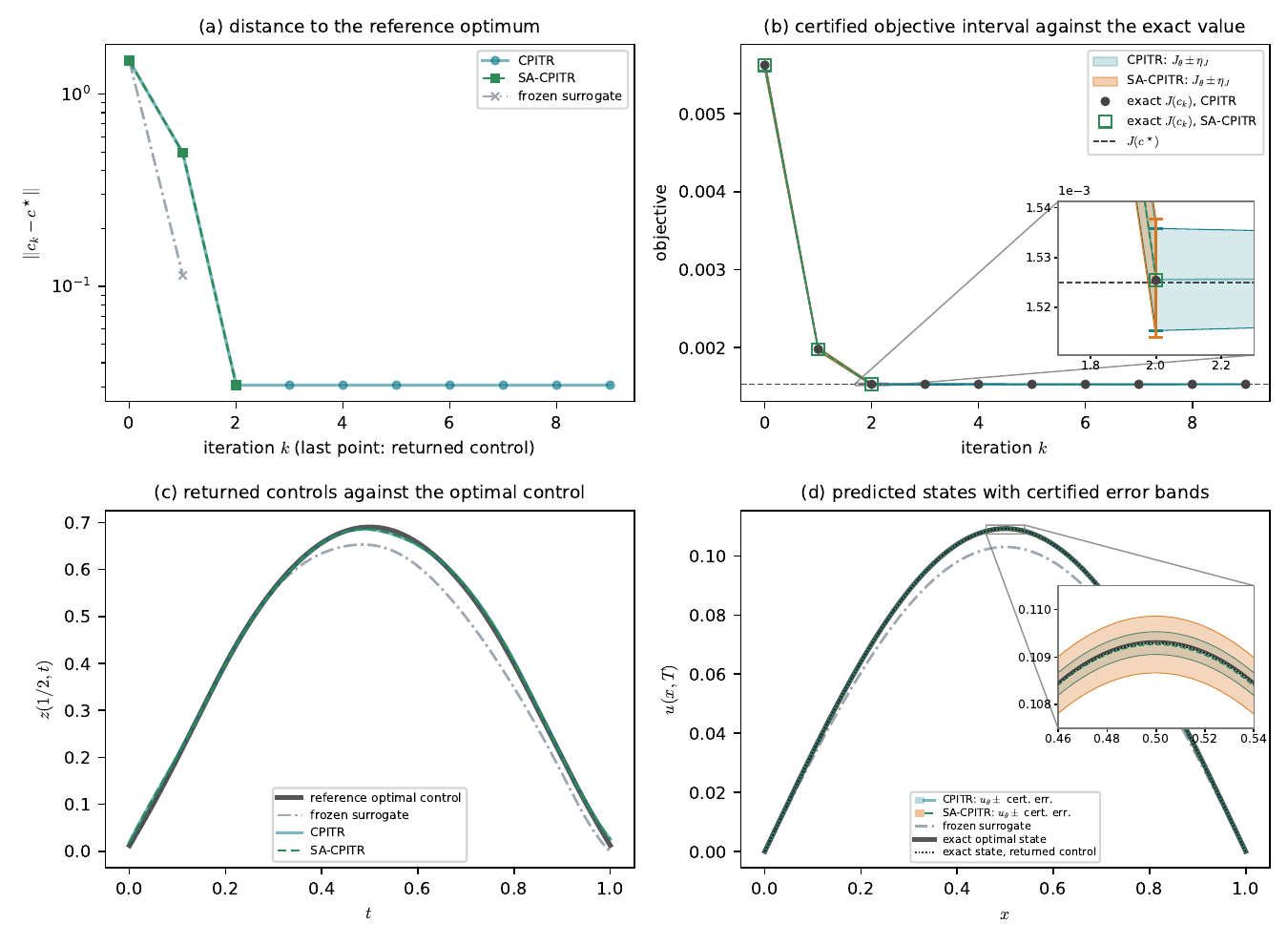}
\caption{\vsx{\textbf{C4, wave, against the exact optimum.}  Panels as in \cref{app:groundtruth}.}}
\label{fig:gt4}
\end{figure}

\begin{figure}[p]
\centering
\includegraphics[width=0.92\textwidth]{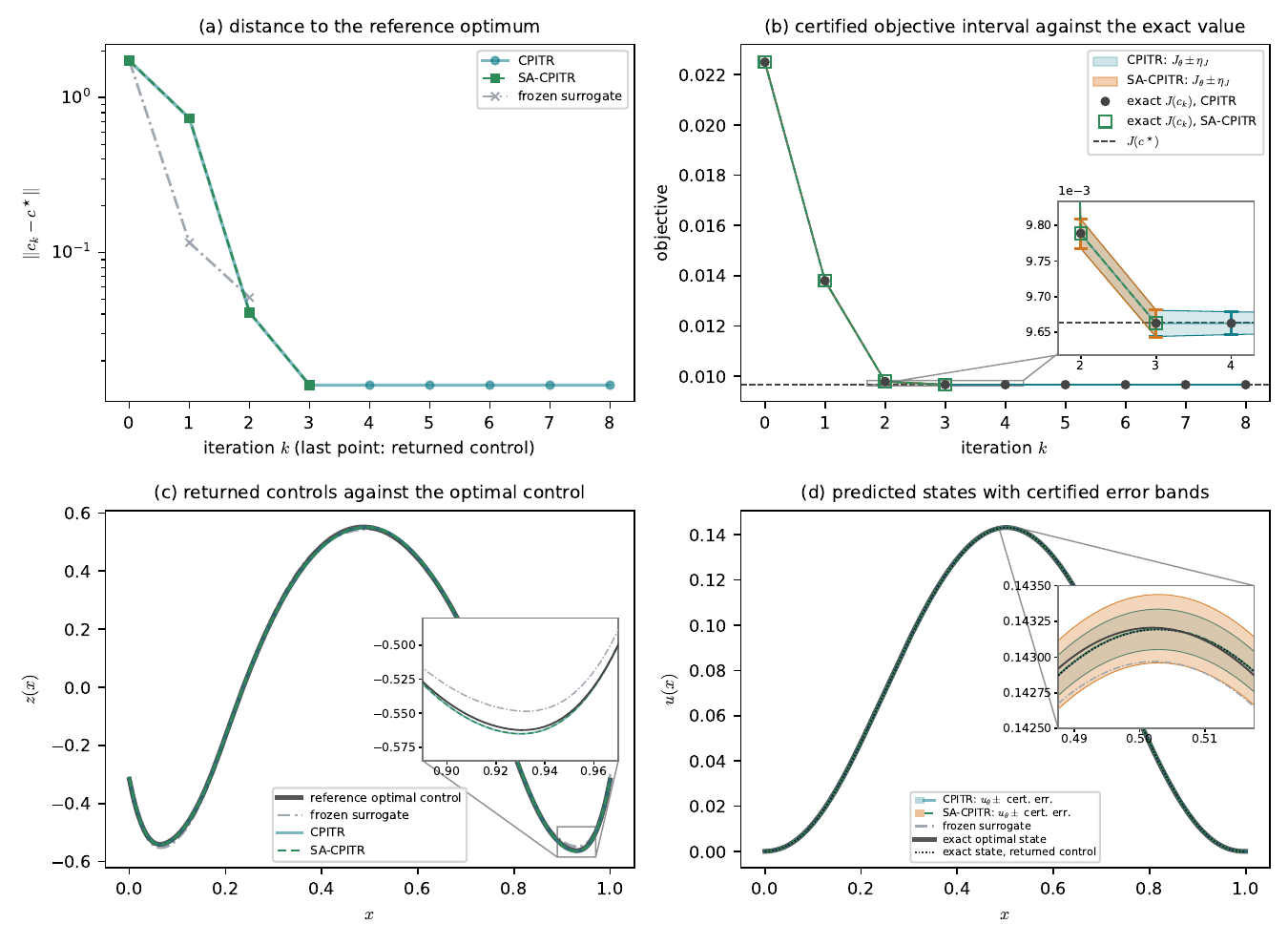}
\caption{\vsx{\textbf{C5, steady Burgers, against the exact optimum.}  Panels as in \cref{app:groundtruth}.}}
\label{fig:gt5}
\end{figure}

\begin{figure}[p]
\centering
\includegraphics[width=0.92\textwidth]{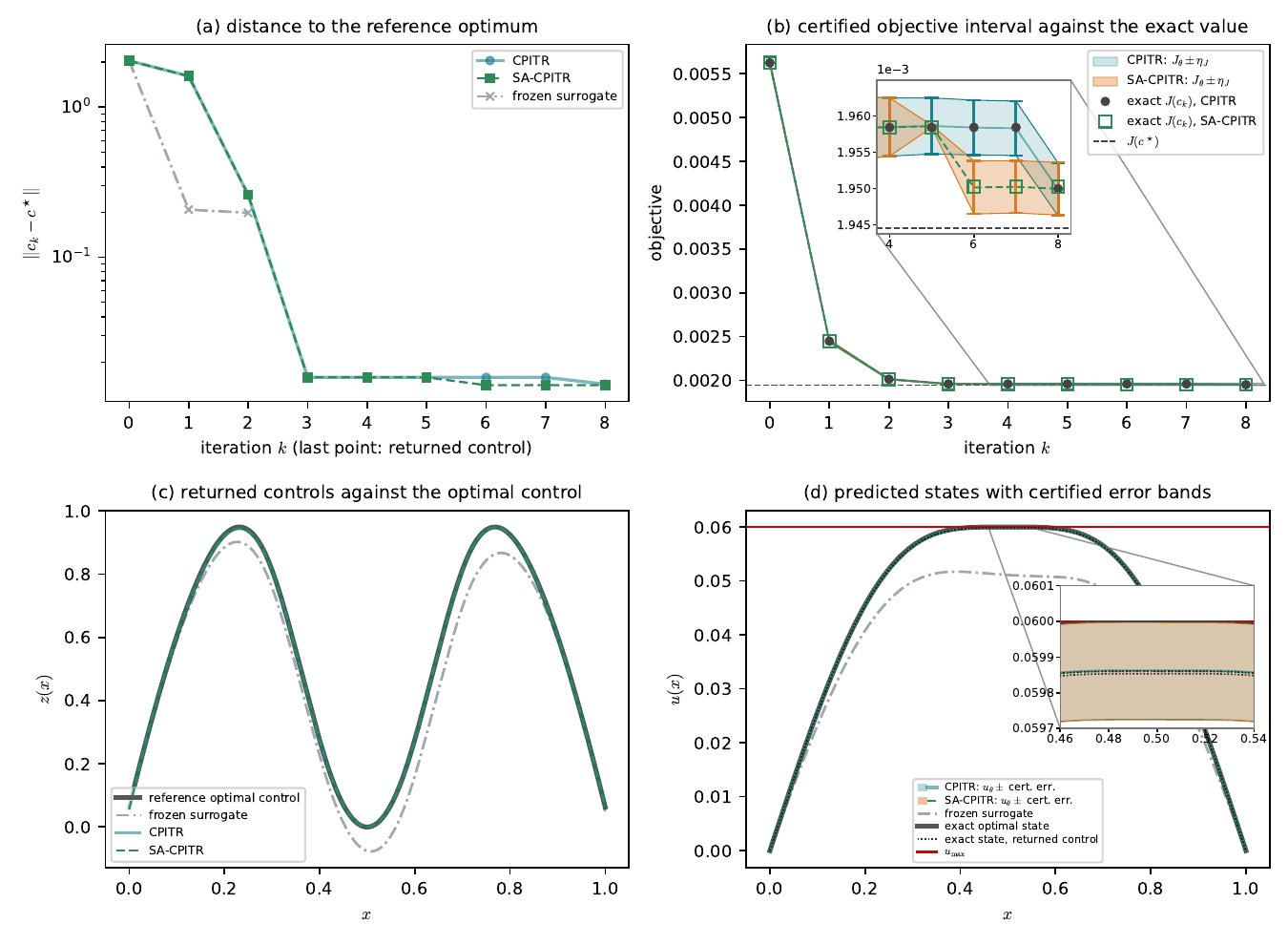}
\caption{\vsx{\textbf{C6, state constraint, against the exact optimum.}  Panels as in \cref{app:groundtruth}.}}
\label{fig:gt6}
\end{figure}

\paragraph{Per case.}
\begin{vsxpart}
\Cref{fig:gt1,fig:gt2,fig:gt3,fig:gt4,fig:gt5,fig:gt6} compare the
three arms with the reference optimum of each case: (a)~the distance
$\norm{c_k-c^\star}$; (b)~the certified interval $\Jth\pm\etaJ$ against
the exact objective, which no run evaluates; (c)~the returned controls
against the optimal control; (d)~the network states $u_\theta$ at the
returned controls with a certified pointwise error band
$|u-u_\theta|(x)\le\norm{G(x,\cdot)}\,\norm{r_\theta}$, where $r_\theta$
is the PDE residual of the network and $G$ the Green function of the
state operator: the Laplace kernel on C1 and, by the comparison
principle, C3; the heat kernel on C2; the energy estimate on C4, which
gives $\sqrt{x(1-x)}\,c^{-1}\int_0^T\norm{r_\theta(t)}\,dt$; and on C5
$\sqrt{x(1-x)}\,C_F\norm{r_\theta}/\kappa$ with the coercivity
margin $\kappa$.  On C6 the band is the margin the runs impose,
$\uth\pm\varepsilon_\infty$; its upper edge meets $u_{\max}$ on
$\Osc$, so the tightened constraint is active.  The residual norms are quadratures, as for all
certificates here.  The exact objective lies in the certified interval
at every iterate, and every band contains the exact state at the
returned control, at $11$--$106$ times the largest error.  The band
bounds the PDE error at the returned control, not its distance to the
optimum, so the exact optimal state can lie outside it.
\end{vsxpart}


\subsection{Exact and validated evaluation of the certificates}
\label{app:exactsolver}
\begin{vfipart}
The anchored certificates depend only on the solver reconstruction
$(\uh,\wh j)$, the load and $u_d$.  In the campaign these are quintic
splines in $t$ (C2, C4) or $x$ (C5), the exact single-mode solution
(C1) and a $48$-mode sine Galerkin solution (C3), so every integrand
behind $\delta_a$, $\delta_{a,j}$, $\chia$ and $\etaga$ is a piecewise
polynomial or a finite sine series.  Gauss--Legendre rules of exact
degree on the union of breakpoints and knots, root splitting for
$\int|\rho|$ and supremum norms, and Parseval for sine series integrate
them exactly (for the sine-times-spline integrals of C5 the remainder
is below $10^{-72}$).

\paragraph{The three anchored terminal certificates.}
Rebuilt from the logged controls, the \vsv{three gradient} anchors
reproduce the logged $\chia$ and $\etaga$ (to $10^{-9}$ relative;
C2's $\etaga\approx3\cdot10^{-13}$ is at round-off, within $3\%$).
Exact integration gives $\chia+\etaga=1.393995\cdot10^{-6}$ (C2),
$3.622670\cdot10^{-5}$ (C4) and $5.036749\cdot10^{-5}$ (C5, on the run's
feasible set), against the reported $1.393995\cdot10^{-6}$,
$3.622670\cdot10^{-5}$ and $5.036744\cdot10^{-5}$.

\paragraph{C5 and the exactly feasible set.}
The run imposes the mean-zero constraint of C5 with the midpoint means
$w_k=\frac1{n_{\mathrm{cert}}}\sum_iB_k(x_i)$ instead of $\int_0^1B_k$,
so the returned control violates the exact constraint by
$1.9\cdot10^{-5}$ and lies $7.4\cdot10^{-5}$ from the exactly feasible
set.  Its exact-set criticality is $\chi=8.927\cdot10^{-5}$
($\chi+\etaga=8.962\cdot10^{-5}\le\tol$), and at its projection onto
that set a fresh anchor ($17$ PDE solves) certifies
$\chia+\etaga=5.082\cdot10^{-5}$.

\paragraph{Verification anchors for C1 and C3.}
Anchors built after the run at the returned controls of C1 (two PDE
solves) and C3 (five) give exact terminal certificates of
$4.002501\cdot10^{-5}$ and $2.628698\cdot10^{-5}$, below the surrogate's
grid certificates ($4.16\cdot10^{-5}$, $3.44\cdot10^{-5}$) and equal to
the exact $\chi$ of \cref{tab:audit} to six digits; they are not part
of the campaign.

\paragraph{A continuum evaluation of the network certificate on C3.}
At the returned control of C3 the saved network is evaluated in
interval arithmetic: on each of $8\cdot10^4$ cells, interval Taylor jets
in $x$ (third order) and $c$ (first order) enclose the residuals, the
misfit, the tangents and their $x$-derivatives, and the cellwise bound
$|\int_{\mathrm{cell}}f-hf(x_{\mathrm{mid}})|\le\tfrac{h^2}4
\sup_{\mathrm{cell}}|f'|$ turns the midpoint sums into rigorous
enclosures of every integral in the certificate.  After reproducing the
logged grid certificate to ten digits the computation gives
$\chit+\etahg\le3.457\cdot10^{-5}$ against the grid value
$3.444\cdot10^{-5}$ (quadrature remainder $3.1\%$ of $\norm\rho^2$;
$10^4$ cells give $4.33\cdot10^{-5}$); the global midpoint remainder,
with $\norm{\partial_x^2(\rho^2)}_\infty\le2\cdot10^{18}$ bounded from the
weights, would add $1.3\cdot10^{12}$ to $\norm\rho^2\approx6.7\cdot10^{-8}$.
Only the terminal networks were saved, so the certificates along the
runs cannot be evaluated this way, and C3 is therefore rerun below with the
enclosures inside the loop.
\end{vfipart}

\paragraph{A C3 run with validated certificates.}\label{app:quadloop}
The C3 case is run twice on one CPU with the code, seed, configuration and
refinement budgets of the campaign, once with the grid certificates of the
campaign and once with validated certificates.  In the validated run every
certificate that enters a decision (centers, gates, trial points, terminal
test and returned point) bounds the errors of the midpoint values $\Jth$ and
$\gth$ used by the loop, and it is built from the cellwise enclosures of the
previous paragraph, applied to every integral on $2\cdot10^4$ cells, with the
C3 majorants evaluated at the upper ends of the enclosures.  Evaluations of the trust-region model inside the subproblem and
inside a refinement round keep the grid values, since they steer the proposals
and the training and never decide acceptance or stopping.  The solver-free
arm is used, because on C3 it coincides with SA-CPITR and spends no solve.
Since the offline training on the CPU gives a different network than the
logged campaign run on the GPU, both runs return a control other than that of
\cref{tab:mainresults}, and \cref{tab:e1} compares them with each other.
Both runs pass through the same controls and networks and take every
decision identically, namely the gate outcomes, the acceptance of both steps
and the terminal stop at $k=2$, and they return the same control.  With the
validated certificates the certified ratios of the two steps decrease by less
than $0.005$, and the returned bound $\chit+\etahg$ increases from
$1.89\cdot10^{-5}$ to $2.12\cdot10^{-5}$, while the exact bound at the
returned control is $1.06\cdot10^{-5}$.  Most of this increase comes from the
width of the enclosures on $2\cdot10^4$ cells, which decreases with the number
of cells as in the evaluation above.  The term that bounds the quadrature
error of the midpoint gradient $\gth$ is at most $4\%$ of the validated
$\etag$.  The $18$ enclosure evaluations, about $65$\,s each on two cores, make
the validated run $1.41$ times slower than the grid run.  The enclosures use
no directed rounding, and the 2D and space--time cases would need
two-dimensional cell enclosures of the network, which we did not implement.

\begin{table}[h]\centering\small
\caption{\textbf{C3 with validated certificates inside the loop.}  Both runs
on the same CPU.  Exact bound: anchored terminal test with exact integrals at
the returned control.  Wall clock: total time, with
the offline training in brackets.}
\label{tab:e1}
\begin{tabular}{@{}lcc@{}}
\toprule
 & grid run & validated run\\
\midrule
status & certified & certified\\
iterations / accepted steps & $3$ / $2$ & $3$ / $2$\\
certified ratios of the two accepted steps & $0.991$, $0.965$ & $0.990$, $0.961$\\
returned bound $\chit+\etahg$ & $1.89\cdot10^{-5}$ & $2.12\cdot10^{-5}$\\
exact bound at the returned control & $1.06\cdot10^{-5}$ & $1.06\cdot10^{-5}$\\
distance to the reference optimum & $6.9\cdot10^{-4}$ & $6.9\cdot10^{-4}$\\
wall clock [s] & $1971$ ($640$) & $2781$ ($664$)\\
\bottomrule
\end{tabular}
\end{table}

\paragraph{Refined certification grids.}
At every returned control of the campaign (three arms, C1--C6) the network
certificates were evaluated again with the run's network on grids refined by
the factors $2$, $4$, $8$ and $16$ per coordinate.  The change of $\etag$
against the finest grid falls by a factor of about $4$ per refinement, as
expected for the midpoint rule.  At the SA-CPITR and CPITR controls the
in-loop $\etag$ lies $0.4$--$1.7\%$ below the refined value on C1, C3, C5 and
C6, $1.2$--$3.2\%$ below on C4 and $5.0$--$6.5\%$ below on C2, which is the
quadrature error that the in-loop layer does
not control.  It is small against the overestimation of the true errors by
the certificates (\cref{tab:audit}), and no terminal decision changes on any
grid, i.e.\ $\chit+\etahg$ stays on the same side of $\tol$ at all $18$
returned controls.

\begin{newpart}
\subsection{The observable Cauchy condition along the campaign}
\label{app:curv}
\cref{prop:observable} makes the curvature hypothesis of \cref{thm:T3}
checkable from the logged $(\chit,\Delta_k,\pred_k)$.  At every
iteration of every run in which a step was taken, the predicted decrease
exceeded the curvature-free Cauchy floor
$\tfrac12\chit\min(\Delta_k,\chit)$, so the implied arc curvature
$\khat^{\mathrm C}_k$ of \eqref{eq:observed} is zero throughout; the
smallest margins are $2.6\times$ (C2, $k=0$), $2.9\times$ (C6, $k=3$)
and $12.9\times$ (C5, $k=2$), the largest $779\times$ (C1).
\cref{tab:curv} lists the per-case minima.  The step remainder
$\khat^{\mathrm s}_k$ is logged by the reference implementation and
reported \vfo{for the $240$ runs of \cref{app:ablation}
(\cref{fig:frozen}b): it stays below $0.179$ (median $0.0038$) and
$\khat^{\mathrm C}_k$ is zero in every run, so $\khat<\infty$ and
\cref{prop:observable}(ii) applies throughout.}
\begin{table}[h]\centering\small
\caption{Minimum over stepping iterations of the observed ratio
$\pred_k/[\tfrac12\chit\min(\Delta_k,\chit)]$ per case and campaign; a
value $\ge1$ means $\khat^{\mathrm C}_k=0$ at every step.}
\label{tab:curv}
\begin{tabular}{@{}lcccccc@{}}
\toprule
 & C1 & C2 & C3 & C4 & C5 & C6\\
\midrule
SA-CPITR (budget 5) & $222$ & $2.6$ & $45$ & $244$ & $12.9$ & $2.9$\\
solver-free (budget 0) & $222$ & $2.6$ & $45$ & $244$ & $12.9$ & $2.9$\\
\bottomrule
\end{tabular}
\end{table}
\end{newpart}

\subsection{Control, state and sensitivity fields}\label{app:fields}
\begin{figure}[h]
\centering
\includegraphics[width=\textwidth]{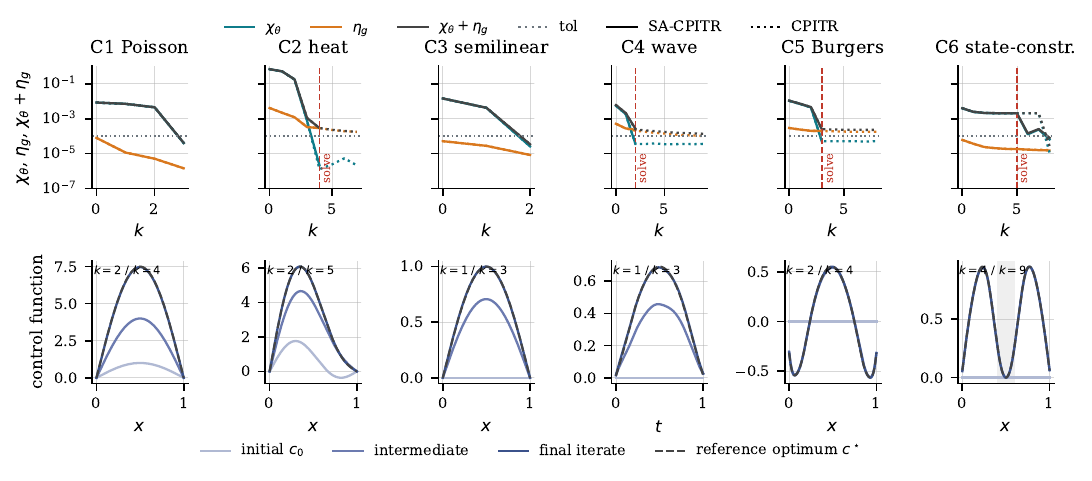}
\caption{\vred{\textbf{Per-case trajectories.}  SA-CPITR (solid) and
\vsv{CPITR} (dotted): $\chit$, $\etag$ and
$\chit+\etag$ against $\tol$ with anchor events marked (top); the
control at the initial, an intermediate and the final iterate against
the reference optimum (bottom).  Fields at the same iterates:
\cref{fig:evolution,fig:sens,fig:fields}.}}
\label{fig:traj}
\end{figure}

\vth{A run saves only the best and the final network, so the surrogate
panels below show the terminal network evaluated at the trajectory's
controls, while the reference fields are solved at $c_k$ exactly.}

\begin{figure}[h]
\centering
\includegraphics[width=\textwidth]{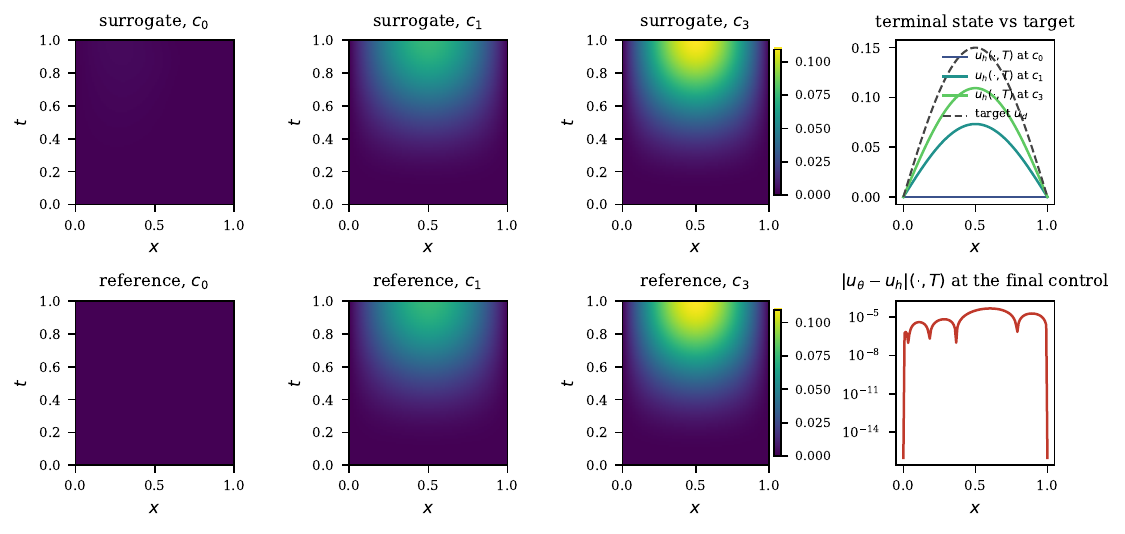}
\caption{\vred{\textbf{C4 state along the optimization.}  $u(x,t)$ at
the initial, intermediate and final control (surrogate, top;
reference, bottom); terminal profiles $u(\cdot,T)$ against
$u_d=0.15\sin\pi x$ (the velocity and Tikhonov terms keep the optimum
off the target); surrogate--reference difference at $t=T$.}}
\label{fig:evolution}
\end{figure}

\begin{figure}[h]
\centering
\includegraphics[width=\textwidth]{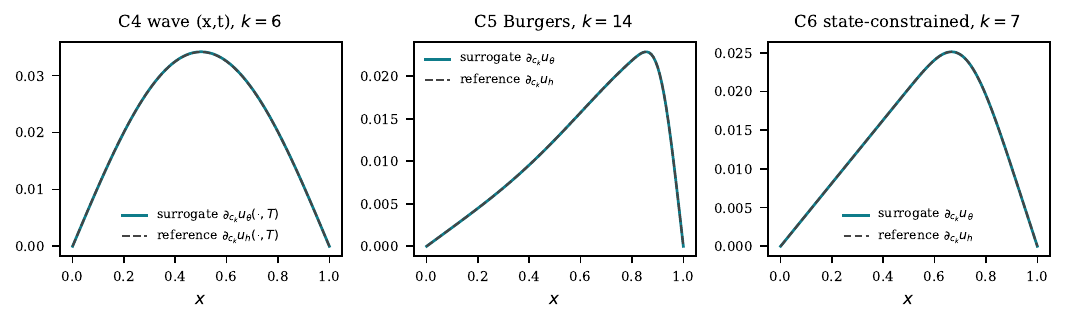}
\caption{One sensitivity $\partial u/\partial c_k$ at the final control
(the component with the largest $|c_k|$), surrogate against reference,
for C4 (terminal profile), C5 and C6.  The tangent residuals in the
training loss \eqref{eq:loss} are what make these agree; the assembly
\eqref{eq:etag} multiplies their error by the tracking residual.}
\label{fig:sens}
\end{figure}

\begin{figure}[p]
\centering
\includegraphics[height=0.80\textheight]{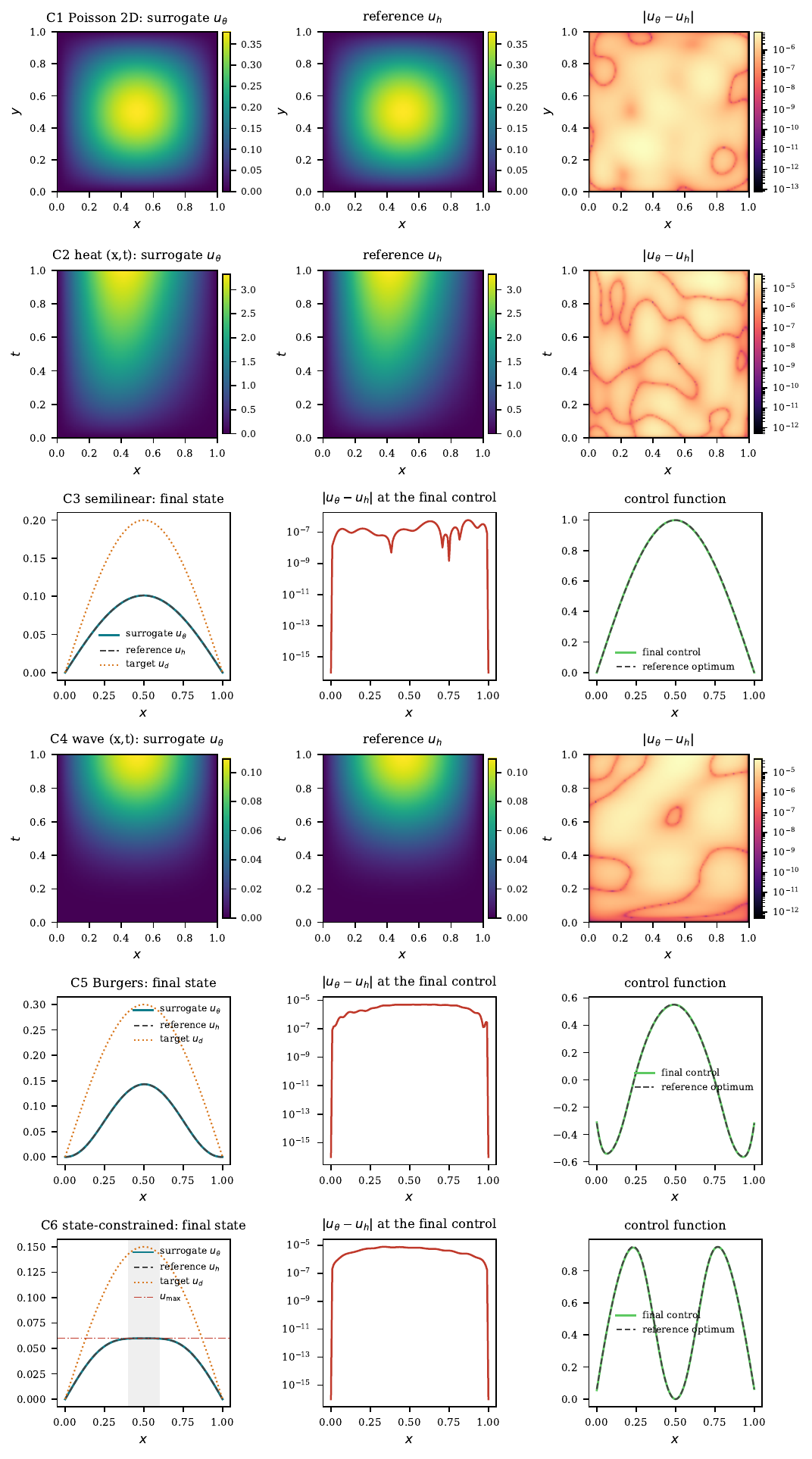}
\caption{\vred{\textbf{Final-iterate fields.}  Space--time and 2D
cases: $\uth$, $\uh$, $|\uth-\uh|$ (log scale).  Steady 1D cases:
state against reference and target, pointwise difference, control
against the reference optimum; C6: shaded band $\Osc=[0.4,0.6]$,
dash-dotted line $u_{\max}=0.06$.}}
\label{fig:fields}
\end{figure}
\clearpage
\section{Ablations and the frozen-surrogate baseline}\label{app:ablation}

\vth{This appendix tests whether the campaign's outcome survives a
different seed, a smaller network, a shorter training run, or a
deliberately degraded surrogate, in a $240$-run study; the campaign is
its seed-$0$, default-architecture slice and is reproduced there
iterate for iterate.}

\subsection{Design and protocol}\label{app:ablproto}
\vth{\cref{tab:abldesign} lists the six studies.  Every study that varies
the surrogate is run as a pair, the same configuration with $N_{\max}=5$
and with $N_{\max}=0$, so a pair differs only in the solve policy.
Depth, activations, optimizers and the tolerance are not swept: they
probe the PINN literature, not the claim that certification is bought
with few solves.  All other settings are those of
\cref{app:expprotocol}.}

\begin{table}[h]\centering\small
\caption{The ablation study.  ``Pairs'' counts configurations run at both
$N_{\max}=5$ and $N_{\max}=0$.  Seeds are $0$--$4$; the decisive
cases are C2, C4 and C5, on which the campaign's gradient anchors
fired.}
\label{tab:abldesign}
\begin{tabular}{@{}llrl@{}}
\toprule
& what varies & runs & question\\
\midrule
S1 & seed $\in\{0,\dots,4\}$, all six cases & $60$ & is the outcome a seed artifact?\\
S2 & width $\in\{16,32,64,128\}$, seed $0$ & $48$ & how does the method degrade with capacity?\\
S3 & training budget $\in\{\frac14,\frac12,1,2\}$, seed $0$ & $48$ & the same along the training axis\\
S4 & frozen offline surrogate, $2$ widths, $5$ seeds & $60$ & the practice baseline\\
S5 & bad surrogate (width $16$, $\frac14$ training), $3$ seeds & $18$ & can anchors rescue it?\\
S6 & two regime guards of E$_g$, seed $0$ & $6$ & guard consistency \vfo{(identical runs)}\\
\bottomrule
\end{tabular}
\end{table}

\subsection{Results}\label{app:ablpaired}
\begin{figure}[t]
\centering
\includegraphics[width=\textwidth]{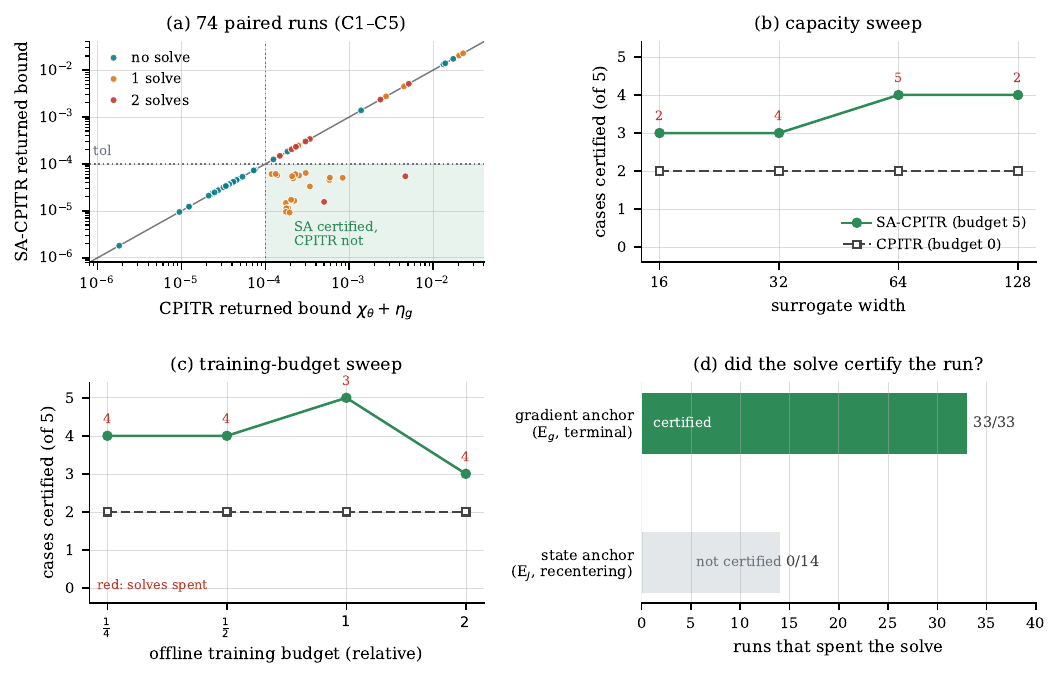}
\caption{\vred{\textbf{The ablation study.}  (a)~The $74$ pairs on C1--C5,
\vsv{CPITR} against SA-CPITR bound, coloured by events spent; diagonal
points spent none, the shaded quadrant holds the $27$ pairs the solve
decides.  (b),~(c)~Cases certified out of five against surrogate
capacity and training; red digits the events of the budget-$5$ arm.
(d)~Certification rate of the runs that spent each event role.}}
\label{fig:ablation}
\end{figure}

\vfo{Across the \oh{$74$} pairs of S1--S3 and S5 \oh{on C1--C5}, SA-CPITR certifies \oh{$53$} and
the solver-free arm \oh{$26$}; no pair loses a certificate by adding solves,
\oh{$27$} are decided in favour of the method and none against
(\cref{fig:ablation}a, \cref{tab:ablpaired}).  The budget-$5$ runs
spend \oh{$50$} solves, never more than two per run, and take $34.0$\,h against $47.0$\,h.  \oh{The $13$ C6 pairs (extension) are not counted: there the
$17$ solves ($21.6$ h against $23.4$ h) do not change the outcome, a control passing the
feasibility test of \cref{thm:C6feas} is returned in $12$ of $13$ runs of each arm, and all
$26$ returned controls are truly feasible.}}

\begin{table}[h]\centering\small
\caption{Paired outcomes by study.  ``SA only'' counts pairs in which
SA-CPITR certifies and the solver-free arm does not; the reverse column is
empty by construction of the data, not by convention. Counts are over C1--C5; the C6 extension is reported in the text.}
\label{tab:ablpaired}
\begin{tabular}{@{}lrrrrrrrr@{}}
\toprule
& \multicolumn{2}{c}{certified} & \multicolumn{2}{c}{decided by the solve}
& & \multicolumn{2}{c}{wall (h)}\\
\cmidrule(lr){2-3}\cmidrule(lr){4-5}\cmidrule(lr){7-8}
study & SA & solver-free & SA only & SF only & solves & SA & SF\\
\midrule
S1 seeds            & \oh{$20/25$} & \oh{$10/25$} & $10$ & $0$ & \oh{$16$} & \oh{$9.8$} & \oh{$15.1$}\\
S2 width            & \oh{$14/20$} & \oh{$8/20$}  & $6$  & $0$ & \oh{$13$} & \oh{$12.1$} & \oh{$16.2$}\\
S3 training budget  & \oh{$16/20$} & \oh{$8/20$}  & \oh{$8$}  & $0$ & \oh{$15$} & \oh{$8.3$} & \oh{$11.5$}\\
S5 bad surrogate    & $3/9$   & $0/9$   & $3$  & $0$ & $6$  & $3.8$  & $4.2$\\
\midrule
total               & \oh{$53/74$} & \oh{$26/74$} & \oh{$27$} & $0$ & \oh{$50$} & \oh{$34.0$} & \oh{$47.0$}\\
\bottomrule
\end{tabular}
\end{table}

\paragraph{Seeds.}\label{app:ablseeds}
\vfo{S1 repeats the campaign for five seeds (\cref{tab:ablseeds}): the
method certifies \oh{$20/25$ (C1--C5)} against \oh{$10/25$}, and on C2, C4 and C5, where the
solver-free arm never certifies, it certifies $10/15$, each with a single
gradient anchor.}  \vsv{Under the budget-before-abstention rule (R1) of
\cref{app:stress}, SA-CPITR certifies C5 for all five seeds instead of
three, each with a single gradient anchor.}

\begin{table}[h]\centering\small
\caption{S1: certified runs out of five seeds, and mean wall clock per
run.  Solves are the total the budget-$5$ arm spent over the five seeds. C6 (extension): runs returning a control that passes the feasibility test of \cref{thm:C6feas}.}
\label{tab:ablseeds}
\begin{tabular}{@{}lccrrr@{}}
\toprule
& \multicolumn{2}{c}{certified (of $5$)} & & \multicolumn{2}{c}{mean wall (min)}\\
\cmidrule(lr){2-3}\cmidrule(lr){5-6}
case & SA-CPITR & solver-free & solves & SA-CPITR & solver-free\\
\midrule
C1 Poisson      & $5$ & $5$ & $0$ & $3.8$   & $3.7$\\
C2 heat         & $4$ & $0$ & $4$ & $14.0$  & $22.3$\\
C3 semilinear   & $5$ & $5$ & $0$ & $7.8$   & $7.7$\\
C4 wave         & $3$ & $0$ & $7$ & $26.9$  & $38.8$\\
C5 Burgers      & $3$ & $0$ & $5$ & $65.3$  & $109.2$\\
\midrule
total C1--C5    & $20$ & $10$ & $16$ & \multicolumn{2}{c}{$9.8$\,h vs $15.1$\,h}\\
C6 (ext.), feasible & $5$ & $5$ & $5$ & $104.5$ & $123.2$\\
\bottomrule
\end{tabular}
\end{table}

\paragraph{Capacity and training budget.}\label{app:ablcap}
\vfo{At every width in S2 and every training budget in S3
(\cref{fig:ablation}b,c) the method certifies more cases than the
solver-free arm (\oh{$3$--$5$ of the five cases C1--C5 against $2$}); neither arm is
monotone in the training budget.}

\begin{figure}[t]
\centering
\includegraphics[width=\textwidth]{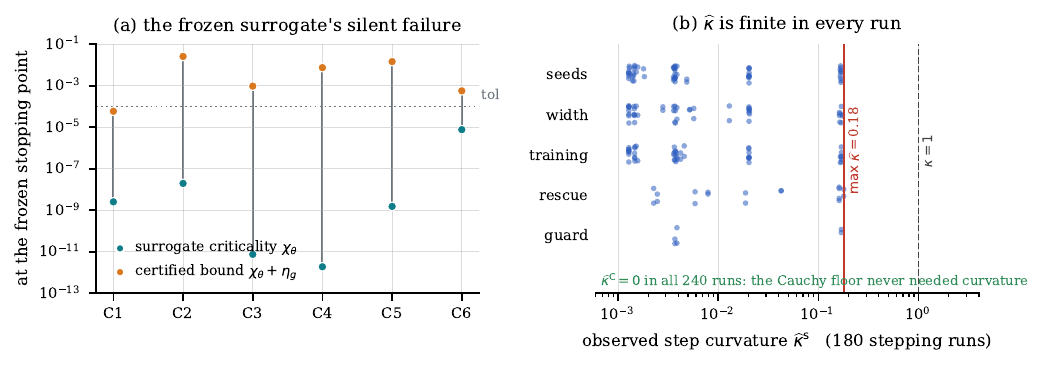}
\caption{\vred{\textbf{The frozen surrogate, and the observed
curvature.}  (a)~Own criticality $\chit$ (teal) against the certified
bound $\chit+\etahg$ (orange) at the frozen surrogate's returned
point; medians over five seeds, default width.  (b)~Observed step
curvature $\khat^{\mathrm s}$ of \eqref{eq:observed} in every stepping
run, by study.}}
\label{fig:frozen}
\end{figure}

\paragraph{The frozen-surrogate baseline.}\label{app:ablfrozen}
\vfo{S4 minimizes the frozen offline surrogate with a plain gradient
method; none of its $60$ runs returns a certificate.  At the stopping
point the surrogate's own median criticality is \oh{$2\cdot10^{-12}$ to $2\cdot10^{-8}$ on C1--C5 ($8\cdot10^{-6}$ on C6; default width)}, while the certified bound on the true criticality is four
to ten orders larger on C1--C5 and exceeds $\tol$ in \oh{$40$ of the $50$ C1--C5 runs}
(\cref{fig:frozen}a).  On C2 the frozen runs land $4.6\cdot10^{-2}$ from
the exact optimum against $2.4\cdot10^{-5}$ for SA-CPITR, in $1.6$--$5.0$
minutes per case against $3.8$--$105$.}

\paragraph{A frozen surrogate or CPITR, then a terminal solver check.}\label{app:terminalonly}
At the returned control of each arm of the campaign the anchored terminal test
is evaluated with exact integrals, and where it fails, SLSQP with the certified
stopping test of \cref{app:matched} is started from that control, which is the
repair a user would need.  \Cref{tab:terminalonly} summarizes the outcome on C1--C5.  The check
fails at the frozen controls of C2, C4 and C5 (exact anchored bounds
$8.9\cdot10^{-3}$, $1.4\cdot10^{-3}$ and $1.8\cdot10^{-4}$), which lie
$0.054$, $0.11$ and $0.051$ from the reference optimum, and their repair costs
$21$, $130$ and $323$ solves ($16$, $32$ and $54$ in the adjoint convention).
CPITR returns on C2, C4 and C5 the controls at which SA-CPITR anchored, so
CPITR followed by the check certifies the same designs as SA-CPITR, which,
however, stops when its anchor certifies instead of running to the iteration
cap or the futility rule ($785$, $384$ and $2280$\,s against $1781$, $2000$ and
$6454$\,s, offline training included).  For the statement on the exactly
feasible set of C5 both need one further anchor at the projected control
(\cref{app:exactsolver}).  C6 is left out of the totals, because the runs
certify criticality relative to the inner set there, while the solver check
tests the true set.

\begin{table}[h]\centering\small
\caption{\textbf{Terminal-only verification on C1--C5.}  PDE solves of the
check (a gradient anchor at each returned control) and of the classical
repair of the failed checks.}
\label{tab:terminalonly}
\begin{tabular}{@{}lccc@{}}
\toprule
strategy & certified designs & PDE solves & with repair (tangent / adjoint)\\
\midrule
frozen surrogate, then a terminal check & $2/5$ & $40$ & $5/5$ with $514$ / $142$\\
CPITR, then a terminal check & $5/5$ & $40$ & ---\\
SA-CPITR (anchors in the run) & $5/5$ & $33$ & ---\\
\bottomrule
\end{tabular}
\end{table}

\paragraph{Rescuing a bad surrogate.}\label{app:ablrescue}
\vfo{S5 combines both degradations (width $16$, a quarter of the
training) on the decisive cases.  On C2 all three seeds certify with a
single gradient anchor ($4.9\cdot10^{-5}$ against the solver-free arm's
$6.7\cdot10^{-4}$); on C4 and C5 no seed certifies in either arm, and the
method abstains after one solve across the three C4 seeds and two
across the three C5 seeds instead of spending its budget.  Mode A
executes in none of the $240$ runs; it does out of distribution
(\cref{app:stress}).}

\begin{figure}[t]
\centering
\includegraphics[width=\textwidth]{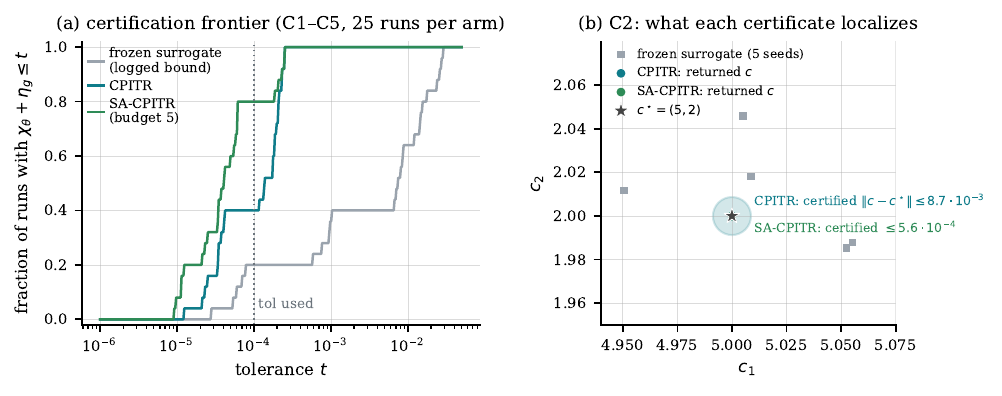}
\caption{\vred{\textbf{Certification frontier and certified balls.}
(a)~Fraction of the $25$ seed-study runs per arm on C1--C5 with returned bound
$\chit+\etahg\le t$, read a posteriori ($\tol=10^{-4}$ dotted).
(b)~C2 in coefficient space: certified balls around the solver-free
control ($d=8.7\cdot10^{-3}$, teal) and SA-CPITR's ($d=5.6\cdot10^{-4}$,
green), the exact optimum $c^\star=(5,2)$, and the five uncertified
frozen-surrogate controls.}}
\label{fig:frontier}
\end{figure}

\paragraph{Where the tolerance sits.}\label{app:abltol}
\vfo{On C2, C4 and C5 the solver-free arm ends with a gradient
certificate of $0.66$--$1.97\cdot10^{-4}$ (five seeds each), so
$\tol=10^{-4}$ sits at or just below the surrogate's own certificate
floor.  Read a posteriori at
other tolerances (\cref{fig:frontier}a), the two arms certify \oh{$20$ and $10$ of the $25$ C1--C5 seed-study runs} at $\tol$, both reach \oh{$25$} at
$3\cdot10^{-4}$, and at $3\cdot10^{-5}$ the counts drop to $8$ and \oh{$4$}.  In
design space the certified gap of \cref{thm:gap} localizes the C2
optimum to $8.6$--$9.6\cdot10^{-3}$ for the solver-free arm and to
$4.6$--$8.5\cdot10^{-4}$ for SA-CPITR (\cref{fig:frontier}b), which
suggests choosing $\tol$ from a distance target as
\oh{$\tol\approx\widehat\zeta\,d_{\mathrm{target}}/2$}.}

\paragraph{The two solve roles.}\label{app:abllimits}
\vfo{All $33$ runs that spent a gradient anchor ended with a
certificate; of the \oh{$14$ C1--C5 runs} that spent only state anchors, \oh{none} did
(\cref{fig:ablation}d).}

\subsection{Control dimension}\label{app:psweep}
\paragraph{Setup.}
The control dimension is varied on C2 with $p$ sine modes,
$\partial_tu-D\partial_{xx}u=\sum_{k=1}^pc_k\sin k\pi x$ with $D=0.1$ and the data
of \cref{app:C2}, for $p=2$, $4$, $8$ and $16$, which raises the spatial
frequency of the forcing together with $p$.  The objective tracks the state at
$c=A^\star$ with $A^\star_k=5/k$ on the box $[-1,7]^p$ from $c_0=(1,\dots,1)$,
and since the modes decouple, $\Jh$ is a diagonal quadratic in closed form,
which serves as the truth.  Every run uses the network of the campaign's C2
(width $64$, $1024$ collocation points, $6000$ offline epochs), $\tol=10^{-4}$,
at most $10$ iterations and seeds $0$--$2$, with budget $5$ for SA-CPITR and $0$
for CPITR, and at $p=8$ both methods are also run with the best capacity of the
calibration below.

\begin{table}[h]\centering\small
\caption{\textbf{C2 with $p$ sine modes.}  Certified runs out of three seeds,
bounds at the returned control in units of $\tol$ (for SA-CPITR the certifying
bound $\chia+\etaga$, which equals the exact criticality to three digits, and
for CPITR the reported bound $\chit+\etahg$), PDE solves per certified run, and $\etag(c_0)$ of
the offline network relative to $p=4$ at the campaign's capacity and at the
best of eight capacities.  At $p=2$ CPITR stops with the certified gap target
of C2, $^\dagger$ marks the reported bound of uncertified SA-CPITR runs, and
$8^\ddagger$ denotes the runs at $p=8$ with the best capacity (width $128$, $1024$
collocation points, $24000$ epochs).}
\label{tab:psweep}
\begin{tabular}{@{}rcccccc@{}}
\toprule
 & \multicolumn{2}{c}{CPITR} & \multicolumn{3}{c}{SA-CPITR} & $\etag(c_0)$ relative to $p=4$\\
\cmidrule(lr){2-3}\cmidrule(lr){4-6}
$p$ & certified & bound / $\tol$ & certified & bound / $\tol$ & solves & campaign / best capacity\\
\midrule
$2$ & gap target & $1.82$--$1.88$ & $3/3$ & $0.013$--$0.053$ & $3$ & ---\\
$4$ & $0/3$ & $2.93$--$3.60$ & $3/3$ & $0.035$--$0.15$ & $5$ & $1$ / ---\\
$8$ & $0/3$ & $14.6$--$32.4$ & $2/3$ & $0.25$, $0.55$ & $10$ & $4.1$ / $1.6$\\
$8^\ddagger$ & $0/3$ & $3.84$--$5.36$ & $3/3$ & $0.022$--$0.10$ & $9$--$10$ & --- / $1.6$\\
$16$ & $0/3$ & $1270$--$3660$ & $0/3$ & $396$--$640^\dagger$ & --- & $33$ / $5.7$\\
\bottomrule
\end{tabular}
\end{table}

\paragraph{Results.}
Every logged iterate of the SA-CPITR runs at $p\ge4$ and of both methods at the
best capacity was checked at its center against the closed form, and all
certificates are valid, with $|\Jth-\Jh|\le0.91\,\etahJ$ and
$|\chit-\chi|\le0.036\,\etahg$ at worst over the $118$ logged rows.  At $p=4$ every seed certifies with one gradient anchor, at a
bound that equals the exact criticality, whereas CPITR stalls at
$2.9$--$3.6$ times $\tol$ at controls that are truly $\tol$-critical.  At $p=8$
the rejected steps are limited by the certificates and not by the surrogate,
since the raw ratio of surrogate values is $0.86$--$1.09$.  A state anchor
sharpens $\etahJ$ at the center $41$--$95$ times, after which seeds $0$ and $1$
accept the next step and a gradient anchor certifies them.  In seed $2$ the
value certificate at the trial point still exceeds the predicted decrease, and
the run ends at $8.67$ times $\tol$.  At $p=16$ no seed certifies within the ten
iterations.  In seeds $0$ and $2$ two state anchors sharpen $\etahJ$ at the
center $34$--$116$ times, each of them lets the next step be accepted, and the
exact objective at the returned control is $229$ and $1266$ times below that of
CPITR (exact criticality $7.2$ and $37$ times $\tol$ against $381$ and $1814$).
The surrogate's gradient certificate, $510$--$570$ times $\tol$ at these
controls, keeps the reported bound at about $640$ times $\tol$, and no gradient
event fires.  In seed $1$ the run ends at the control of CPITR after a mode-A
entry whose anchored criticality is $396$ times $\tol$.

\begin{figure}[h]
\centering
\includegraphics[width=\textwidth]{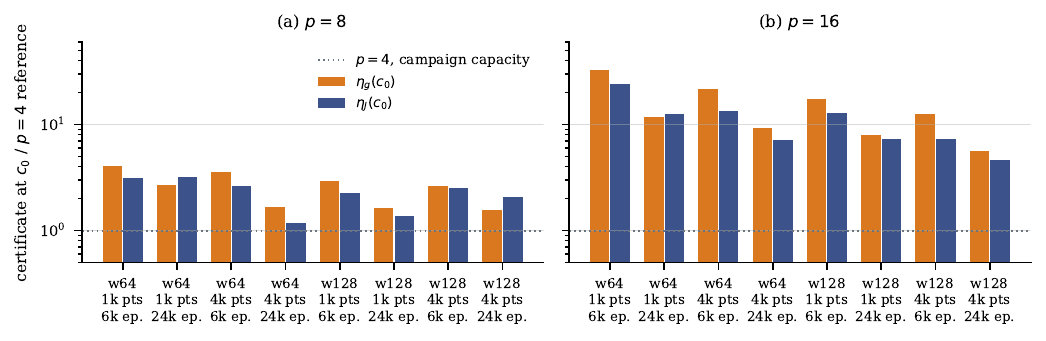}
\caption{\textbf{Certificates of the offline network at $c_0$} for eight
capacities (width, collocation points, epochs) at $p=8$ and $p=16$, relative to
the median of three seeds at $p=4$ and the campaign's capacity.}
\label{fig:psweepcal}
\end{figure}

\paragraph{Network capacity.}
\Cref{fig:psweepcal} shows the certificates of the offline network at $c_0$
for eight capacities (width $64$ or $128$, $1024$ or $4096$ collocation points,
$6000$ or $24000$ epochs).  At the campaign's capacity $\etag(c_0)$ is $4.1$
times the $p=4$ value at $p=8$ and $33$ times at $p=16$ ($\etaJ$: $3.1$ and
$24$ times), and the best capacity reduces these factors to $1.6$ and $5.7$
($1.4$ and $4.7$), mostly through longer training.  Since $\etag$ is the Euclidean norm of $p$ sensitivity bounds
\eqref{eq:etag}, it grows like $\sqrt p$ even at a fixed accuracy per
sensitivity, and the measured growth beyond $\sqrt p$ shows that the accuracy
per sensitivity also drops at a fixed training budget.  The certificate layer
itself does not degrade with $p$, as the validity checks show, so what limits
certification at larger $p$ is the training oracle (A1), and more capacity
moves the certificates toward the level of $p=4$.  With the best capacity at
$p=8$, SA-CPITR certifies all three seeds after $9$ or $10$ PDE solves, at
bounds of $0.022$--$0.10$ times $\tol$, while CPITR ends at $3.8$--$5.4$ times
$\tol$, in two seeds at the same truly critical control that SA-CPITR
certifies (row $8^\ddagger$ of \cref{tab:psweep}).  The cost of a gradient anchor grows as $1+p$ PDE
solves, or two with the adjoint certificate of \cref{rem:adjoint}.

\section{Surrogates out of distribution}\label{app:stress}

\begin{vfipart}
The surrogate is trained on a box that excludes the optimum, and the
run starts inside it.  On C2 the box is $[-1,h_1]\times[-1,h_2]$ with
$(h_1,h_2)=(3,3)$ (moderate) or $(2,1)$ (hard), so that \oh{$c^\star=(5,2)$}
lies $2.0$ or $3.2$ outside, in the design space $[-1,20]^2$; on C5 it
is $[-r,r]^{16}$ with $r=0.10$ or $0.03$ ($1.4$ and $1.6$ outside).  The
frozen surrogate, \vsv{CPITR} and
SA-CPITR share each surrogate (three seeds, $36$ runs).  The event layer
is the campaign's with two rules changed: (R1) before an abstention
rule may stop a run, the run spends the anchor its budget still allows
(the anchored terminal test inside tolerance, a gradient anchor and
mode A outside it); (R2) E$_J$ fires only if a state anchor with the
observed gain could flip the rejection that triggered it.
\end{vfipart}

\begin{table}[h]
{\small
\caption{C2 out of distribution: six runs per arm (two levels $\times$
three seeds).  ``certified'' is the a-posteriori criticality
certificate $\chi$-bound $\le\tol$; the solver-free arm holds the
design-space gap certificate of \cref{thm:gap} instead in all six
runs.}
\label{tab:oodc2}
\begin{center}
\begin{tabular}{lcccc}
\toprule
 & certified & \oh{$\norm{c_T-c^\star}$} & bound at return & wall [min]\\
\midrule
frozen surrogate & $0/6$ & $2.6\cdot10^{-2}$--$1.04$ & $6.7\cdot10^{-2}$--$3.7$ & $2.4$--$3.1$\\
\vsv{CPITR} & $0/6$ & $6.0\cdot10^{-6}$--$1.3\cdot10^{-4}$ & $1.77$--$1.96\cdot10^{-4}$ & $28$--$51$\\
SA-CPITR (one anchor) & $6/6$ & $6.0\cdot10^{-6}$--$1.3\cdot10^{-4}$ & $1.3$--$4.7\cdot10^{-5}$ & $15$--$19$\\
\bottomrule
\end{tabular}
\end{center}}
\end{table}

\begin{figure}[h]
\centering
\includegraphics[width=\textwidth]{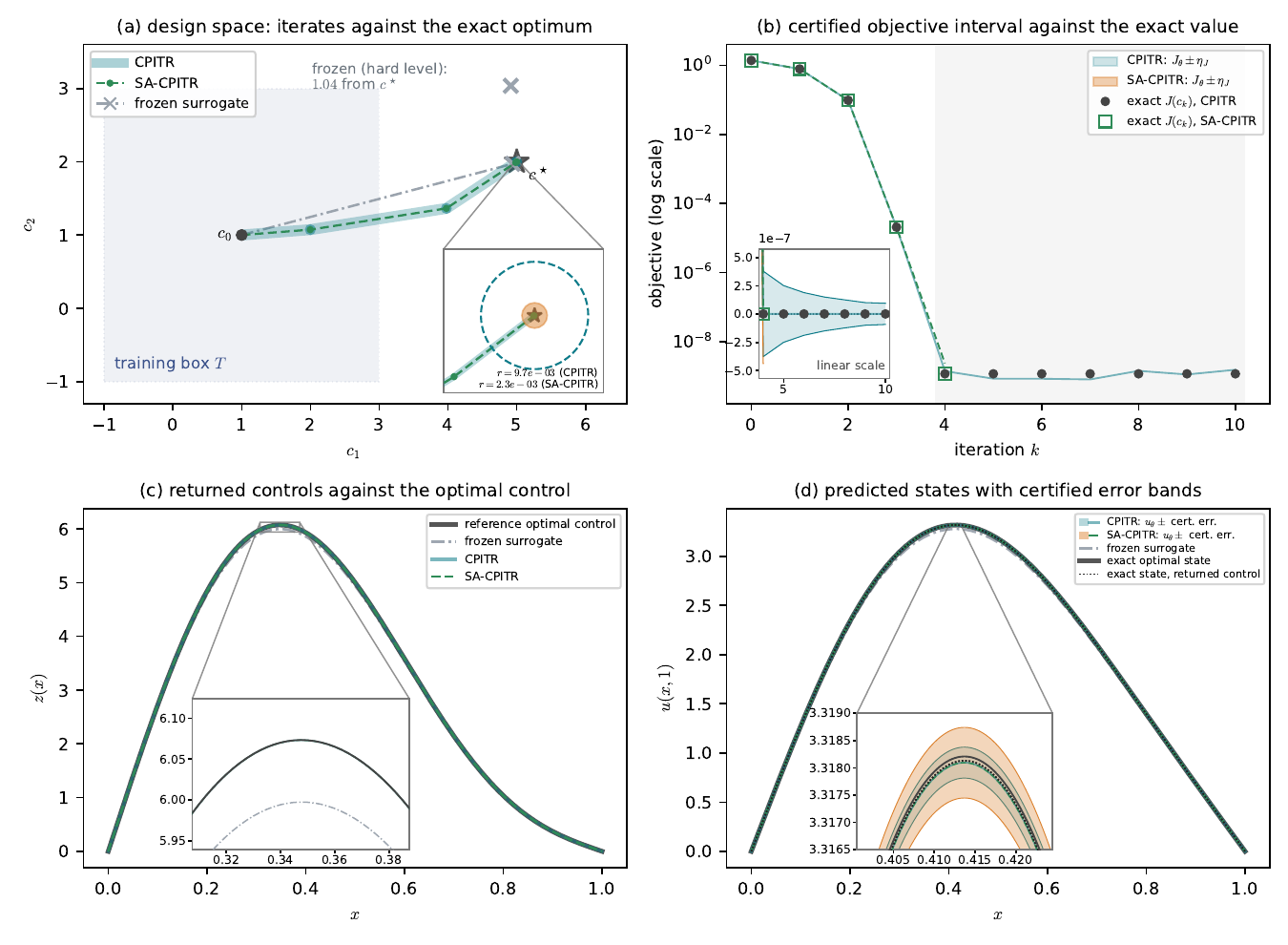}
\caption{\vsx{\textbf{C2 out of distribution against the exact optimum}
(seed $0$, moderate level).  (a)~Iterates in design space; inset: the
certified balls around $c^\star$.  (b)--(d)~As in \cref{app:groundtruth}.}}
\label{fig:truth}
\end{figure}

\paragraph{C2.}
\vsv{Every stepping run leaves the training box and lands on \oh{$c^\star$} to
$6\cdot10^{-6}$--$1.3\cdot10^{-4}$ (\cref{tab:oodc2}).  Without solves
the certificate stalls at $1.8$--$2.0\times\tol$; one gradient anchor
certifies all six SA runs at $1.3$--$4.7\cdot10^{-5}$.  The frozen
surrogate misses \oh{$c^\star$} by up to $1.04$ while its own criticality
reads $\chit\approx10^{-11}$; its certified bound,
$6.7\cdot10^{-2}$--$3.7$, flags the failure.  C2 has the closed-form
solution map $u(x,t;c)=\sum_{k\le2}c_kU_k(x,t)$,
$U_k=\lambda_k^{-1}(1-e^{-\lambda_kt})\sin k\pi x$, $\lambda_k=Dk^2\pi^2$,
so \cref{fig:truth} compares the seed-$0$ runs with the exact optimum.
The exact objective lies inside $\Jth\pm\etaJ$ at every logged iterate;
both stepping arms return the same control, inside the certified balls
\oh{$\norm{c-c^\star}\le\tfrac2{\widehat\zeta}(\chi+\etag)$} of \cref{thm:gap}
(\oh{$\widehat\zeta=0.0404$}) of radius $9.7\cdot10^{-3}$ without and
$2.3\cdot10^{-3}$ with the anchor; and the state bands of both networks
contain the exact state.}

\paragraph{C5.}
\vfi{Mode A executes here.  At the hard level the frozen surrogate's
coercivity fixed point fails at its returned control, so its bound is
$+\infty$.  On two hard seeds the solver-free arm abstains at $k=3$;
SA-CPITR instead spends a gradient anchor under (R1), which sharpens
$\etag$ from $6.0\cdot10^{-3}$ to $8.1\cdot10^{-8}$ and
$4.8\cdot10^{-7}$, and accepts one mode-A step in each run
($\rho=0.57$, $0.41$) before the iteration cap ends it uncertified.
With eight hours instead of three (moderate level, seed $0$) the
solver-free run stops by futility after $5.1$\,h
at bound $2.09\cdot10^{-3}$, while SA-CPITR spends two state anchors
($\etaJ$ sharpened $49\times$ and $67\times$), keeps accepting and ends
at $1.05\cdot10^{-3}$, with true objective within $1.0\%$ of the
reference optimum; neither certifies at $\tol$.  No run of this
appendix abstains with budget left or claims a certificate its returned
bound does not support.}

\paragraph{Isolating mode A.}\label{app:modeAforks}
Each configuration below is run as a pair on one GPU with deterministic
kernels, and the two runs of a pair are identical up to the first mode-A
entry.  From there one run uses the model \eqref{eq:modelA}, while the other
solves and stores the same anchor and uses it only to sharpen the
certificates.  Mode A starts when the gradient certificate blocks the run,
through the lost race E1, the stalled radius collapse E3 or the futility rule
(\cref{app:mapping}), and this depends on $\etag$ and not on the actual error of
$\gth$, so mode A can also start when $\gth$ is nearly correct.
\Cref{tab:modeAforks} counts two families of pairs.  The stress family enters
mode A through E1, E3 and the futility rule on C2, C4 and C5, and in two C5
configurations the tolerance lies between the anchored terminal bound and the
surrogate's bound at the anchor.  In the biased family the small surrogate of
study S5 (width $16$, a quarter of the training, \cref{app:ablation}) is trained
on the state residual only, which leaves its sensitivities inaccurate (C2 and
C4, five seeds).

\begin{table}[h]\centering\footnotesize
\caption{\textbf{Paired runs with and without mode A}, counted over the pairs
with a mode-A entry.  The columns give the certifications obtained only with
or only without mode A, the returned controls that differ and those better or
worse with mode A (C4: objective, C2: distance to the optimum), and the PDE
solves.}
\label{tab:modeAforks}
\begin{tabular}{@{}p{4.6cm}ccccc@{}}
\toprule
family & pairs & certified only & different & better / worse & PDE solves\\
 & & with / without & control & with mode A & with / without\\
\midrule
stress (E1, E3, futility, $\tol$) & $13$ & $2$ / $0$ & $2$ & --- & $160$ / $220$\\
biased surrogate gradient & $10$ & $0$ / $1$ & $9$ & $6$ / $3$ & $267$ / $215$\\
\bottomrule
\end{tabular}
\end{table}

\paragraph{What mode A changes.}
In the two stress runs with the tolerance near the bound, the run with mode A
certifies at the anchor with $\chia+\etaga=0.978$ and $0.980$ times $\tol$, which
the exact test confirms, whereas the bound of the run without it stays above
$\tol$ until the iteration cap, after $35$ instead of $18$ PDE solves.  On C4 the
gradient of the biased surrogate is too flat or points away from descent, the
corrected model predicts a $3$--$12$ times larger decrease that clears the value
certificates, and mode A returns controls with $J/J^\star-1$ of $0.23$--$0.47$
against $0.69$--$2.69$.  On C2 the surrogate direction is right but up to
$1.54$ times too steep, and the corrected prediction falls inside the value
certificates.  Since mode A ends only with an accepted step, the run with mode
A then stays at the anchor, while the run without it takes steps of certified
descent.  Every accepted step is a certified descent step in both modes
(\cref{thm:descent}), and mode A keeps the gradient gate passable through (A4)
and \cref{lem:passable} when the gradient certificate of the network can no
longer be refined, which is what the convergence of \cref{thm:T3} needs.  The
theory does not state which run reaches the better design within a finite
number of iterations, and trying the surrogate step after a rejected mode-A
step, whose acceptance would still certify descent, is a possible next step.

\begin{vtzpart}
\section{Related work}\label{app:related}\label{app:relatedext}

\paragraph{Learning-based PDE-constrained optimization.}
Neural methods for PDE-constrained optimization fall into two groups.  The
first trains the control together with a network for the state and
sometimes the adjoint: penalty formulations with PINNs
\citep{MowlaviNabi23,BarryStraume26}, hard-constraint inverse design
\citep{LuHardConstraints21}, all-at-once solvers for parametric optimal
control \citep{Demo23,Yin24AONN}, operator splitting for nonsmooth objectives
\citep{Song24ADMMPINN}, and bi-level schemes in which an inner PINN solves
the constraint and the outer loop follows implicit hypergradients
\citep{Hao23}.  The second trains a surrogate of the control-to-state map
offline and optimizes over its inputs: operator learning for control
\citep{Hwang22}, physics-informed DeepONets \citep{WangWangPerdikaris21} as
differentiable surrogates for design and control
\citep{WangBhouriPerdikaris21}, derivative-informed neural operators
\citep{OLearyRoseberry24DINO} for optimization under uncertainty
\citep{Luo25DINOOUU}, and shape optimization \citep{Shukla24}; differentiable
solvers are also used to learn controllers \citep{Holl20}.  In all of these
the returned control is assessed against a reference solver after the
optimization or on test instances, and no computable bound on the error of
the objective or the gradient enters the iteration.  Closest in intent is
\citet{Cheng25}, which counters the derailment of gradient-based
optimization by inaccurate neural-operator predictions with training on
optimization trajectories, better derivatives and interleaved numerical
solves.  No error bound governs that combination; here the certificates of
\cref{sec:certificates} decide when to rely on the surrogate, and they give
guaranteed descent and a certified bound at the returned point.

\paragraph{When the optimizer exploits the surrogate.}
Offline model-based optimization, where the objective is a black box known
only through data, documents how an optimizer is drawn to inputs where a
learned model is wrong.  Remedies there keep the search near the training
distribution \citep{Brookes19}, learn an inverse map from scores to inputs
\citep{KumarLevine20}, retrain the model as the search moves
\citep{FannjiangListgarten20}, or learn an objective model that is
conservative away from the data \citep{Trabucco21COMs,Trabucco22DesignBench}.
Mixed-integer and deterministic global optimization over trained networks
\citep{FischettiJo18,Anderson20,SchweidtmannMitsos19,Ceccon22OMLT} solves the
surrogate problem to global optimality, which says nothing about the system
the network models.  In our setting the PDE is known, so the surrogate error
at a queried control is bounded from its residual instead of estimated from
data, also outside the training distribution (\cref{app:stress}).

\paragraph{A posteriori error estimates for neural PDE solutions.}
Functional a posteriori estimates \citep{Repin00,Repin08} bound the energy
error of any conforming approximation by computable residual terms without
Galerkin orthogonality, so they apply to network outputs.  They have been used
to control the error of network solutions of boundary value problems
\citep{Muzalevskiy} and as a training loss \citep{Fanaskov24}.  Related
estimates exist for variational PINNs \citep{Berrone22}, the Deep Ritz method
\citep{MinakowskiRichter23}, Galerkin neural networks \citep{AinsworthDong21}
and PINNs of ODE and PDE systems \citep{HillebrechtUnger,HillebrechtUnger25},
together with two-sided bounds from Riesz representers of the residual
\citep{ErnstRekatsinasUrban25} and networks that supply the adjoint weights of
dual-weighted residual estimates \citep{RothSchroederWick22}.  These works
bound the error of a computed solution or of a goal functional.  We assemble
the state and tangent majorants into certificates for the reduced objective
and its gradient (\cref{thm:assembly}), evaluate them at every iterate and
use them in the acceptance, gate and termination tests; because the majorant
holds for any conforming candidate, it also certifies the solver
reconstructions.

\paragraph{A priori analysis and continuum-valid certification.}
Error analyses of PINNs \citep{ShinDarbonKarniadakis20,MishraMolinaro23,
ZeinhoferMasriMardal25}, reviewed by \citet{DeRyckMishra24}, and of operator
networks \citep{LanthalerMishraKarniadakis22} explain when small residuals
imply small errors; they give rates and stability estimates, not computed
bounds for a given trained network.  Computed bounds need the integrals of
the residuals, which our runs evaluate on fixed quadrature grids without a
remainder bound (\cref{sec:expsetup}).  Rigorous alternatives exist: linear
bound propagation through computational graphs \citep{XuEtAl20}, applied to
PINN residuals by \citet{Eiras24}, and interval or quadrature enclosures of
network norms and their derivatives
\citep{HaugenStepanenkoHansen25,GruendlerMaibaumPetersen26}.  They are the
missing step to continuum-valid certificates along the run; the
re-verification of the C3 certificate (\cref{app:exactsolver}) applies this
idea at the returned point.

\paragraph{Derivative accuracy and residual-based correction.}
Sobolev training fits derivatives together with values
\citep{CzarneckiEtAl17}, with PINN analogues in Sobolev-norm losses
\citep{SonEtAl23} and gradient-enhanced residuals \citep{YuEtAl22};
derivative-informed neural operators learn parametric Jacobians from
derivative data \citep{OLearyRoseberry24DINO}.  Our tangent residuals serve
the same end without derivative data, and the tangent majorants bound the
remaining sensitivity error at query time.  Residual-based error correction
uses the PDE at query time in another way: one linear variational solve built
from the residual reduces the error of a neural-operator prediction
quadratically \citep{CaoEtAl23,Jha24}.  An anchor also spends a solve at the
queried control, but its output is certified by the same majorant and it is
spent only when a certificate is insufficient.

\paragraph{Trust-region methods with inexact information.}
Global convergence of trust-region methods with inexact gradients goes back
to \citet{Carter} and \citet{ConnGouldToint}.  In PDE-constrained
optimization, inexact SQP and adaptive-accuracy methods
\citep{HeinkenschlossVicente,ZiemsUlbrich,Kouri13,Kouri14,KouriRidzal18},
proximal methods with inexact evaluations \citep{BaraldiKouri23} and
multilevel methods \citep{Gratton08} rest on an accuracy condition that ties
the model error to the gradient norm and the radius and is enforced by
refining a discretization or a sample; our majorants make it checkable for a
neural oracle (\cref{thm:T5}).  Trust regions for noisy evaluations assume a
known noise level \citep{SunNocedal23} or oracles that are accurate with some
probability \citep{Bandeira14,ChenMenickelly18,BlanchetEtAl19,
CaoBerahasScheinberg24}; our bounds are pointwise and deterministic, and an
anchor can make them smaller.

\paragraph{Model management and reduced-basis trust regions.}
The first-order corrected surrogate inside a trust region
\citep{Alexandrov98} is the basis of our anchored mode and of trust-region
POD \citep{ArianFahlSachs00,FahlSachs03} and multifidelity methods
\citep{RobinsonEtAl08,MarchWillcox12}, surveyed in
\citep{ForresterKeane09,Peherstorfer18}; in the taxonomy of
\citet{Peherstorfer18} our method is of adaptation type with certified
switching.  Certified reduced-basis trust regions \citep{Qian17,Keil21,
BanholzerEtAl22,KeilOhlberger24,Kartmann24,Yue13,ZahrFarhat} and certified
reduced bases for optimal control \citep{KaercherGrepl14,Bader16,Kaercher18}
are the closest precedent for certificate-driven solver economy.  Their
rigorous bounds are most mature under affine parameter dependence and extend
to nonaffine and nonlinear problems through empirical interpolation and
problem-specific stability analysis \citep{Barrault04,VeroyPatera05,
CanutoTonnUrban09}; they measure the distance to the full-order model, while
our majorants bound the distance to the PDE solution; and their full-order
solves are triggered by an error-bound threshold, ours by optimization-side
events with soundness proofs.  Networks enter this line as a further level of
a certified hierarchy whose reduced-basis estimator certifies the network
output \citep{Haasdonk23}, or as a surrogate trained along the optimization
path and checked with full-order evaluations \citep{Keil22}; we certify the
network directly, without a reduced space.

\paragraph{Error-controlled discretization and hybrid solvers.}
Adaptive finite elements for optimal control refine the mesh where
dual-weighted residual estimates of the cost are large \citep{BKR00}, also
for parabolic problems \citep{MeidnerVexler07} and control constraints
\citep{HintermuellerHoppe08}, and adaptive multilevel SQP ties the
discretization accuracy to the progress of the optimizer
\citep{ZiemsUlbrich}; network refinement and the mesh ladder of the anchors
play this role here, driven by a majorant instead of an estimate.  Hybrid
schemes combine learned and numerical solvers the other way round: networks
correct a coarse solver \citep{UmEtAl20,KochkovEtAl21}, modify the iterations
of a convergent solver \citep{HsiehEtAl19}, supply initial guesses for Newton's
method \citep{HuangWangYang20}, or alternate with relaxation sweeps
\citep{ZhangEtAl24,Markidis21}.  In SA-CPITR the network does the work, and
the solver is called when a certificate shows that the network is not
accurate enough, as it can be after the known failure modes of PINN training
\citep{Krishnapriyan21,WangYuPerdikaris}.  Trust-region methods have also been
used to train networks \citep{XuDarve21,ChengNa24}, which concerns the
training problem.  To our knowledge, no prior work combines a neural
surrogate, PDE-level error certificates for the objective and its gradient,
and an event-triggered solver policy with convergence theory.
\end{vtzpart}
\end{document}